\documentclass[a4paper,oneside,12pt]{book}
\usepackage[english]{babel}
\usepackage{pgf,tikz,pgfplots}
\usepackage{pifont}
\pgfplotsset{compat=1.15}
\usepackage{mathrsfs}
\usetikzlibrary{arrows}
\usetikzlibrary[patterns]
\usepackage[T1]{fontenc}
\usepackage[utf8]{inputenc}
\usepackage{caption}
\usepackage{amssymb,amsfonts,amsmath,mathtools,amsthm,mathrsfs,hyperref,wasysym, textcomp,shapepar}
\usepackage{icomma,numprint,fancyhdr,color,graphicx,setspace,tikz,eso-pic,diagbox,multirow,longtable,pdflscape}
\usetikzlibrary{arrows}

\usepackage[top=1.5cm, bottom=2.5cm, left=2cm, right=2cm]{geometry}
\usepackage{cancel}

\usepackage[Bjornstrup]{fncychap}
\AtEndDocument{\label{lastpage}}

\definecolor{green4}{rgb}{0,.545,0}% Pure green
\definecolor{purple4}{rgb}{.332,.1,.545}
\definecolor{royalblue4}{rgb}{.152,.25,.545}
\definecolor{c1}{rgb}{1,0.4,0.1}
\definecolor{uuuuuu}{rgb}{0.26666666666666666,0.26666666666666666,0.26666666666666666}
\definecolor{qqwuqq}{rgb}{0,0.39215686274509803,0}
\definecolor{yqqqqq}{rgb}{0.5019607843137255,0,0}
\definecolor{vert}{rgb}{0,.575,0.5}
\definecolor{rougeauvin}{rgb}{.545,0,0}

\usepackage{concmath}

\theoremstyle{plain}

\newtheorem{Prop}{Property}[chapter]

\newtheorem{Theo}{Theorem}[chapter]
\newtheorem{Def}{Definition}[chapter]
\newtheorem{Exple}{Example}[chapter]

\newtheorem{Rem}{Remark}[chapter]
\newtheorem{Lem}{Lemma}[chapter]
\newtheorem{coro}{Corollary}[chapter]

\newtheorem{Not}{Notation}
\newtheorem{Pre}{Proof}

\newcommand{\N}{\mathbb{N}}

\newcommand{\R}{\mathbb{R}}

\newcommand{\ds}{\displaystyle}

\newcommand{\fra}[2]{\frac{#1}{#2}}
\newcommand{\dfra}[2]{\dfrac{#1}{#2}}
\newcommand{\got}[1]{\mathcal{#1}}

\newcommand{\wt}[1]{\widetilde{#1}}

\definecolor{Khaki}{rgb}{.545,.525,.305}
\definecolor{Blue4}{rgb}{0,0,1}
\definecolor{Cornsilk2}{rgb}{.932,.91,.804}

\definecolor{bcduew}{rgb}{.36,.675,.932}
\definecolor{bcduew1}{rgb}{0,.60,1}

\usepackage{makeidx}
\makeindex
\date{\today}

\usepackage[explicit, clearempty]{titlesec}
\titleformat{\chapter}[display]{\bfseries\filright}{\huge\chaptername~\thechapter}{20pt}{\Huge#1}
\titleformat{name=\chapter, numberless}[display]{\bfseries\filright}{}{0pt}{\Huge#1}[\addcontentsline{toc}{chapter}{#1}]

\begin{document}

	\begin{titlepage}
	\centering
	\vspace*{2cm}
	{\Large University of Abomey-Calavi\\ Faculty of Sciences and Technology\\ Department of Mathematics\par}
	\vspace{0.5cm}
	{\large Research Master in Pure and Applied Mathematics (MR-MPA)\par}
	\vspace{2.5cm}
	{\Huge\bfseries Neural Network Learning for Non-Parametric Regression in High Dimension\par}
	\vspace{2cm}
	{\Large Jos\'e Thi\'ery Messigb\`ed\'e HAGBE\par}
	\vspace{1.5cm}
	{\large Master's thesis, supervised by Pr.~Carlos OGOUYANDJOU and Dr.~Freedath DJIBRIL~MOUSSA\\
	Defended on January 22, 2022 (academic year 2020--2021)\par}
	\vspace{1cm}
	{\normalsize Jury: Pr.~Aboubacar MARCOS (Chair, IMSP), Pr.~Carlos OGOUYANDJOU (Supervisor, IMSP),\\ Dr.~Freedath DJIBRIL~MOUSSA (Reviewer, Dept.\ of Mathematics, UAC)\par}
	\vspace{1cm}
	{\normalsize This is an expository study of the results of Bauer and Kohler (2019), extended with numerical simulations.\par}
	\vfill
\end{titlepage}

	\frontmatter

	\chapter*{Abstract}
	\begingroup

	\large \raggedright
	\textit{This thesis studies the paper by \textbf{Bauer and Kohler (2019)}, which proposes an estimator for the link function of a non-parametric regression model. Assuming that this link function has a certain hierarchical interaction structure, the estimator is built from a feedforward multilayer perceptron neural network. In particular, the proposed approach makes it possible to circumvent the curse of dimensionality specific to non-parametric regression, through deep learning. The resulting rate of convergence is illustrated and confirmed by numerical simulations.}
	\endgroup

	\setcounter{tocdepth}{-1}
	\tableofcontents
	\addtocontents{toc}{\protect\setcounter{tocdepth}{2}}%
	\listoftables
	\listoffigures

	\mainmatter
	\chapter*{Introduction}
	\setcounter{page}{1}
	\qquad\par Given a pair of random variables $(X,Y)$ taking values in $\R^d\times\R$, where $Y$, such that $E(Y^2)<\infty$, is the response and $X$ is the observation vector, regression consists in finding a function $f:\R^d\longrightarrow\R$, called a \textbf{predictor}, such that $\left|f(X)-Y\right|$ is as ``small as possible''. The predictor $f$ is then said to ``describe the data well''.
\qquad\par Non-parametric regression estimation is a statistical tool for describing the relationship between a dependent variable and one or more explanatory variables, without specifying a strict form for this relationship. It is also a form of regression analysis in which the predictor, or estimating function, does not take a predetermined form, but is instead built from the information contained in the data.
In the case of non-parametric regression estimation, one does not start from a known functional form. The simplest case is that of smoothing a curve: from the initial scatter plot, one determines a new set of points exhibiting less abrupt variation (differentiable). Today, several methods exist for non-parametric regression estimation. Among others, one can cite:
\begin{dinglist}{93}
	\item \textbf{Additive regression model}:\par
	It consists in simplifying the search for the predictor by regarding it as the sum of $ {\displaystyle d}$ functions of a single variable.
	\item \textbf{Local regression}:\par Local regression consists in performing piecewise regression: the space of explanatory variables is divided into zones, and a regression is performed on each zone. The regression within a zone may itself be parametric, but the method is nevertheless still regarded as non-parametric. Thus one frequently uses local polynomial regression or local spline regression.
	\item \textbf{Kernel estimation:}
	It consists in considering a kernel, i.e. a symmetric, positive semi-definite function $\displaystyle K$ (typically linear, polynomial, or Gaussian), where the predictor takes the form\par  $\displaystyle f(\mathbf {x} )=\sum _{k}\beta _{k}K(\mathbf {x} -\mathbf {X} _{k})$, and the ${\displaystyle \mathbf {X} _{k}}$  are given points of the space of explanatory variables. Thus, unlike local regression, each function $\displaystyle K(\mathbf {x} -\mathbf {X} _{k})$ extends over the entire space, but is centered on a given point $\displaystyle \mathbf {X} _{k}$.
	\item \textbf{Neural network estimation}:
	\hspace{.5cm}\par For many years, the use of neural networks has been one of the main approaches for applications related to
	the approximation and estimation of multivariate functions \textbf{(see, e.g., the monographs of Hertz, Krogh and Palmer (1991), Devroye, Györfi and Lugosi (1996), Anthony and
		Bartlett (1999), Györfi et al. (2002), Haykin (2008) and Ripley (2008))}. Recently, the focus has been on multilayer neural networks, which use many hidden layers, and the corresponding techniques are called deep learning. \par
	Neural networks, built from artificial cellular structures, provide an approach for tackling problems of perception, memory,
	learning and reasoning from new angles. They also turn out to be alternatives for
	circumventing certain limitations of classical computers. In other words, artificial neural networks are strongly connected networks of elementary processors
	operating in parallel. Each elementary processor computes a single output
	based on the information it receives. Any hierarchical network structure is
	of course itself a network. Thanks to their parallel processing
	of information and to mechanisms inspired by nerve cells (neurons), they infer
	emergent properties that make it possible to solve problems once considered complex, such as prediction, approximation, estimation, classification, etc.
	\qquad\par In practice, neural networks are not used to produce approximations or estimates of known functions. Most often, the problem facing the engineer is the following: they have at their disposal a set of measurements of the variables of some process (physical, chemical, biological, economic, financial, etc.), together with measurements of the outcome of that process; they assume that there is a deterministic relationship between these variables and this outcome, and they seek a mathematical form for this relationship, valid in the domain where the measurements were taken; these measurements are finite in number, they are certainly affected by noise, and not all the variables that determine the outcome of the process are necessarily measured. In other words, the engineer seeks to build a ``model'' of the process under study, from the measurements available, in order to obtain good rates of convergence.
\end{dinglist}

\hspace{.5cm} Stone (1982) showed that the minimax-optimal rate of convergence for estimating a $(p,C)$-smooth regression function is $n^{-\frac{2p}{2p+d}}$. Unfortunately, despite being optimal, the rate $n^{-\frac{2p}{2p+d}}$ has a characteristic drawback in the case of high-dimensional functions: if $d$ is relatively large compared to $p$, this rate of convergence can be extremely slow. This phenomenon is well known and is often called the \textbf{curse of dimensionality}. However, in many applications the problems are high-dimensional and therefore very difficult to solve. To remedy this, it appears essential \textbf{to impose additional assumptions} on the regression function in order to obtain better rates of convergence. Several models have emerged, including \textbf{Stone's additivity condition}, \textbf{so-called single-index models} (cf., e.g., Härdle, Hall and Ichimura (1993), Härdle and Stoker (1989), Yu and Rupert (1989)), \textbf{projection pursuit}, etc., all yielding better rates of convergence.

The rate of convergence of two-layer neural-network regression estimates was analyzed by \textbf{Kohler and Krzyzak (2005)}. Interaction models were studied, and for $(p,C)$-smooth interaction models with $p\leq 1$, they showed that suitable neural-network estimates achieve a rate of convergence of $n^{-\fra{2p}{2p+d^*}}$ (up to a certain logarithmic factor), which is again a rate of convergence independent of $d$. In \textbf{Kohler and Krzyzak (2017)}, this result was extended to $(p,C)$-smooth generalized hierarchical interaction models of order $d^*$. They established that, for such models, suitably defined multilayer neural networks (in which the number of hidden layers depends on the level of the generalized interaction model) achieve the rate of convergence $n^{-\fra{2p}{2p+d^*}}$ in the case $p\leq1$. Nevertheless, this result cannot yield very good rates of convergence, since even in the case $p = 1$ and a value $d^*=5$ (for a modestly sized modular technical system), it leads to $n^{-\fra{2}{7}}$. These estimates achieve good rates of convergence only if the imposed hypotheses are satisfied. It is therefore useful to develop rates of convergence for more general classes of functions, to which regression functions in real applications conform more often (at least approximately), and which ideally also contain the simpler models.
Given the successful use of feedforward multilayer neural networks, theoretical analysis of the approximation properties of neural networks currently focuses on a possible theoretical advantage of feedforward multilayer neural networks over single-hidden-layer neural networks (see, e.g., Eldan and Shamir (2015) and Mhaskar and Poggio (2016)).\par
In this thesis, we study an estimator proposed by \textbf{Bauer and Kohler (2019)} under less restrictive conditions, which has good properties.\\
The method essentially uses deep learning via a feedforward multilayer neural network. It thus turns out to be an excellent alternative for circumventing the well-known curse of dimensionality.

\qquad\par Throughout this thesis, we begin with a few preliminary reminders in the first chapter; Chapters 2 and 3 respectively present non-parametric regression and neural networks, before we state the main result in the following chapter and illustrate it with numerical simulations in the last chapter.

	\chapter{Preliminaries}
	\section{Differential Calculus}
\subsection{Norms, normed vector spaces and continuous maps}
\par We consider $E$ and $F$ two $\R$-vector spaces equipped respectively with the norm $\|.\|_{E}$ and $\|.\|_{F}$ . \\
Very often, these will be finite-dimensional spaces of the form $E = \R^{n}$ , $F = \R^{p}$,  equipped with an arbitrary norm. For every $x=(x_1,\cdots,x_n)\in E$, we have:

$$\|x\|_2= \left(\ds \sum_{j=1}^{\text{n}} |x_j|^{2}\right)^{\fra{1}{2}} \textbf{ Euclidean norm}$$
$$\|x\|_\infty = \sup_{j}|x_j|$$

Most of the time we will consider the Euclidean norm $(k = 2) $, or, when working in the
general case and when the spaces $E$ and $F$ coincide, we will simply write the norm $\|.\|_{.}$ \\

\begin{Def}
	\qquad\par A norm on a vector space is a map
	\begin{center}
		$\|.\| : E \rightarrow \R_{+}$ \\
		\hspace*{0.5cm} $x\mapsto \|x\|$
	\end{center}
	such that
	\begin{enumerate}
		\item For every $x \in E$, $\|x\| = 0 \Rightarrow x = 0$,
		\item For every $(x, \lambda) \in E \times \R$, $\|\lambda x\| = |\lambda| \|x\|$ ,
		\item For every $(x,y) \in E \times E$ , $\|x+y\| \leq \|x\| +\|y\|$
	\end{enumerate}
	The pair $(E, \|.\|) $ is called a normed vector space.
\end{Def}

\begin{Def}

	\qquad\par  Let $(E, \|.\|) $ be a normed vector space, and let $ (x_n)_{n\in \mathbb{N}}$ be a
	sequence of elements of $E$. Then
	\begin{enumerate}
		\item  $ (x_n)_{n\in\N}$ converges in $E$ if there exists $a\in E$ such that $\ds\lim_{n \to \infty}\|x_n-a\|= 0$
		\item  $ (x_n)_{n\in \mathbb{N}}$ is Cauchy in $E$ if for every $\varepsilon> 0$, there exists $N \in \mathbb{N}$ such that for all $p,q \geq N$, $\|x_p -x_q\| \leq \varepsilon$
		\item  $ (x_n)_{n\in \mathbb{N}}$ is bounded in $E$ if there exists $M>0$ such that $\|x_n\| \leq M$, for every $n\in \mathbb{N}$
	\end{enumerate}
\end{Def}
\begin{Rem}
	\qquad\par we always have:\par
	$(1.) \Rightarrow (2.) \Rightarrow (3.)$ but the converse implications are false in general.
\end{Rem}
\begin{Def}{Banach space}
	\qquad\par $E$ is said to be a Banach space if every Cauchy sequence
	of $E$ converges in $E$ (in other words, $(2.) \Rightarrow(1.) $ holds in Banach spaces).
\end{Def}
\begin{Exple}
	The reference Banach spaces are
	\begin{enumerate}
		\item $\R$, $\R^{n}$ and, more generally, every finite-dimensional vector space, as well as every closed subspace
		of a Banach space.
		\item $\mathcal{C}(X,E)= \{ f: X\rightarrow E \text{ continuous} \} $ equipped with the uniform norm (sup norm) defined by $\ds\|f\|_\infty =\sup_{x \in X} |f(x)|$
	\end{enumerate}
\end{Exple}
\begin{Def}
	\qquad\par Let $A \subset E$ and $f : A \rightarrow F$.
	\qquad\par We say that $f$ is continuous at $a \in A$
	if for every $\varepsilon> 0$, there exists $\eta > 0$ such that for every $x \in A$
	\begin{center}
		$\|x-a\|_{E} < \eta\Rightarrow \|f(x)-f(a)\|_{F} < \varepsilon$
	\end{center}
\end{Def}
We say that f is continuous on $A$ if f is continuous at every point of $A$. \\

\begin{Def}
	\qquad\par We say that $f : A \rightarrow F$ is $k$-Lipschitz if for all
	$(x; y) \in A^{2} $ we have:
	\begin{center}
		$\|f(x)-f(y)\|_{F} \leq k \|x-y\|_{E}$
	\end{center}
\end{Def}
\subsection{Continuous linear maps and series in a normed vector space}
Let $E$ and $F$ be two normed vector spaces, $u : E \rightarrow F$ linear; $u$ is continuous if and only
if there exists $k >0$ such that for every $x\in E$, $\|u(x)\|_F \leq k\|x\|_E $. \\
We denote by $\mathcal{L}(E, F)$ the set of continuous linear maps from $E$ into $F$; it is a normed
vector space. And for $u \in \mathcal{L}(E, F)$ we set
\begin{equation*}
	\begin{split}
		|\|u\||
		&  = \ds\sup_{x \in E\setminus\{0\}} \fra{\|u(x)\|}{\|x\|} \\
		& =  \ds\sup_{\|x\|\leq 1} \|u(x)\| \\
		& = \ds\sup_{\|x\|=1} \|u(x)\| \\
		& = \ds\inf\{k>0, \textbf{for every $x \in E$},  \|u(x)\| \leq k \|x\|   \}
	\end{split}
\end{equation*}
This defines a norm on $\mathcal{L}(E, F)$. One shows that if $F$ is a
Banach space, then so is $\mathcal{L}(E, F)$.

\subsubsection{Continuous multilinear maps}

\begin{Def}
	\qquad\par Let $\varphi : E\times F \rightarrow G$, where $E$, $F$ and $G$ are normed vector spaces. We say that $\varphi$ is bilinear if for every $x \in E, \varphi(x, .) : F \rightarrow G$ is linear and if for every
	$y \in F, \varphi(.,y) : E \rightarrow G$ is likewise linear.
\end{Def}

We then have the following result.\\

\begin{Prop}
	\qquad\par If $\varphi$ is bilinear, we have the following equivalences:
	\begin{enumerate}
		\item $\varphi$ is continuous
		\item there exists $k>0$ such that for every $x \in E$ and every $y \in F$, $\|\varphi(x,y)\| \leq k\|x\|\|y\|$ \\
		In this case,
		\begin{equation*}
			\begin{split}
				|\|\varphi\||
				& = \ds\sup_{{(x,y)\in E\times F}_{x,y\neq 0}} \fra{\|\varphi(x,y)\|}{\|x\|\|y\|} \\
				& = \inf\{k>0, \text{ for every $x$} \in E, \text{ for every $y$} \in F, \|\varphi(x,y)\| \leq k\|x\|\|y\|   \}
			\end{split}
		\end{equation*}
	\end{enumerate}
\end{Prop}

\textbf{N.B:} And so, if $\varphi$ is continuous bilinear then $\|\varphi(x,y)\| \leq |\|\varphi\||\|x\|\|y\|$.

\begin{Rem}
	\qquad\par If $E$ and $F$ are finite-dimensional, then every
	bilinear map $E \times F \rightarrow G$ is continuous.
\end{Rem}

\subsubsection{Series in a normed vector space}
\begin{Def}
	Let E be a normed vector space and $(x_n)_{n\in \mathbb{N}}$ a sequence of elements of $E$.
	\begin{enumerate}
		\item $\Sigma x_n$ converges in $E$ if there exists $S \in E$ such that $\ds\lim_{n \to \infty}  \sum_{k=1}^{n} x_k = S$

		We then write $ S= \ds \sum_{k=1}^{+\infty} x_k $
		\item If $E$ is a Banach space, then $\Sigma x_n$ converges in $E \Leftrightarrow (S_n)_{n\in E}$ is a Cauchy sequence $\Leftrightarrow \ds\lim_{p,q \to +\infty}\|\ds \sum_{k=p}^{q} x_k\|= 0$
		\item We have the following equivalences \\
		$\Sigma x_n$ converges normally (absolutely) in $E$ $\Leftrightarrow$ $\ds \sum \|x_n\|$ converges in $\R_+$  $\Leftrightarrow$ there exists $M \geq 0$ such that for every $n\in\N $ , $\ds \sum_{k=1}^{n}\|x_k\| \leq  M$.
		\item We have the following implication \\
		$\Sigma x_k$ converges normally in $E$ $\Rightarrow \Sigma x_k$ converges in $E$
	\end{enumerate}
\end{Def}
\section{Functions of several real variables}
\subsection{Continuity and differentiability}
The map $f : \R^{n} \rightarrow \R$ is continuous at an accumulation point $a\in D_f$ if for every sequence $\ds a_n \rightarrow_{n\to +\infty} a $  we have:
\begin{center}
	$\ds \lim_{n\rightarrow \infty} f(a_n) = f(a)$
\end{center}
The function $f : \R \rightarrow \R$ is differentiable at $a \in D_f$ if $a$ is interior to $D_f$ and if
\begin{center}
	$\ds \lim_{x\rightarrow a} \fra{|f(x)-f(a)-f'(a)(x-a)|}{|x-a|} = 0$
\end{center}
\begin{Def}
	\qquad\par A map $f : \R^{n} \rightarrow \R$ is differentiable at $a \in D_f$ if $a$ is an interior point of $ D_f$ and if there exists a linear map $df_a :\R^{n} \rightarrow \R$ such that
	\begin{center}
		$\ds \lim_{x\rightarrow a} \fra{|f(x)-f(a)-df_a(x-a)|}{|x-a|} = 0$
	\end{center}
	The linear form
	\begin{center}
		$df_a : h \in  \R^{n} \rightarrow  df_a(h) \in \R$
	\end{center}
	is called the differential of f at $a$.
	If $f : D_f \subseteq \R^{n} \rightarrow \R$ is differentiable at $a \in D_f$ , then it is continuous at $a$.
\end{Def}

\begin{Rem}
	\qquad\par The assumption that $a$ is an interior point of $D_f$ guarantees the uniqueness of the differential $df_a$ when it exists.
\end{Rem}
\subsection{Directional derivative}
If $f : D_f \subseteq  \R^{n} \rightarrow \R$ is differentiable at $a \in D_f$ , one can compute the (directional) derivative of $f$ in the direction $u \neq 0$:
\begin{center}
	$\ds \lim_{t\rightarrow 0} \fra{f(a +tu)-f(a)}{t} = df_a(u)$
\end{center}
It can happen that $f$, while not differentiable at $a \in D_f$, nevertheless admits directional derivatives in directions $u  \neq 0$.

\begin{Def}
	\qquad\par Subject to its existence, we call the partial derivative
	of $f$ at the point $ a \in D_f$, denoted $\fra{\partial f}{\partial x_i}(a)$, the directional derivative of $f$ at $a$ in the direction of the $i$-th basis vector $e_i$ ($|e_i| = 1$)
	\begin{center}
		$\fra{\partial f}{\partial x_i}(a) := \ds \lim_{t\rightarrow 0} \fra{f(a +te_i)-f(a)}{t} = df_a(e_i) $
	\end{center}
	Every $a \in \R^{n} $ is interior to  $\R^{n} $  ($\R^{n} $ is open). Hence, if $\varphi : \R^{n}  \rightarrow \R$
	is a linear form on $\R^{n} $, the relation
	\begin{center}
		$\varphi(x)-\varphi(a) = \varphi(x-a)$
	\end{center}
	together with the uniqueness of the differential at $a \in  \R^{n}$ imply $d\varphi_a = \varphi$.
	If $\varphi = p^{i} : x \in \R^{n}\rightarrow  x_i$ is the projection onto the $i$-th component, we write $dp^{i}_a = dx_i$, so that
	\begin{center}
		$df_a(h)=\ds \sum_{i=1}^{n}h_idf_a(e_i) = \sum_{i=1}^{n}h_i\fra{\partial f}{\partial x_i}(a) = \left\{\ds \sum_{i=1}^{n}\fra{\partial f}{\partial x_i}(a)dx_i\right\}(h)$, $\forall h\in \R^{n} $
	\end{center}
	that is:
	\begin{center}
		$df_a = \ds \sum_{i=1}^{n}\fra{\partial f}{\partial x_i}(a)dx_i $
	\end{center}
\end{Def}

\begin{Theo}
	\qquad\par If the partial derivatives $\fra{\partial f}{\partial x_i}$ , $i = 1, \dots{}, n$ , of $f : Df \subseteq
	\R^{n} \rightarrow \R$ are well defined on a subset $E \subseteq D_f$ and if the maps
	\begin{center}
		$\fra{\partial f}{\partial x_i} : E \rightarrow \R$ , $x \rightarrow \fra{\partial f}{\partial x_i}(x) $
	\end{center}
	are continuous on $E$, then f is differentiable on $E$.
\end{Theo}
\subsection{Gradient}
\begin{Def}
	\qquad\par If $f : D_f \subseteq \R^{n} \rightarrow \R$ is differentiable at $a\in D_f$, the gradient of $f$ at the point a is the vector:
	\begin{center}
		$gradf(a) := \ds \sum_{i=1}^{n}\fra{\partial f}{\partial x_i}(a)e_i$
	\end{center}
	In particular:
	\begin{center}
		$df_a(h) = (gradf(a).h) $, $\forall h \in  \R^{n} $
	\end{center}
	The gradient vector is an intrinsic quantity, which exists independently of any
	coordinate system.
\end{Def}
\begin{Theo}
	\qquad\par If $\varphi :  \R^{n}  \rightarrow \R$ is a (continuous) linear
	form on $ \R^{n}$, then there exists $\omega \in  \R^{n}$, $\omega \neq 0$ such that
	\begin{center}
		$\varphi(h) = \omega.h$, $\forall h \in  \R^{n}$
	\end{center}
\end{Theo}

\begin{Rem}
	\qquad\par To every map $ f : D_f \subseteq \R^{n} \rightarrow \R$ we associate its graph
	\begin{center}
		$\{(x,f(x)) / x\in D_f\} \subset \R^{n+1}$
	\end{center}
	which is a subset of $ \R^{n+1}$. If, moreover, $f$ is differentiable at $a \in D_f$, we can write, in a neighborhood $U$ of $a$:
	\begin{center}
		$f(x) = f(a) +(gradf(a).x-a)+\varepsilon(x-a)$
	\end{center}
	where
	\begin{center}
		$\ds \lim_{x\rightarrow a} \fra{\varepsilon(x-a)}{|\varepsilon(x-a)|} = 0$
	\end{center}
	Then, the set
	\begin{center}
		$\left\{ (x,x_{n+1} =f(a)+(gradf(a).x-a) / x\in \R^{n} )\right\} \subset \R^{n+1}$
	\end{center}
	is the hyperplane (= $n$-dimensional vector subspace of $\R^{n+1}$) tangent to the graph of $f$ at $(a, f(a))$. The vector $ gradf(a)$ is the vector normal to the graph of $f$ at $(a, f(a))$.
	\par The tangent hyperplane to the surface $x_{n+1} = f(x)$ generalizes the notion of a tangent to the curve $x_2 = f(x_1)$.

\end{Rem}
\subsection{Higher-order partial derivatives}
If $f : D_f \subseteq \R^{n} \rightarrow \R$ is differentiable on an open set $U \subset D_f$ (every $x \in U$
is interior to $U$), one can study the continuity and differentiability of the maps
\begin{center}
	$ \fra{\partial f}{\partial x_i} : U \subset \R^{n} \rightarrow \R $ , $x \rightarrow\fra{\partial f}{\partial x_i}(x) $
\end{center}

\begin{Def}
	\qquad\par If $\fra{\partial f}{\partial x_i}$
	is differentiable at $a \in U $, the second-order partial derivative
	of f at $a \in U $ is the quantity
	\begin{center}
		$\fra{\partial^{2} f}{\partial x_j\partial x_i}(a) = \fra{\partial}{\partial x_j}(\fra{\partial f}{\partial x_i}) |_{x=a}$
	\end{center}
	If the second-order partial derivatives of $f : D_f \subseteq \R^{n}  \rightarrow \R$ exist and are
	continuous on an open set $U \subset \R^{n}$, then (Schwarz's lemma):
	\begin{center}
		$\fra{\partial^{2} f}{\partial x_j\partial x_i}(x)  = \fra{\partial^{2} f}{\partial x_i\partial x_j}(x) $ $\forall x \in U$
	\end{center}
	These continuous partial derivatives allow us to define the second-order
	differential of $f$ on $U$:
	\begin{center}
		$ d^{2}f_a = \ds \sum_{i,j=1}^{n}\fra{\partial^{2} f}{\partial x_i\partial x_j}(a)dx_idx_j : \R^{n}\times \R^{n} \rightarrow \R $, $(h,k) \rightarrow \ds \sum_{i,j=1}^{n}\fra{\partial^{2} f}{\partial x_i\partial x_j}(a)h_ih_j$
	\end{center}
	The second-order differential of $f$ at $a$, denoted $d^{2}f_a$, is a symmetric
	bilinear form on $\R^{n} $ .
	\subsection{Maps $\R^{n} \rightarrow \R^{m}$}
	Everything stated above generalizes to the case of $ f :\R^{n} \rightarrow \R^{m}$ with associated vector map:
	\begin{center}
		$f : D_f \subseteq \R^{n} \rightarrow \R^{m}$, $x \rightarrow f(x) = \ds \sum_{\mu=1}^{ m} f_{\mu}(x)e_{\mu}$.
	\end{center}
	\par A map $f : D_f \subseteq \R^{n}\rightarrow\R^{m}$ is differentiable at $a \in D_f$ if its
	components $f_{\mu}$ are differentiable at $a$, and then
	\begin{center}
		$df_a := \ds \sum_{\mu =1}^{m} (df_{\mu})_{a}e_{\mu} :  \R^{n} \rightarrow \R^{m}$
	\end{center}
	is a linear map $\R^{n} \rightarrow \R^{m}$, whose matrix in the canonical bases
	of $\R^{n}$,$\R^{m}$ is
	\begin{center}
		$J_{f}(a) := $ $\begin{pmatrix} \fra{\partial f_1}{\partial x_1}(a)& \dots{} &  \fra{\partial f_1}{\partial x_n}(a)\\
			\vdots & \ddots &\vdots \\
			\fra{\partial f_m}{\partial x_1}(a)& \dots{} & \fra{\partial f_m}{\partial x_n}(a) \end{pmatrix}$
	\end{center}
	called the Jacobian matrix of $f$ at the point $a$. \\
	In particular:
	\begin{center}
		$\forall h \in \R^{n} $, $df_a(h) = \ds \sum_{\mu=1}^{m}(gradf_{\mu}(a).h)e_{\mu}=\ds \sum_{\mu =1}^{m} \left\{\ds \sum_{i=1}^{n}\fra{\partial f_{\mu}}{\partial x_i}(a)h_i\right\}e_{\mu}$
	\end{center}
\end{Def}

\begin{Theo}
	\qquad\par
	Let $f : \R^{n} \rightarrow \R^{m}$ be differentiable at $a \in D_f$ and let $g : \R^{m} \rightarrow \R^{l}$ be differentiable at $b = f(a) \in D_g$. Then the composite map
	$gof : \R^{n} \rightarrow \R$ is differentiable at $a$, with differential given by
	\begin{center}
		$\overrightarrow{d(gof)}_a = \vec{d_g}_{f(a)} o \vec{df}_a$
	\end{center}
	\par The Jacobian matrix $J_{gof}(a)$ is the `product' of the Jacobian matrices of $g$ and $f$:
	\begin{center}
		$J_{gof}(a) = J_{g}(f(a))J_{f}(a)$
	\end{center}

\end{Theo}
If $n = l = 1$, one checks that
\begin{center}
	$(gof)'(a) = \ds \sum_{\mu=1}^{m}\fra{\partial g}{\partial y_{\mu}}(f(a))f_{\mu}'(a) $
\end{center}
\section{Taylor's Formulas}
\subsection{Taylor's formula with integral remainder}
\subsubsection{Real-valued function of a real variable}

\begin{Theo}
	\qquad\par Let $f \in \mathcal{C}^{p+1} (I,\R)$ and $a , b=a+h \in I$; then\par
	\begin{eqnarray*}
		f(a+h)= f(a)+\ds \sum_{k=1}^{p}\fra{h^{k}}{k!}f^{(k)}(a) +\fra{h^{p+1}}{p!} \int_{0}^{1} (1-t)^{p}f^{(p+1)}(a+th)dt
	\end{eqnarray*}
\end{Theo}
\subsubsection{Function of a real variable with values in a Banach space}
\begin{Lem}
	\qquad\par Let $I$ be an open subset of $\R$, $F$ a Banach space and $g : I \rightarrow F$ a function differentiable $(n + 1)$
	times. Denote by $g^{(p)}$ its successive derivatives, $p \in \{1, \dots{}, n+1\}$. Then, for every $t \in I $ we have
	\begin{eqnarray*}
		\fra{d}{dt}\left(g(t)+\ds \sum_{p=1}^{n}\fra{(1-t)^{p}}{p!}g^{(p)}(t)\right) = \fra{(1-t)^{n}}{n!} g^{(n+1)}(t)
	\end{eqnarray*}
\end{Lem}

\begin{Prop}
	\qquad\par Let $a, b \in \R$, $a \leq  b$, and $F$ a Banach space. Then the Riemann integral over the segment $[a, b]$ defines a continuous linear map on the space $\got{C} ([a, b]; F)$ of functions
	continuous on $[a, b]$ with values in $F$, equipped with the sup norm. For every $g \in \got{C} ([a, b]; F)$, the Riemann integral of $g$ over the segment $[a, b]$, denoted $\ds \int_{a}^{b} g(t)dt$ , satisfies the inequality
	\begin{center}
		$\ds \|\int_{a}^{b} g(t)dt\| \leq \int_{a}^{b} \|g(t)\|dt \leq (b-a)\max_{t \in [a, b] } \|g(t)\|$
	\end{center}
	For all $x, y \in [a, b]$, we have by definition
	\begin{center}
		$\ds \int_{x}^{y} g(t)dt = - \int_{y}^{x} g(t)dt$
	\end{center} and hence $\ds \int_{x}^{x} g(t)dt = 0$
	\begin{center}
		$	 \ds \int_{x}^{y} g(t)dt = \int_{x}^{z} g(t)dt + \int_{z}^{y} g(t)dt $
	\end{center}
	for every $z \in [a, b]$. Moreover, the map $y\mapsto   \ds \int_{a}^{y} g(t)dt$ is differentiable and its derivative is $g$.
	Conversely, for every antiderivative $G$ of $g$, we have
	\begin{center}
		$G(y)-G(x) = \ds \int_{x}^{y} g(t)dt$
	\end{center}
\end{Prop}
\begin{Rem}
	\qquad\par If $F$ has finite dimension, $F = \R^{q}$ say, then $\ds \int_{a}^{b} g(t)dt$ is simply the
	vector whose components are
	$\ds \int_{a}^{b} g_i(t)dt$, where the $g_i$, $i \in \left\{1, \dots{}, n\right\}$, are the components of $g$ in the canonical basis.
\end{Rem}
\begin{coro}
	\qquad\par If $I$ is an open interval of $\R$ containing $[0, 1]$, $F$ is a Banach space and
	$f : I \rightarrow F$ is a function of class $\got{C}^{(n+1)}$, then for every $(x, h) \in U \times E$ such that the segment
	$[x, x + h]$ is contained in $U$,
	\begin{eqnarray*}
		f(x+h)= f(x)+\ds \sum_{p=1}^{n} \fra{1}{p!}d^{p}f_x(h^{[p]}) + \int_{0}^{1} \fra{(1-t)^{n}}{n!}d^{n+1}f_{x+th}(h^{[n+1]})dt
	\end{eqnarray*}
\end{coro}

\begin{Rem}
	\qquad\par This last formula, at order $2$ with $n = 1$, reads
	\begin{eqnarray*}
		f(x+h) = f(x)+df_x(h)+ \ds \int_{0}^{1}d^{2}f_{x+th}(h,h)dt
	\end{eqnarray*}
\end{Rem}
\subsection{Taylor-Lagrange formula}
\subsubsection{Function of a real variable with values in a Banach space}
\begin{Prop}
	\qquad\par If $I$ is an open interval of $\R$ containing $[0, 1]$, $F$ a Banach space and $g :
	I \rightarrow F$ a function differentiable $(n + 1)$ times such that
	\begin{center}
		$\|g^{(n+1)}(t)\| \leq M$ for every $t \in [0,1]$
	\end{center}
	then
	\begin{center}
		$\|g(1)-g(0) -\ds \sum_{p=1}^{n} \fra{1}{p!}g^{(p)}(0) \| \leq \fra{M}{(n+1)!}$
	\end{center}

\end{Prop}

\subsubsection{Function from a Banach space to a Banach space}

\begin{Theo}
	\begin{enumerate}
		\qquad\par 	\item Let $U$ be an open subset of a Banach space $E$ and let $F$ be a Banach space,
		\item Let $(x, h) \in U \times E$ be such that the segment $[x, x + h]$ is contained in U, and
		\item Let $f : U \rightarrow F$ be a function differentiable $(n + 1)$ times such that
		\begin{center}
			$\max_{y \in [x,x+h] } \|d^{n+1}f_y\|_{\got{L}_{n+1}(E,F)} \leq M$
		\end{center}
		then
		\begin{center}
			$\| f(x+h)-f(x)-\ds \sum_{p=1}^{n}\fra{1}{p!}d^{p}f_x(h^{[p]})\| \leq \fra{M}{(n+1)!}\|h\|^{n+1}$
		\end{center}
	\end{enumerate}

\end{Theo}
This last inequality, which generalizes the mean value inequality, is known as
Taylor's formula with Lagrange remainder; here, however, the remainder is only known through an
upper bound, unlike the integral remainder, which is exact.
\subsection{Taylor-Young formula}
This formula holds under weaker hypotheses and, for that reason, gives
only a local result.
\begin{Theo}
	\qquad\par If $U$ is an open subset of a Banach space $E$, if $F$ is a Banach space, if
	$f : U \rightarrow F$ is a function differentiable $n$ times at $x \in U$, then
	\begin{center}
		$\|f(x+h)-f(x)- \ds \sum_{p=1}^{n}\fra{1}{p!}d^{p}f_x(h^{[p]})\| =o(\|h\|^{n}) $
	\end{center}
\end{Theo}
\begin{Rem}
	\qquad\par In the statement of this theorem, the Landau notation $o$ means that the left-hand
	side, divided by $\|h\|^{n}$, tends to $0$ as $h$ tends to $0$. This is therefore a local result, which gives information about the behavior of $f$ only in a neighborhood of $x$.
\end{Rem}
\subsection{Polytope}
In geometry, a polytope is the generalization, to arbitrary dimension, of the notion of a polygon in two dimensions and a polyhedron in three dimensions. It is the convex hull of a finite set of points of the space.
\par
Let $P$ be a subset of Euclidean space $\R^n$ \par
\begin{enumerate}
	\item  ${\displaystyle P}$ is a polyhedron if it is an intersection of finitely many half-spaces bounded by affine hyperplanes, i.e. $ {\displaystyle P=\{x\in \mathbb {R} ^{n}\mid Ax\leq b\}}$

	where ${\displaystyle A\in \mathbb {R} ^{m\times n}}$,
	\item The set ${\bar P}$  defined by  $ \bar{P}=\left\{x\in \mathbb {R} ^{n}~\left|~x=\sum _{i}\lambda _{i}x_{i},\,\sum _{i}\lambda _{i}=1,\,\lambda _{i}\geq 0\right.\right\}$

	where $x_i\in\mathbb{R}^n$ for a finite number of indices $i$, is a polytope.
\end{enumerate}
\begin{Rem}
	\qquad\par Every polytope is a bounded polyhedron (and, by the Minkowski-Weyl theorem, the converse also holds: every bounded polyhedron is a polytope).
\end{Rem}

	\chapter{Non-Parametric Regression}
	\section{Importance of non-parametric regression
}
\qquad\par
\subsection{Regression model and $L_2$ risk}
In regression analysis, one considers a random vector $(X,Y)$, where $X$ takes values in $\R^d$ and $Y$ takes values in $\R$, and one is interested in how the value of the so-called response variable $Y$ depends on the value of the observation vector $X$. This means that we want to find a (measurable) function $f : \R^d\longrightarrow\R$ such that $f(X)$ is a ``good approximation of $Y$'', i.e. $f(X)$ should be close to $Y$ in some sense, which amounts to making $|f (X)-Y |$ ``small''. Since $X$ and $Y$ are random vectors, $|f (X) - Y |$ is also random, and therefore the meaning of ``small $|f (X)- Y |$'' is not clear. This issue can be resolved by introducing what is called the $L_2$ risk, or mean squared error, of $f$, $E|f (X) -Y |^2$, and requiring it to be as small as possible.\par
Although it seems natural to use the expectation, it is not obvious why one should want to minimize the expected squared distance between $f(X)$ and $Y$ rather than, more generally, the $L_p$ risk $E|f (X) -Y |^p$ for some $p \geq 1$ (in particular $p = 1$). There are two reasons to consider the $L_2$ risk. First, as we shall see, this simplifies the mathematical treatment of the whole problem. For example, as shown below, the function that minimizes the $L_2$ risk can be derived explicitly. Second, and more importantly, trying to minimize the $L_2$ risk naturally leads to estimates that can be computed quickly.\par
We are therefore interested in a (measurable) function $m^* : \R^d\longrightarrow\R$ such that \begin{eqnarray*}
	E|m^*(X) - Y |^2 =\min_{f:\R^d\longrightarrow\R} E|f (X) - Y |^2
\end{eqnarray*} .
\par Such a function can be obtained explicitly as follows.
\begin{eqnarray*}
	m(x) = E\left\{Y |X = x\right\}
\end{eqnarray*}
is the regression function. We now show that the regression function minimizes the $L_2$ risk. Indeed, for an arbitrary $f : \R^d\longrightarrow\R$, we have
\begin{eqnarray*}
	E|f (X)- Y |^2
	&=& E|f (X)-m(X) + m(X)- Y |^2\\
	&=& E|f (X) - m(X)|^2 + E|m(X)-Y |^2,
\end{eqnarray*}
where we use
\begin{eqnarray*}
	E \left({\left(f(X)-m(X)\right)(m(X)-Y )}\right)
	&=& E\left\{E \left\{(f (X)-m(X))(m(X)-Y )| X\right\}\right\}\\
	&=& E\left\{\left(f (X)- m(X)\right)E{m(X)-Y |X}\right\}\\
	&=&E\left\{(f (X)- m(X))(m(X)- m(X))\right\}\\
	&=& 0
\end{eqnarray*}

Hence,
\begin{eqnarray}
	E|f(X)-Y |^2 =\int_{\R^d}|f (x)-m(x)|^2\mu(dx) + E|m(X)-Y |^2 ,
\end{eqnarray}
where $\mu$ denotes the distribution of $X$. The first term is called the $L_2$ error of $f$. It is always non-negative and is zero if $f(x) = m(x)$. Consequently, $m^*(x) = m(x)$, i.e. the optimal approximation (with respect to the $L_2$ risk) of $Y$ by a function of $X$ is given by $m(X)$.
\qquad\par In applications, the distribution of $(X, Y )$ (and hence also the regression function) is generally unknown. It is therefore impossible to predict $Y$ using $m(X)$. But it is often possible to observe data drawn from the distribution of $(X, Y )$ and to estimate the regression function from this data.\par
To be more precise, let $(X, Y ), (X_1 , Y_1 ), (X_2 , Y_2 ),\cdots,$ denote independent and identically distributed (i.i.d.) random variables with $EY^2 <\infty$. Let
$\mathcal{D}_n$ be the data set defined by:\par
$\mathcal{D}_n=\left\{(X_1,Y_1),\cdots,(X_n,Y_n)\right\}$\par
In the problem of estimating a regression function, we want to use the data $\mathcal{D}_n$ to construct an estimate $m_n : \R^d\longrightarrow\R$ of the regression function $m$. Here, $m_n(x)=m_n(x,\mathcal{D}_n)$ is a measurable function of $x$ and of the data.
For simplicity, we will suppress $\mathcal{D}_n$ in the notation and write $m_n(x)$ instead of $m_n(x,\mathcal{D}_n)$.
\qquad\par In general, estimates will not be equal to the regression function. To compare different estimates, we need an error criterion that measures the difference between the regression function and an arbitrary estimate $m_n$.
In the literature, several distinct error criteria are used: first, the pointwise error, \par
$|m_n(x)- m(x)|$ for some fixed $x\in\R^d$; second, the supremum-norm error,\par
$\|m_n- m\|_\infty=\ds\sup_{x\in C}|m_n(x)- m(x)|$ for some fixed $C\subseteq\R^d$,
which is mostly used for $d = 1$, where $C$ is a compact subset of $\R$; and third, the $L_p$ error,\par
$\ds\int_C|m_n(x)-m(x)|^pdx$\par
where the integration is with respect to Lebesgue measure, $C$ is a fixed subset of $\R^d$, and $p\geq 1$ is arbitrary ($p=2$ is often used).\par
One of the key points we want to emphasize is that the motivation for introducing the regression function naturally leads to an $L_2$ error criterion for measuring the performance of an estimate of the regression function. Recall that the main goal was to find a function $f$ such that the $L_2$ risk $E|f (X) -Y |^2$ is small. The minimal value of this $L_2$ risk is $E|m(X)-Y |^2$,
and it is attained by the regression function $m$. Similarly to the previous subsection, one can show that the $L_2$ risk $E\left\{|m_n(X)-Y|^2|\mathcal{D}_n\right\}$ of an estimate $m_n$ satisfies
\begin{eqnarray}
	E\left\{|m_n(X)-Y|^2|\mathcal{D}_n\right\}=\int_{\R^d}|m_n(x)-m(x)|^2\mu(dx)+E|m(x)-Y|^2
\end{eqnarray}
Thus the $L_2$ risk of an estimate $m_n$ is close to the optimal value if and only if the $L_2$ error
\begin{eqnarray}
	\int_{\R^d}|m_n(x)-m(x)|^2\mu(dx)
	\label{e1}
\end{eqnarray}
is close to zero. Consequently, we will use the $L_2$ error (1.3) to measure the quality of an estimate, and we will study estimates for which this $L_2$ error is small.

\subsection{Parametric and non-parametric estimation}

\qquad\par The classical approach to estimating a regression function is so-called parametric regression estimation. Here one assumes that the structure of the regression function is known and depends only on finitely many parameters, and one uses the data to estimate the (unknown) values of these parameters.
\qquad\par Linear regression estimation is an example of this type of estimate. In linear regression, one assumes that the regression function is a linear combination of the components of $x =\left(x^{(1)},\cdots,x^{(d)}\right)^T$, i.e. $\ds m\left(x^{(1)},\cdots,x^{(d)}\right)=a_0+\sum_{i=1}^{d}a_ix^{(i)}$ $(\left(x^{(1)},\cdots,x^{(d)}\right)^T\in\R^d)$
\par for some unknown $a_0 ,\cdots , a_d\in\R$. One then uses the data to estimate these parameters, for example by applying the least-squares principle, in which the coefficients $a_0 ,\cdots , a_d\in\R$ of the linear function are chosen to best fit the data:
\begin{eqnarray*}
	(\tilde{a}_0,\cdots,\tilde{a}_d)=\ds arg \min_{a_0,\cdots,a_d\in\R^d}\left\{\frac{1}{n}\sum_{j=1}^{n}\left|Y_j-a_0-\sum_{i=1}^{d}a_iX_j^{(i)}\right|^2\right\}
\end{eqnarray*}
Here $X_j^{(i)}$ denotes the $i$-th component of $X_j$, and $\ds z=arg \min_{x\in D}f(x)$ is shorthand for $z\in D$ and $f(z)=\ds \min_{x\in D}f(x)$. Finally, the estimate is defined by:
\begin{eqnarray*}
	\tilde{m}_n(x)=\tilde{a}_0+\ds\sum_{i=1}^{d}\tilde{a}_ix^{(i)} \textbf{     } ((x^{(1)},\cdots,x^{(d)})^T\in\R^d)
\end{eqnarray*}

Parametric estimates generally depend on only a few parameters, so they are suitable even for small sample sizes $n$, provided the parametric model is chosen appropriately. Moreover, they are often easy to interpret. For instance, in a linear model (when $m(x)$ is a linear function), the absolute value of the coefficient $\tilde{a}_i$ indicates the influence of the $i$-th component of $X$ on the value of $Y$, and the sign of $\tilde{a}_i$ describes the nature of this influence (increase or decrease in the value of $Y$).
\qquad\par However, parametric estimates have a major drawback. Whatever the data, a parametric estimate cannot approximate the regression function better than the best function having the assumed parametric structure.
For example, a linear regression estimate will produce a large error for every sample size if the true underlying regression function is not linear and cannot be well approximated by linear functions.
\qquad\par For univariate $X$, one can often use a plot of the data to choose an appropriate parametric estimate. But this is not always possible, as we now illustrate using simulated data. It
consists of $n = 200$ points such that $X$ is standard normal restricted to $[-1, 1]$, i.e. the density of $X$ is proportional to the standard normal density on $[-1, 1]$ and is zero elsewhere. The regression function is piecewise polynomial:
\begin{center}
	$m(x)=\begin{cases}
		\frac{(x+2)^2}{2}  \textbf{   if  } -1\leq x < -0.5\\
		\frac{x}{2}+0.875  \textbf{   if  } -0.5\leq x< 0\\
		-5(x-0.2)^2+1.075  \textbf{   if  } 0< x \leq 0.5\\
		x+0.125            \textbf{   if  } 0.5\leq x<1.
	\end{cases}$
\end{center}

\par Given $X$, the conditional distribution of $Y- m(X)$ is normal with mean zero and standard deviation $\sigma (X) = 0.2-0.1\cos(2\pi X)$.

\begin{figure}[h]
	\begin{center}
		\includegraphics[scale=0.5]{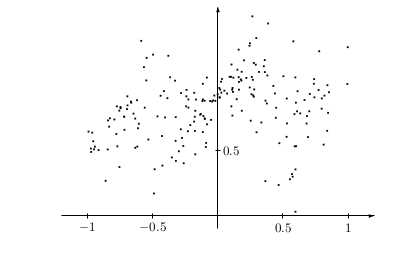}
		\caption{Simulated data points}
		\label{f1}
	\end{center}

\end{figure}

\begin{figure}[h]
	\begin{center}
		\includegraphics[scale=0.5]{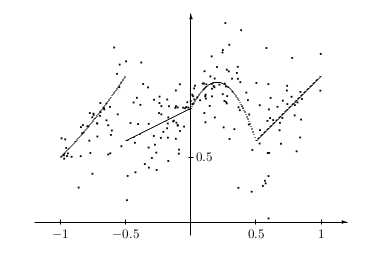}
		\caption{Data points and regression function.}
		\label{f2}
	\end{center}
\end{figure}

\begin{figure}[h]
	\begin{center}
		\includegraphics[scale=0.5]{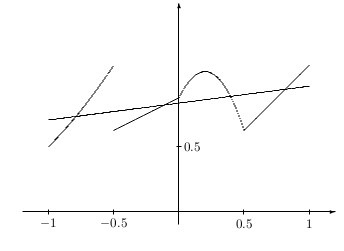}
		\caption{Linear regression estimate.}
		\label{f3}
	\end{center}
\end{figure}

Figure \ref{f1} shows the data points. In this example, the human eye cannot tell from the data points what the regression function looks like. In figure \ref{f2}, the data points are plotted together with the regression function.
In figure \ref{f3}, a linear estimate is fitted to this simulated data. It is clear that a linear function is not a good approximation of the regression function.\par
Moreover, for multivariate $X$, there is no easy way to visualize the data. Thus, especially for multivariate $X$, it is not obvious how to choose a
correct form for a parametric estimate, and an incorrect form will lead to a poor estimate.
This inflexibility regarding the structure of the regression function is avoided by so-called non-parametric regression estimates.
\subsection{Mode of convergence -- rate of convergence -- adaptation}
\subsubsection{Mode of convergence}
We now define the modes of convergence of regression estimates that we will study in this thesis.
The first and weakest property that an estimate should have is that, as the sample size increases, it should converge to the quantity being estimated, i.e. the error of the estimate should converge to zero as the sample size tends to infinity. Estimates having this property are said to be consistent.
To measure the error of a regression estimate, we use the $L_2$ error.
\begin{Def}
	\qquad\par A sequence of regression function estimates $\left\{m_n \right\}$ is said to be \textbf{weakly consistent} for a given distribution of $(X,Y)$ if:\\ $\ds\lim_{n\longrightarrow\infty}E\left\{\int(m_n(x)-m(x))^2\mu(dx)\right\}=0$
\end{Def}
\begin{Def}
	\qquad\par A sequence of regression function estimates $\left\{m_n \right\}$ is said to be \textbf{strongly consistent} for a given distribution of $(X,Y)$ if:\\
	$\ds\lim_{n\longrightarrow\infty}E\left\{\int(m_n(x)-m(x))^2\mu(dx)\right\}=0$ with probability 1.
\end{Def}
\qquad\par It may happen that an estimate of the regression function is consistent for a certain class of distributions of $(X, Y )$, but not for others. It is clearly desirable to have estimates that are consistent for a large class of distributions. We are interested in properties of $\left\{m_n \right\}$ that hold for all distributions of $(X, Y )$, i.e. distribution-free or universal properties. The concept of universal consistency is important
in non-parametric regression because the mere use of a non-parametric estimate is normally a consequence of a partial or total lack of information about the distribution of $(X, Y )$. Since in many situations one has
no prior information about the distribution, it is essential to have estimates that perform well for all distributions. This very strong requirement of universal goodness is formulated as follows:
\begin{Def}
	\qquad\par A sequence of regression function estimates $\left\{m_n \right\}$ is
	said to be \textbf{weakly universally consistent} if it is weakly consistent for all distributions of $(X,Y)$ with $E\left\{Y^2\right\}<\infty$.
\end{Def}

\begin{Def}
	\qquad\par A sequence of regression function estimates $\left\{m_n \right\}$ is
	said to be \textbf{strongly universally consistent} if it is strongly consistent for all distributions of $(X,Y)$ with $E\left\{Y^2\right\}<\infty$.
\end{Def}
\subsubsection{Rate of convergence}

\qquad\par If an estimate is universally consistent, then, whatever the true underlying distribution of $(X, Y )$, the $L_2$ error of the estimate converges to zero as the sample size tends to infinity. But this says nothing about how fast this happens. Clearly, it is desirable to have estimates for which the $L_2$ error converges to zero as fast as possible.\par
To decide on the rate of convergence of an estimate $m_n$, we examine the expectation of the $L_2$ error,\par
\begin{eqnarray}
	E\left\{\int|m_n(x)-m(x)|^2\mu(dx)\right\}
	\label{e2}
\end{eqnarray}
\qquad\par A natural question to ask is whether there exist estimates for which \ref{e2} converges to zero at some fixed, non-trivial rate, for all distributions of $(X,Y)$. Unfortunately, no such estimates exist, i.e. for any estimate, the rate of convergence can be arbitrarily slow. In order to obtain non-trivial rates of convergence, one must restrict the class of distributions, for example by imposing regularity assumptions on the regression function.\par
In this part, we define classes $F_p$ of distributions of $(X,Y)$ for which the corresponding regression function satisfies a certain smoothness condition depending on a parameter $p$. \par
We then use the classical minimax approach to define the optimal rate of convergence for such classes $F_p$. This means that we will try to minimize the maximal value of \ref{e2} within the class $F_p$ of distributions of
$(X,Y)$, i.e. we examine
\begin{eqnarray}
	\ds\inf_{\tilde{m}_n}\sup_{(X,Y)\in F_p}E\left\{\int|\tilde{m}_n(x)-m(x)|^2\mu(dx)\right\}
	\label{e3}
\end{eqnarray}
where the infimum is taken over all estimates $\tilde{m}_n$. We are interested in optimal estimates $m_n$, for which the maximal value of \ref{e2} over $F_p$,
i.e.,
\begin{eqnarray}
	\ds\sup_{(X,Y)\in F_p}E\left\{\int|m_n(x)-m(x)|^2\mu(dx)\right\}
	\label{e4}
\end{eqnarray}
is close to \ref{e3}\par
To simplify our analysis, we will examine only the asymptotic behavior of \ref{e3} and \ref{e4}, i.e. we determine the rate at which \ref{e3} tends to zero as the sample size tends to infinity, and we construct estimates that achieve (up to a constant factor) the same rate of convergence.\par
For the classes $F_p$, where $m$ is $p$ times continuously differentiable, the optimal rate of convergence is $n^{-\dfra{2p}{2p+d}}$.

\qquad\par Let $\mathcal{D}$ be a class of distributions $(X,Y)$. For data $\mathcal{D}_n=\left\{(X_1,Y_1),\cdots,(X_n,Y_n)\right\}$, an arbitrary regression estimate is denoted by $m_n$.
\begin{Def}
	\qquad\par Let $(a_n)_{n\in\mathbb{N}}$ be a sequence of strictly positive numbers.
	\begin{dinglist}{93}
		\item  $(a_n)_{n\in\mathbb{N}}$ is called a \textbf{lower minimax rate of convergence} for the class of distributions $\mathcal{D}$ if:\par 	$\displaystyle\lim_{n\longrightarrow\infty}\inf_{m_n}\sup_{(X,Y)\in\mathcal{D}}\dfrac{E\int\left|m_n(x)-m(x)\right|^2\mu(dx)}{a_n}=C_1$, where $C_1$ is a strictly positive real number.

		\item The sequence is \textbf{an optimal rate of convergence} for the class of distributions if:
		\par
		$\displaystyle\lim_{n\longrightarrow\infty}\sup_{(X,Y)\in\mathcal{D}}\dfrac{E\int\left|m_n(x)-m(x)\right|^2\mu(dx)}{a_n}=C_2$, where $C_2$ is a strictly positive real number.
		\item The sequence is called \textbf{a minimax-optimal rate of convergence} if it is both \textbf{a lower minimax rate of convergence and an optimal rate of convergence}.
	\end{dinglist}
\end{Def}
\qquad\par We will establish rate-of-convergence results for classes of distributions
for which the regression function satisfies the following smoothness condition:
\begin{Def}
	\qquad\par  Let $C$ be a strictly positive real constant, and let $p$, $q$ and $s$ be reals such that $p=q+s$, where $q\in \mathbb{N}$ and $0 < s \leqslant 1$.
	\qquad\par A function $m:\mathbb{R}^d\longrightarrow\mathbb{R}$ is said to be $(p, C)$-smooth if, for every $\alpha=(\alpha_1,\cdots,\alpha_d)\in \mathbb{N}^d$ with $\displaystyle\sum_{i=1}^{d}\alpha_i=q$, the partial derivative $\dfrac{\partial^qm}{\partial x_1^{\alpha_1}\cdots\partial x_d^{\alpha_d}}$ exists and satisfies:\par  $\left|\dfrac{\partial^qm}{\partial x_1^{\alpha_1}\cdots\partial x_d^{\alpha_d}}(x)-\dfrac{\partial^qm}{\partial x_1^{\alpha_1}\cdots\partial x_d^{\alpha_d}}(z)\right|\leqslant C||x-z||^s$ for all $x,z\in\mathbb{R}^d$,\par  where $||.||$ denotes the Euclidean norm.
\end{Def}

\subsubsection{Adaptation}
Often, estimates that achieve the minimax optimal rate of convergence for a given class $F_{p_0}$ of distributions (where, for example, $m$ is $p_0$ times continuously differentiable) require knowledge of $p_0$ and are perfectly tailored to this class of distributions. Consequently, they do not achieve the optimal rate of convergence for other classes $F_p$, $p\ne p_0$.\par
If, in an application, one could determine to which class of distributions the true underlying distribution belongs, one could then choose the class with the best rate of convergence (which will be the smallest class in the case of nested classes), and choose an estimate achieving the minimax optimal rate of convergence within that class. This, however, would require knowing the regularity of the regression function. In applications, such knowledge is generally not available, and unfortunately it is not possible to use the data to decide on the regularity of the regression function (at least, no test is known that can determine the smoothness of the regression function, e.g. whether $m$ is continuous or not).\par
Consequently, instead of considering each class $F_p$ of distributions separately and constructing estimates that are optimal for that class only, one tries to construct estimates that achieve the (minimax) optimal, or nearly optimal, rate of convergence simultaneously for many different classes of distributions. Such estimates are called adaptive.

\section{How to construct non-parametric estimates?}
\qquad\par In this section, we give an overview of the different ways of defining non-parametric regression estimates. In subsection \ref{ss1}, we briefly present a few related paradigms for non-parametric regression. For multivariate $X$, there are some special modifications of the resulting estimates due to the so-called ``curse of dimensionality''. These will be described in subsection \ref{ss2}.
\subsection{Some common paradigms \label{ss1}}
In this subsection, we briefly describe four paradigms of non-parametric regression: \textbf{local averaging, local modeling, global modeling (or least squares estimation), and penalized modeling}. \par

\qquad\par Recall that the data can be written in the form
\begin{eqnarray*}
	Y_i=m(X_i)+\epsilon_i
\end{eqnarray*}
where $\ds \epsilon_i=Y_i-m(X_i)$ satisfies $E(\epsilon_i|X_i)=0$. Thus, $Y_i$ can be regarded as the sum of the value of the regression function at $X_i$ and some error $\epsilon_i$, where the expected value of the error is zero. This motivates the construction of estimates \textbf{by local averaging}, i.e. estimating $m(x)$ by averaging the $Y_i$ for which $X_i$ is ``close'' to $x$. Such an estimate may take the form
\begin{eqnarray*}
	m_n(x)=\ds\sum_{i=1}^{n}W_{n,i}(x).Y_i
\end{eqnarray*} where the weights $W_{n,i}(x)=W_{n,i}(x,X_1,\cdots,X_n)\in \R$ depend on $X_1,\cdots,X_n$. Usually, the weights are non-negative, and $W_{n,i}(x)$ is ``small'' if $X_i$ is ``far'' from $x$.\par
An example of such an estimate is the partitioning estimate. Here, one chooses a finite or countably infinite partition $\mathcal{P}_n=\left\{A_{n,1},A_{n,2},\cdots\right\}$ of $\R^d$ consisting of Borel sets $A_{n,j} \subseteq \R^d$, and defines, for $x\in A_{n,j}$, the estimate by averaging the $Y_i$ whose corresponding $X_i$ lie in $A_{n,j}$, i.e. for $x\in A_{n,j}$

\begin{eqnarray}
	m_n(x)=\dfrac{\ds\sum_{i=1}^{n}I_{X_i\in A_{n,j}}Y_i}{\ds\sum_{i=1}^{n}I_{X_i\in A_{n,j}}}
	\label{c1}
\end{eqnarray}

where $I_A$ denotes the indicator function of the set $A$, so
\begin{eqnarray*}
	W_{n,i}(x)=\dfrac{I_{X_i\in A_{n,j}}}{\ds\sum_{i=1}^{n}I_{X_i\in A_{n,j}}}
\end{eqnarray*}
for $x\in A_{n,j}$
\par
Recall that we use the convention $\fra{0}{0}=0$\par
The second example of a local-averaging estimate is the \textbf{Nadaraya-Watson} kernel estimate. Let $K:\R^d\longrightarrow\R_+$ be a function called the kernel function, and let $h > 0$ be a bandwidth. The kernel estimate is defined by: \par
\begin{eqnarray}
	m_n(x)=\dfrac{\ds\sum_{i=1}^{n}K\left(\dfrac{x-X_i}{h}\right)Y_i}{\ds\sum_{i=1}^{n}K\left(\dfrac{x-X_i}{h}\right)}
	\label{c2}
\end{eqnarray}

\begin{eqnarray*}
	W_{n,i}(x)=\dfrac{K\left(\dfrac{x-X_i}{h}\right)}{\ds\sum_{i=1}^{n}K\left(\dfrac{x-X_i}{h}\right)}
\end{eqnarray*}
If one uses the so-called naive kernel (or window kernel),
\begin{eqnarray*}
	K(x)=I_{\left\{\|x\|\leq 1\right\}}
\end{eqnarray*}
then

\begin{eqnarray}
	m_n(x)=\dfrac{\ds\sum_{i=1}^{n}I_{\left\{\|x-X_i\|\leq h\right\}}Y_i}{\ds\sum_{i=1}^{n}I_{\left\{\|x-X_i\|\leq h\right\}}}
\end{eqnarray}
i.e. one estimates $m(x)$ by averaging the $Y_i$ such that the distance between $X_i$ and $x$ is at most $h$.\par
For more general $K:\R^d\longrightarrow\R_+$, one uses a weighted average of the $Y_i$, where the weight of $Y_i$ (i.e. the influence of $Y_i$ on the value of the estimate
at $x$) depends on the distance between $X_i$ and $x$.
\qquad\par Our last example of local-averaging estimates is the $k$-nearest-neighbor estimate. Here, one determines the $k$ $X_i$ closest to $x$ in terms of the distance $\|x-X_i\|$, and estimates $m(x)$ by the average of the corresponding $Y_i$. More precisely, for $x\in\R^d$, let
\begin{eqnarray*}
	\left(X_{(1)}(x),Y_{(1)}(x)\right),\cdots,\left(X_{(n)}(x),Y_{(n)}(x)\right)
\end{eqnarray*}

\begin{figure}[h]
	\begin{center}
		\includegraphics[scale=0.6]{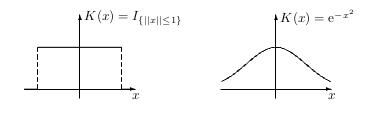}
		\caption{Examples of kernels: window (naive) kernel and Gaussian kernel.}
		\label{knn1}
	\end{center}
\end{figure}

\begin{figure}[h]
	\begin{center}
		\includegraphics[scale=0.6]{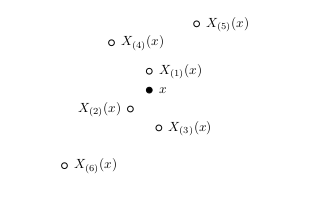}
		\caption{The nearest neighbors of x.}
		\label{knn2}
	\end{center}
\end{figure}
be a permutation of
\begin{eqnarray*}
	(X_1 , Y_1 ),\cdots, (X_n,Y_n)
\end{eqnarray*}
such that \begin{eqnarray*}
	\|x-X_{(1)}(x)\|\leq \cdots\leq \|x-X_{(n)}(x)
\end{eqnarray*}
The $k$-NN estimate is defined by
\begin{eqnarray}
	m_n(x)=\fra{1}{k}\ds\sum_{i=1}^{k}Y_{(i)}(x)
\end{eqnarray}
Here, the weight $W_{n,i}(x)$ equals $\fra{1}{k}$ if $X_i$ is one of the $k$ nearest neighbors of $x$, and equals 0 otherwise.\par
The kernel estimate \ref{c2} can be viewed, from a local standpoint, as a constant fitted to the data. In fact, it satisfies
\begin{eqnarray}
	m_n(x)=arg\ds\min_{c\in\R}\fra{1}{n}\sum_{i=1}^{n}K\left(\dfrac{x-X_i}{h}\right)(Y_i-c)^2
	\label{c3}
\end{eqnarray}

\qquad\par A generalization of this principle leads to the \textbf{local modeling} paradigm: instead of locally fitting a constant to the data, one locally fits a more general function, depending on several parameters. Let $g(.,\left\{a_k\right\}_{k=1}^l):\R^d\longrightarrow\R$ be a function of the parameters $\left\{a_k\right\}_{k=1}^l$. For each $x\in\R^d$, choose the values of these parameters by a local least-squares criterion.
\begin{eqnarray}
	\ds\left\{\tilde{a}_k(x)\right\}^l_{k=1}= arg \min_{\left\{a_k\right\}^l_{k=1}}\fra{1}{n}\sum_{i=1}^{n}K\left(\fra{x-X_i}{h}\right)(Y_i-g(X_i,\left\{a_k\right\}^l_{k=1}))^2
	\label{c4}
\end{eqnarray}

Here, we do not require the minimum in \ref{c4} to be unique. In the case where several points attain the minimum, an arbitrary rule (e.g. flipping a coin) is used to choose one of these points. Evaluate the
function $g$ at these parameters at the point $x$, and use it as an estimate of $m(x)$:
\begin{eqnarray}
	m_n(x)=g\left(x,\left\{\tilde{a}_k(x)\right\}\right)
	\label{c5}
\end{eqnarray}\par
If one chooses $g(x,{c}) = c$ $(x\in\R^d)$, one recovers the Nadaraya-Watson kernel estimate.\par
The most popular example of a local modeling estimate is the local polynomial kernel estimate. Here, one locally fits a polynomial to the data. For example, for $d = 1$, where $X$ is real-valued and
\begin{eqnarray}
	m_n(x)=g\left(x,\left\{a_k\right\}^l_{k=1}\right)=\ds a_kx^{k-1}
\end{eqnarray} is a polynomial of degree $l-1$ (or less) in $x$.
\qquad\par A generalization of the partitioning estimate leads to \textbf{global modeling, or least-squares estimates}. Let $\mathcal{P}_n=\left\{A_{n,1},A_{n,2},\cdots\right\}$ be a partition of $\R^d$, and let $\mathcal{F}_n$ be the set of all functions that are piecewise constant with respect to this partition, i.e.
\begin{eqnarray}
	\mathcal{F}_n=\left\{\ds\sum_{j}^{}a_jI_{A_{n,j}}:a_j\in\R\right\}\label{b27}
\end{eqnarray}
Then one can see that the partitioning estimate \ref{c1} satisfies
\begin{eqnarray}
	m_n(.)=arg\ds\min_{f\in\mathcal{F}_n}\left\{\fra{1}{n}\sum_{i=1}^{n}|f(X_i)-Y_i|^2\right\}
	\label{c28}
\end{eqnarray}
Consequently, it minimizes the empirical $L_2$ risk
\begin{eqnarray}
	\fra{1}{n}\sum_{i=1}^{n}|f(X_i)-Y_i|^2
	\label{c29}
\end{eqnarray}
over $\mathcal{F}_n$. Least-squares estimates are defined by minimizing the empirical $L_2$ risk over a general set of functions $\mathcal{F}_n$ (instead of \ref{b27}). Observe that it makes no sense to minimize \ref{c29} over all (measurable) functions $f$, since this may lead to a function that interpolates the data and is therefore not a reasonable estimate. One must therefore restrict the set of functions over which the empirical $L_2$ risk is minimized. Examples of possible choices for the set $\mathcal{F}_n$ are sets of piecewise polynomials with respect to a partition $\mathcal{P}_n$, or sets of piecewise smooth polynomials (splines). Using spline spaces guarantees that the estimate is a smooth function.
\begin{figure}[h]
	\begin{center}
		\includegraphics[scale=0.5]{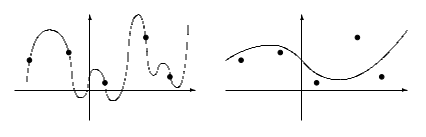}
		\caption{The estimate on the right seems more reasonable than the one on the left, which interpolates the data.}
	\end{center}
\end{figure}
\label{knn3}
\qquad\par Instead of restricting the set of functions over which one minimizes, one can also add a penalty term to the function being minimized. Let $J_n(f)\geq 0$ be a penalty term penalizing the ``roughness'' of a function $f$.
\textbf{Penalized modeling, or the penalized least-squares estimate,} $m_n$ is defined by:
\begin{eqnarray}
	m_n=arg\ds\min_{f}\left\{\fra{1}{n}\sum_{i=1}^{n}|f(X_i)-Y_i|^2+J_n(f)\right\}
	\label{c210}
\end{eqnarray},
where the minimization is over all measurable functions $f$. Again, we do not require the minimum in \ref{c210} to be unique. In the case where it is not unique, a function attaining the minimum is chosen at random.
\qquad\par A popular choice for $J_n(f)$ in the case $d=1$ is
\begin{eqnarray*}
	J_{n,k}(f)=\lambda_n\int|f^{(k)}(x)|^2dx
\end{eqnarray*}
where $f^{(k)}$ denotes the $k$-th derivative of $f$. For multivariate $X$, one can use

\begin{eqnarray*}
	J_{n,k}(f)=\lambda_n\int \ds\sum_{i_1,\cdots,i_k\in\left\{1,\cdots,d\right\}}\left|\dfra{\partial^kf}{\partial x_{i_1}\cdots\partial x_{i_k}}\right|^2dx\\
\end{eqnarray*}
which leads to what are called thin-plate-spline estimates.
\subsection{The curse of dimensionality \label{ss2}}
If $X$ takes values in a high-dimensional space (i.e. if $d$ is large), estimating the regression function is particularly difficult. The reason is that, for large $d$, it is generally not possible to densely pack the space of $X$ with finitely many sample points, even if the sample size $n$ is very large. This fact is often called the ``curse of dimensionality''. Below, we illustrate this with an example.
\qquad\par Let $X,X_1,\cdots,X_n$ be independent and identically distributed $\R^d$-valued random variables, with $X$ uniformly distributed on the hypercube $[0,1]^d$.
We denote the expected supremum-norm distance from $X$ to its nearest neighbor
among $X_1,\cdots, X_n$ by $d_\infty(d,n)$, i.e. we set $\ds d_\infty(d,n)=E\left\{\min_{i=1,\cdots,n}\|X-X_i\|_\infty\right\}$\par
Here $\|x\|_\infty$ is the supremum norm of a vector $x=(x^{(1)},\cdots,x^{(d)})^T\in \R^d$, defined by \par $\|x\|_\infty=\ds\max_{l=1,\cdots,d}\left|x^{(l)}\right|$\par
Then
\begin{eqnarray*}
	d_\infty(d,n)&=&\ds\int_{0}^{\infty}P\left\{\min_{i=1,\cdots,n}\|X-X_i\|_\infty >t\right\}dt\\
	&=& \ds\int_{0}^{\infty}\left(1-P\left\{\min_{i=1,\cdots,n}\|X-X_i\|\leq t\right\}\right)dt
\end{eqnarray*}
The following bound
\begin{eqnarray*}
	P\left\{\min_{i=1,\cdots,n}\|X-X_i\|\leq t\right\}&\leq & nP\left\{\|X-X_1\|\leq t\right\}\\
	&\leq & n(2t)^d
\end{eqnarray*}
implies that \begin{eqnarray*}
	d_\infty(d,n)&\geq &\int_{0}^{\fra{1}{2n^{\fra{1}{d}}}}\left(1-n.(2t)^d\right)dt\\
	&=&\left[t-n.2^d.\dfra{t^{d+1}}{d+1}\right]^{\fra{1}{2n^{\fra{1}{d}}}}_{t=0}\\
	&=& \dfra{d}{2(d+1)}.\dfra{1}{n^{\fra{1}{d}}}
\end{eqnarray*}
Table \ref{tabdinf} shows the values of this lower bound for various values of $d$ and $n$. As can be seen, for dimension $d = 10$ or $d = 20$, this lower bound is not close to zero, even when the sample size $n$ is very large.

\begin{center}
	\begin{tabular}{|c|c|c|c|c|}
		\hline
		& n=100 & n=1000  & n=10000  & n=100000  \\
		\hline
		$d_\infty(1,n)$ &$\geq 0.0025 $ & $\geq 0.00025$  & $\geq 0.000025$  & $\geq 0.0000025 $ \\
		\hline
		$d_\infty(10,n)	$& $\geq 0.28$  & $\geq 0.22$ & $\geq 0.18$  &$ \geq 0.14  $\\
		\hline
		$d_\infty(20, n)$	&$ \geq 0.37 $ & $\geq 0.34$ &$ \geq 0.30$ &$ \geq 0.26$  \\
		\hline

	\end{tabular}
	\captionof{table}{Lower bounds for $d_\infty(d,n)$}
	\label{tabdinf}
\end{center}
Thus, for most values of $x$, we only have data points $(X_i,Y_i )$ for which $X_i$ is not close to $x$. But at these data points, $m(X_i)$ will, in general, not be close to $m(x)$, even for a smooth regression function.\par
The only way to overcome the curse of dimensionality is to incorporate additional assumptions on the regression function (\textbf{for example, requiring the function to be $(p,C)$-smooth}), beyond the sample itself. This is what almost all multivariate estimation procedures implicitly do, including projection pursuit, neural networks, radial basis function networks, trees, etc.\par
A similar problem arises if we replace the supremum norm by the Euclidean norm. Of course, the arguments above no longer hold if the components of $X$ are not independent (for instance, if all the components of $X$ are equal, so that all the values of $X$ lie on a line in $\R^d$). But in that case, they still hold (roughly speaking) if $d$ is replaced by the number of independent components of $X$ (or, more generally, the ``intrinsic'' dimension of $X$), which, for large $d$, can still be a large number.
\qquad\par 	Stone (1982) showed that the minimax-optimal rate of convergence for estimating a $(p,C)$-smooth regression function is $n^{-\frac{2p}{2p+d}}$.
\subsubsection{A few alternatives}
\paragraph{Stone's additive model}
\qquad\par Stone (1985) assumed an additivity condition on the structure of the regression function, which states:
$m\left(x^{(1)},\cdots,x^{(d)}\right)=m_1(x^{(1)})+\cdots+m_d(x^{(d)})$ where $\left[x=\left(x^{(1)},\cdots,x^{(d)}\right)^T\in\mathbb{R}^d\right]$ and $m_1,\cdots,m_d:\mathbb{R}\longrightarrow\mathbb{R}$ are univariate $(p,C)$-smooth functions. Stone (1985) showed
that in this case $n^{-\frac{2p}{2p+1}}$ is the minimax optimal rate of convergence.

\paragraph{Interaction models}
\qquad\par Stone's additive model was generalized to so-called \textbf{interaction models} in Stone (1994). These models impose, for some $d^* \in\left\{1,\cdots,d\right\}$, the structure defined by:
$m(x)=\displaystyle\sum_{I\subseteq\left\{1,\cdots,d\right\},|I|=d^*}m_I(x_I)$ where $\left[x=\left(x^{(1)},\cdots,x^{(d)}\right)^T\in\mathbb{R}^d\right]$
on the regression function, where all the $m_I$ are $(p,C)$-smooth functions defined on $\mathbb{R}^{|I|}$, and for $I=\left\{i_1,\cdots,i_{d^*}\right\}$ with $1\leqslant i_1 <\cdots < i_{d^*}\leqslant d$, the abbreviation $x_I=\left(x^{(1)},\cdots,x^{(i_{d^*})}\right)^T$ is used. Then the minimax optimal rate of convergence becomes: $n^{-\frac{2p}{2p+d^*}}$

\paragraph{Single-index models}
\qquad\par Another idea involves so-called \textbf{single-index models}, in which $m(x)= g(a^Tx)$ for $x \in \mathbb{R}^d$ is assumed to hold, where $g:\mathbb{R}\longrightarrow\mathbb{R}$ is a univariate function and $a\in\mathbb{R}^d$ is a $d$-dimensional vector (cf., e.g., H\"ardle, Hall and Ichimura (1993)). This concept is further extended in what is called \textbf{projection pursuit}, where the regression function is regarded as a sum of functions of the above form, i.e., $m(x)=\displaystyle\sum_{k=1}^{K}g_k(a^T_kx)$ $(x\in \mathbb{R}^d)$
for $K\in\mathbb{N}$, $g_k:\mathbb{R}\longrightarrow\mathbb{R}$ and $a_k\in\mathbb{R}^d$ (cf., e.g., Friedman and Stuetzle (1981)).

\subsubsection{Modular modeling of the link function}
This work is motivated by applications involving high-dimensional data arising from complex systems that are often built in a modular fashion. In this case, the final output of the system is modeled as a function of the outputs of its modules, where each module evaluates a function depending on a small number of components.\par Since the modularity of the system can be complex and extensive, \textbf{Kohler and Krzyzak (2017)} propose a recursive form for the link function $f$, through generalized hierarchical interaction models.

\paragraph{Generalized hierarchical interaction models}

\begin{Def}
	\qquad\par Let $d\in\mathbb{N}$, $d^*\in\left\{1,\cdots,d\right\}$, and let $m:\R^d\longrightarrow\R$ be a measurable function.
	\begin{enumerate}
		\item We say that $m$ satisfies a generalized hierarchical interaction model of order $d^*$ and level 0 if there exist $a_1 ,\cdots , a_{d^*} \in\R^d$ and $f : \R^{d^*} \longrightarrow \R$ such that $m(x) = f(a_1^Tx,\cdots,a^T_{d^*}x)$ for all $x\in\R^d$.
		\item We say that $m$ satisfies a generalized hierarchical interaction model of order $d^*$ and level $l + 1$ if there exist $K\in\N$, $g_k :\R^{d^*}\longrightarrow \R$, $(k = 1,\cdots, K)$, and
		$f_{ 1,k} , \cdots , f_{ d^* ,k} : \R^d\longrightarrow \R$ such that $f_{ 1,k} , \cdots , f_{ d^* ,k}$  $(k = 1,\cdots, K)$
		satisfy a generalized hierarchical interaction model of order $d^*$ and level $l$, and $m(x) =\displaystyle\sum_{k=1}^{K}g_k\left(f_{ 1,k}(x) , \cdots , f_{ d^* ,k}(x)\right)$ for all $x\in\R^d$.
		\begin{Rem}
			\qquad\par 	From definition $(2)$ with $l=0$, taking $K=1$, $g_k=f$ and $f_{i,k}=a^T_ix$ for all $1\leqslant i\leqslant d^*$, we recover definition $(1)$.
		\end{Rem}

		\item We say that the generalized hierarchical interaction model defined above is $(p,C)$-smooth if all the functions appearing in its definition are $(p,C)$-smooth.
	\end{enumerate}

	\label{def27}
\end{Def}

\begin{Exple}.\\
	\begin{dinglist}{93}
		\item Stone's additive model satisfies a generalized hierarchical interaction model of order 1 and level 1. Indeed, set $K=d$, $g_i=m_i$, $f_{1,i}=id$ and $a_i=e_i$, where $e_i$ is the $i$-th unit vector of $\R^d$. Each $f_{1,i}$ satisfies a generalized hierarchical interaction model of order 1 and level 0:
		\begin{eqnarray*}
			m(x)&=&\displaystyle\sum_{i=1}^{d}m_i(x^{(i)})\\
			&=&\sum_{i=1}^{K}m_i\left(id(e^T_ix)\right)\\
			&=&\sum_{i=1}^{K}g_i\left(e_i^Tx\right)\\
			&=&\sum_{i=1}^{K}g_i\left(f_{1,i}(x)\right)
		\end{eqnarray*}
		\item Functions satisfying the single-index model belong to the class of generalized hierarchical interaction models of order 1 and level 0.
		\item \textbf{Projection pursuit} corresponds to a generalized hierarchical interaction model of order 1 and level 1.
	\end{dinglist}

\end{Exple}

In mathematics, neural networks are used to model recursive functions that can be very complex

	\chapter{Neural Networks}
	\section{A bit of history}
\subsection{Formal neuron}
The neurologists \textbf{Warren McCulloch and Walter Pitts} published the first papers on neural networks in the late 1950s, including a seminal essay entitled ``What the frog's eye tells the frog's brain''. They then created a simplified model of the biological neuron known as the formal neuron. They showed that simple neural networks could, in theory, perform complicated logical, arithmetic and symbolic functions.\par
The formal neuron is designed as an automated system equipped with a transfer function that converts its inputs into outputs according to certain rules. For example, a neuron sums its inputs, compares the resulting sum to a threshold value, and responds by emitting a signal if the sum is greater than or equal to the threshold value (an ultra-simplified model of how a biological neuron works). These neurons are also connected into networks whose connection topology varies: feedforward networks, recurrent networks, etc. Finally, the efficiency with which signals are sent from one neuron to another can vary: this is referred to as ``synaptic weight'', and these weights can be modulated by learning rules (which mimic the synaptic plasticity of biological networks).\par
One of the functions of artificial neural networks, as a living model, is to quickly perform classifications and learn to improve them. Unlike traditional computer-assisted problem-solving methods, there is no need to build a program from scratch based on one's understanding of it. The synaptic coefficients and the threshold of each neuron, as well as the way they are adjusted, are essential parameters of this model. They are what determine how the network evolves as a function of its input data. One must choose a mechanism that allows these to be computed and, if possible, to be made to converge toward a value that ensures a classification as close to ideal as possible. This is called the learning phase of the network. In a formal neural network model, learning consists of determining the synaptic coefficients best suited to classifying the examples presented.
\subsection{Perceptrons}
The work of \textbf{McCulloch and Pitts} did not identify a method for adjusting the synaptic coefficients. This important topic in learning research emerged in 1949, thanks to the work of the \textbf{Canadian physiologist Donald Hebb}, who described his findings in his book \textbf{The Organization of Behavior}. Hebb proposed a simple rule for modifying the value of synaptic coefficients as a function of the activity of the units to which they are connected. This rule, also known as ``Hebb's rule'', is found in almost all current models, including the most sophisticated ones.
\begin{figure}[h]
	\begin{center}
		\includegraphics[scale=0.8]{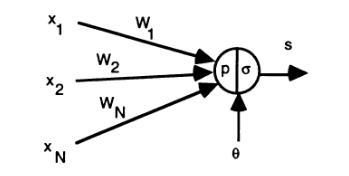}
		\caption{McCulloch and Pitts's formal model}
		\label{figmcculloch}
	\end{center}

\end{figure}

\section{Model}
\subsection{Network structure}
A neural network generally consists of a succession of layers, each of which takes its inputs from the outputs of the previous one. Each layer $(i)$ is made up of $N_i$ neurons, taking their inputs from the $N_{i-1}$ neurons of the previous layer. A synaptic weight is associated with each synapse, so that the $N_{i-1}$ outputs are multiplied by this weight and then summed by the level-$i$ neurons, which is equivalent to multiplying the input vector by a transformation matrix. Placing the different layers of a neural network one after another would amount to cascading several transformation matrices, and could be reduced to a single matrix, the product of the others, were it not for the output function at each layer, which introduces a non-linearity at every stage. This shows the importance of judiciously choosing a good output function: a neural network with linear outputs would be of no interest. \\
Beyond this simple structure, a neural network can also contain loops, which radically change its capabilities as well as its complexity. Just as loops can turn combinational logic into sequential logic, loops in a neural network turn a simple input-recognition device into a complex machine capable of all kinds of behaviors.
\begin{figure}[h]
	\begin{center}
		\includegraphics[scale=0.8]{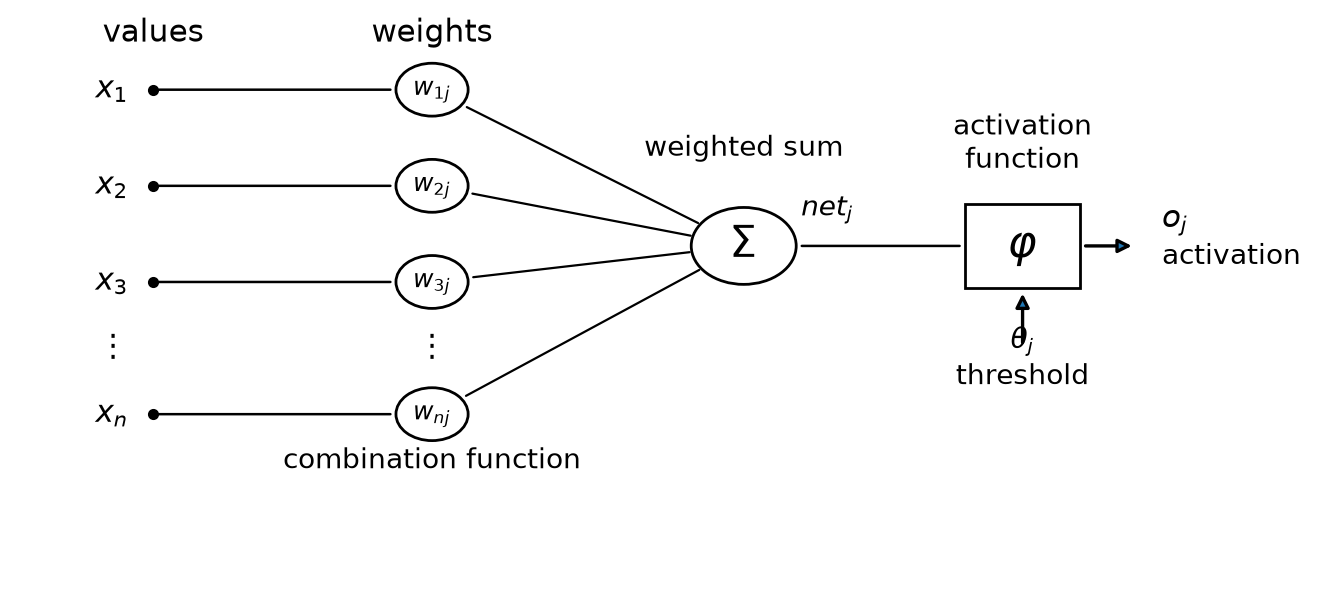}
		\caption{Architecture of a neural network}
		\label{architec}
	\end{center}

\end{figure}
\paragraph{Combination function}
\qquad\par Consider an arbitrary neuron.

It receives, from upstream neurons, a certain number of values via its synaptic connections, and it produces a certain value using a combination function. This function can therefore be formalized as a vector-to-scalar function, notably:

\begin{dinglist}{93}
	\item MLP-type (multi-layer perceptron) networks compute a linear combination of the inputs, i.e. the combination function returns the dot product of the input vector and the vector of synaptic weights.
	\item RBF-type (radial basis function) networks compute the distance between the inputs, i.e. the combination function returns the Euclidean norm of the vector obtained from the vector difference between the input vectors.

\end{dinglist}
\paragraph{Activation function}
\qquad\par An activation function is a function that is added to an artificial neural network to help the network learn complex patterns in the data. By analogy with a model based on the neurons in our brain, the activation function ultimately decides what is to be triggered toward the next neuron.\par
In artificial neural networks, the activation function of a node defines the output of that node given an input or a set of inputs.
\par In other words, activation functions are mathematical equations that determine the output of a neural network.

\begin{figure}[h]
	\begin{center}
		\includegraphics[scale=0.5]{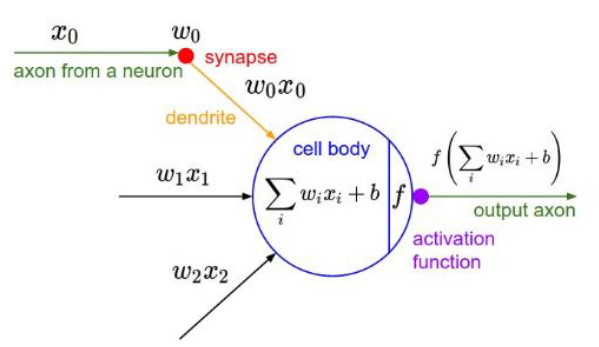}
		\caption{Activation function $f$}
		\label{perceptron}
	\end{center}
\end{figure}
The activation function (or thresholding function, or transfer function) serves to introduce a non-linearity into the operation of the neuron.\\

Thresholding functions generally have three regimes:
\begin{dinglist}{93}
	\item below the threshold, the neuron is inactive (often, in this case, its output is 0 or -1);
	\item around the threshold, a transition phase;
	\item above the threshold, the neuron is active (often, in this case, its output is 1).
\end{dinglist}
\paragraph{a) Characteristics of activation functions}
\qquad\par Activation functions are chosen according to their characteristics:

\textbf{Non-linearity:} When a function is non-linear, a 2-layer neural network can be regarded as a universal function approximator. Note: the identity function has the opposite effect, making a multilayer neural network equivalent to a single-layer neural network.\par
\textbf{Differentiable everywhere:} This property makes it possible to build gradient-based optimizations.\\
\textbf{Range:} When the activation range is finite, gradient-based learning methods are more stable (impact on a limited number of weights). When the range is infinite, learning is generally more efficient (impact on more weights).\\
\textbf{Monotone:} When the function is monotone, the error surface associated with a single-layer model is guaranteed to be convex.\\
\textbf{Smooth (monotone derivative):} Functions with a monotone derivative have been shown to have better generalization ability in certain cases. These functions make it possible to apply principles such as Occam's razor.
\paragraph{b) List of common activation functions}
\begin{landscape}
{\footnotesize
\begin{longtable}{|p{2.4cm}|c|p{4.2cm}|p{4.2cm}|p{2cm}|c|c|c|c|}
	\caption{List of some activation functions}\\
	\hline
	\textbf{Name} & \textbf{Graph} & \textbf{Equation} & \textbf{Derivative} & \textbf{Range} & \textbf{Cont.\ order} & \textbf{Mono\-tonic} & \textbf{Smooth} & \textbf{Identity at 0} \\
	\hline
	\endfirsthead
	\hline
	\textbf{Name} & \textbf{Graph} & \textbf{Equation} & \textbf{Derivative} & \textbf{Range} & \textbf{Cont.\ order} & \textbf{Mono\-tonic} & \textbf{Smooth} & \textbf{Identity at 0} \\
	\hline
	\endhead

	Identity / Ramp & \includegraphics[width=1.4cm]{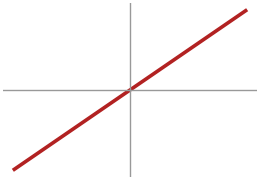} &
	$f(x)=x$ & $f'(x)=1$ & $(-\infty,\infty)$ & $C^{\infty}$ & Yes & Yes & Yes \\
	\hline

	Step / Heaviside & \includegraphics[width=1.4cm]{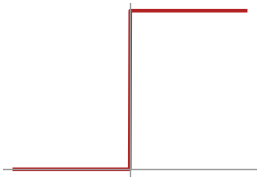} &
	$f(x)=\begin{cases}0 & x<0\\ 1 & x\geq 0\end{cases}$ &
	$f'(x)=\begin{cases}0 & x\neq 0\\ ? & x=0\end{cases}$ &
	$\{0,1\}$ & $C^{-1}$ & Yes & No & No \\
	\hline

	Logistic (sigmoid) & \includegraphics[width=1.4cm]{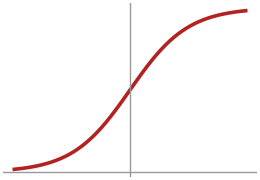} &
	$f(x)=\dfrac{1}{1+e^{-x}}$ & $f'(x)=f(x)(1-f(x))$ & $(0,1)$ & $C^{\infty}$ & Yes & No & No \\
	\hline

	Hyperbolic tangent & \includegraphics[width=1.4cm]{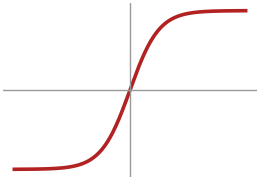} &
	$f(x)=\tanh(x)$ & $f'(x)=1-f(x)^2$ & $(-1,1)$ & $C^{\infty}$ & Yes & No & Yes \\
	\hline

	Arctangent & \includegraphics[width=1.4cm]{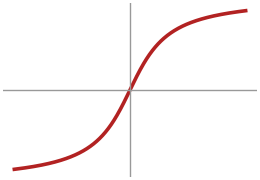} &
	$f(x)=\tan^{-1}(x)$ & $f'(x)=\dfrac{1}{x^2+1}$ & $\left(-\dfrac{\pi}{2},\dfrac{\pi}{2}\right)$ & $C^{\infty}$ & Yes & No & Yes \\
	\hline

	Softsign & \includegraphics[width=1.4cm]{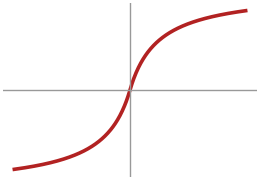} &
	$f(x)=\dfrac{x}{1+|x|}$ & $f'(x)=\dfrac{1}{(1+|x|)^2}$ & $(-1,1)$ & $C^{1}$ & Yes & No & Yes \\
	\hline

	Rectified Linear Unit (ReLU) & \includegraphics[width=1.4cm]{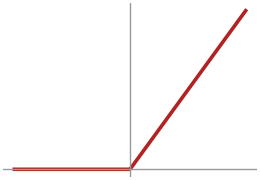} &
	$f(x)=\begin{cases}0 & x<0\\ x & x\geq 0\end{cases}$ &
	$f'(x)=\begin{cases}0 & x<0\\ 1 & x\geq 0\end{cases}$ &
	$[0,\infty)$ & $C^{0}$ & Yes & Yes & Yes \\
	\hline

	Parametric ReLU (PReLU) & \includegraphics[width=1.4cm]{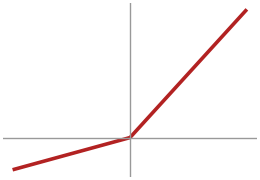} &
	$f(x)=\begin{cases}\alpha x & x<0\\ x & x\geq 0\end{cases}$ &
	$f'(x)=\begin{cases}\alpha & x<0\\ 1 & x\geq 0\end{cases}$ &
	$(-\infty,\infty)$ & $C^{0}$ & Yes & Yes & Yes \\
	\hline

	Exponential Linear Unit (ELU) & \includegraphics[width=1.4cm]{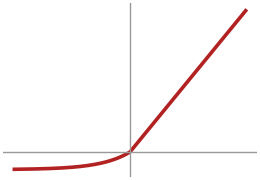} &
	$f(x)=\begin{cases}\alpha(e^x-1) & x<0\\ x & x\geq 0\end{cases}$ &
	$f'(x)=\begin{cases}f(x)+\alpha & x<0\\ 1 & x\geq 0\end{cases}$ &
	$(-\alpha,\infty)$ & $C^{1}$ if $\alpha=1$ & Yes & Yes & Yes, iff $\alpha\approx 1$ \\
	\hline

	Softplus & \includegraphics[width=1.4cm]{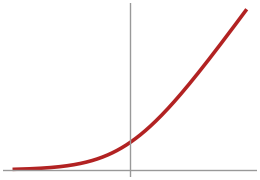} &
	$f(x)=\ln(1+e^x)$ & $f'(x)=\dfrac{1}{1+e^{-x}}$ & $(0,\infty)$ & $C^{\infty}$ & Yes & Yes & No \\
	\hline

	Bent identity & \includegraphics[width=1.4cm]{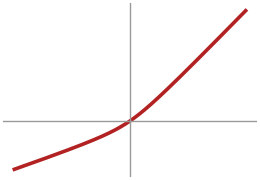} &
	$f(x)=\dfrac{\sqrt{x^2+1}-1}{2}+x$ & $f'(x)=\dfrac{x}{2\sqrt{x^2+1}}+1$ & $(-\infty,\infty)$ & $C^{\infty}$ & Yes & Yes & Yes \\
	\hline

	Soft exponential (parametric) & \includegraphics[width=1.4cm]{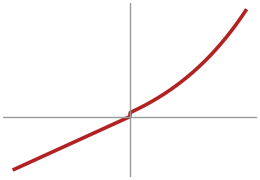} &
	$f(\alpha,x)=\begin{cases}-\dfrac{\ln(1-\alpha(x+\alpha))}{\alpha} & \alpha<0\\[4pt] x & \alpha=0 \\[4pt] \dfrac{e^{\alpha x}-1}{\alpha}+\alpha & \alpha>0\end{cases}$ &
	$f'(\alpha,x)=\begin{cases}\dfrac{1}{1-\alpha(\alpha+x)} & \alpha<0\\ e^{\alpha x} & \alpha\geq 0\end{cases}$ &
	$(-\infty,\infty)$ & $C^{\infty}$ & Yes & Yes & Yes, iff $\alpha\approx 0$ \\
	\hline

	Sinusoid & \includegraphics[width=1.4cm]{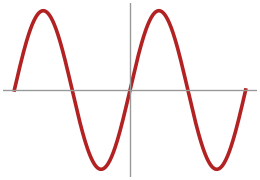} &
	$f(x)=\sin(x)$ & $f'(x)=\cos(x)$ & $[-1,1]$ & $C^{\infty}$ & No & No & Yes \\
	\hline
\end{longtable}
}
\end{landscape}

\subsection{Propagation of information}
In a simple model, the neuronal function is simply a thresholding function: it equals 1 if the weighted sum exceeds a certain threshold, 0 otherwise. In a richer model, the neuron operates with real numbers (often in the interval $[0,1]$ or $[-1,1]$). The neural network is said to move from one state to another when all its neurons recompute their internal state in parallel, as a function of their inputs.

\section{Feedforward-type neural networks}
The English term \textbf{feedforward} simply refers to how data is processed by the neural network. Indeed, ``feed-forwarded'' (forward propagation) simply means that data travels through the network from input to output with no information flowing backward.\par
Typically, within the family of feedforward networks, one distinguishes single-layer networks (simple perceptron) from multilayer networks (multilayer perceptron).

\subsection{Simple perceptron}
The simple perceptron is called simple because it has only two layers: the input layer and the output layer. The network is triggered by the reception of input information. Data processing in this network takes place between the input layer and the output layer, which are fully connected to each other. The whole network thus has only a single weight matrix. Having only a single weight matrix limits the simple perceptron to a linear classifier, allowing it to divide the set of information obtained into two distinct categories.\par
\begin{figure}[h]
	\begin{center}
		\includegraphics[scale=0.8]{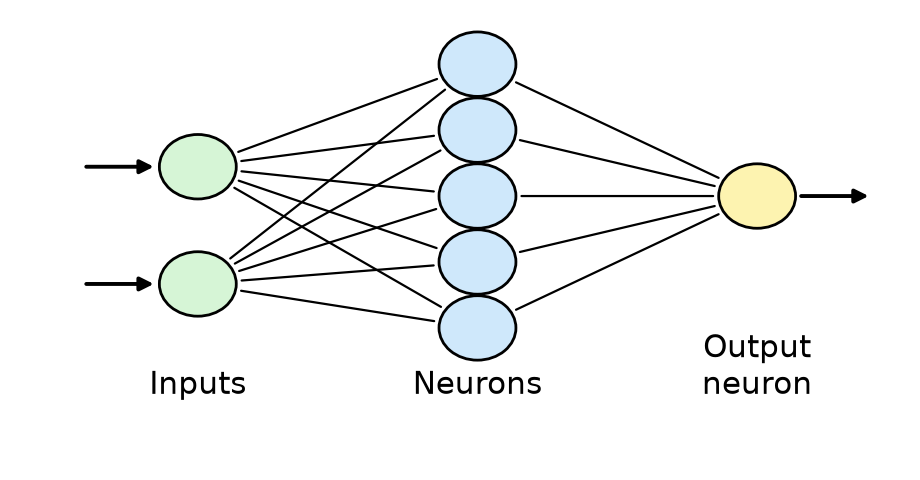}
		\caption{Simple perceptron}
		\label{persp}
	\end{center}

\end{figure}
The perceptron is a supervised learning algorithm for binary classifiers (i.e. separating two classes), the simplest type of neural network. It is a linear classifier. This type of neural network contains no cycles. In its simplified version, the perceptron is single-layered and has only a single (Boolean) output to which all the (Boolean) inputs are connected. More generally, the inputs can be real numbers.

A perceptron with $n$ inputs ${\displaystyle (x_{1},\dots ,x_{n})}$ and a single output $o$ is defined by $n$ weights (or synaptic coefficients) $ {\displaystyle (w_{1},\dots ,w_{n})}$  and a bias (or threshold)  ${\displaystyle \theta } $, via:
\par $o=f(z)=\begin{cases}
	1 \textbf{ if } \sum_{i=1}^{n}w_ix_i >\theta\\
	0 \textbf{ otherwise}
\end{cases}$
It follows that the output $o$ results from applying the Heaviside function to the post-synaptic potential $ {\displaystyle z=\sum _{i=1}^{n}w_{i}x_{i}-\theta } $
\subsubsection{Hebb's rule}
Hebb's rule, established by \textbf{Donald Hebb}, is a learning rule for artificial neural networks used in the context of the study of neuron assemblies.
This rule suggests that when two neurons are excited jointly, they create or strengthen a link between them.\par
In the case of a single artificial neuron using the sign function as its activation function, this means that: \par
$W'_{i}=W_{i}+\alpha (Y.X_{i})$

where $ {\displaystyle W'_{i}}$ represents the corrected weight ${\displaystyle i}$, and ${\displaystyle \alpha }$ represents the learning step.

Unfortunately, this rule is not applicable in certain cases, even though a solution exists.
\subsubsection{Perceptron learning rule (Widrow-Hoff rule)}

\textbf{Frank Rosenblatt}'s perceptron is very close to Hebb's rule, the main difference being that it takes into account the error observed at the output.

This function is recommended when the hyperbolic tangent (tanh) is used as the activation function.
$W'_{i}=W_{i}+\alpha (Y_{t}-Y)X_{i}$

$ {\displaystyle W'_{i}}$ = the corrected weight ${\displaystyle i}$

$ {\displaystyle Y_{t}}$ = expected output

${\displaystyle Y} $ = observed output

$ \alpha$ = the learning rate

$ {\displaystyle X_{i}}$ = the input of weight ${\displaystyle i}$ for the expected output ${\displaystyle Y_{t}}$

${\displaystyle W_{i}} $= the current weight ${\displaystyle i} $

\subsection{Multilayer perceptron}
The multilayer perceptron is structured in the same way. Information enters through an input layer and exits through an output layer. Unlike the simple perceptron, the multilayer perceptron has one or more so-called ``hidden'' layers between the input layer and the output layer. The number of layers corresponds to the number of weight matrices the network has. A multilayer perceptron is therefore better suited to handling non-linear types of functions.\par
\begin{figure}[h]
	\begin{center}
		\includegraphics[scale=0.8]{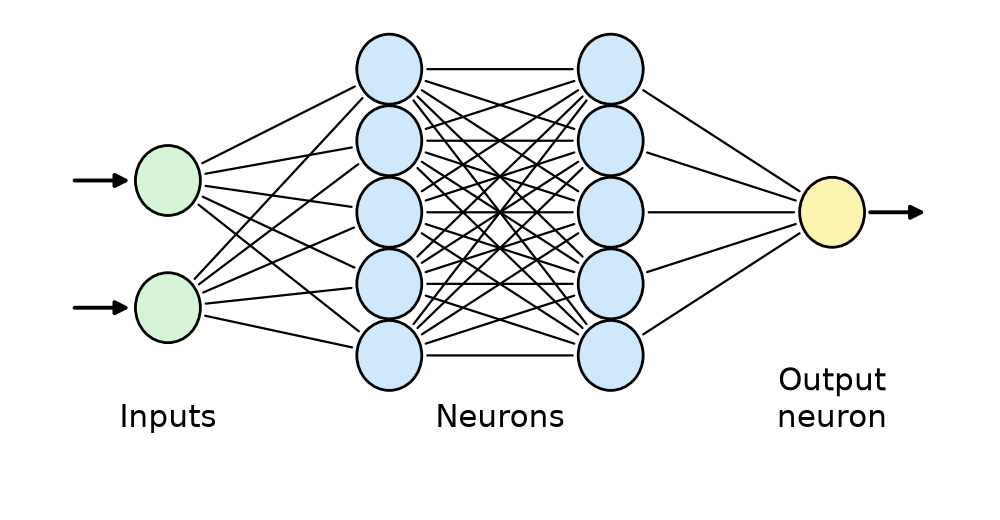}
		\caption{Multilayer perceptron}
		\label{perspm}
	\end{center}

\end{figure}
The multilayer perceptron (MLP) is a type of artificial neural network organized into several layers, within which information flows from the input layer to the output layer only. Each layer consists of a variable number of neurons, with the neurons of the last layer (the ``output'' layer) being the outputs of the overall system. \par
The first neural networks were not capable of solving non-linear problems; this limitation was removed through the backpropagation of the error gradient in multilayer systems, proposed by \textbf{Paul Werbos in 1974} and perfected twelve years later, \textbf{in 1986 by David Rumelhart}.\par
For processing complex and highly varied information, it is conceivable to create several distinct neural networks, each dedicated to processing part of the information. These neural networks are called convolutional neural networks. Such networks can be thought of as combining several segments of information in order to ultimately process the information as a whole (for example, image, video, or text processing).\par
In the backpropagation multilayer perceptron, the neurons of one layer are connected to all the neurons of the adjacent layers. These connections are each subject to a coefficient that alters the effect of the information on the destination neuron. Thus, the weight of each of these connections is the key element governing how the network operates: setting up a multilayer perceptron to solve a problem therefore requires determining the best weights applicable to each of the inter-neuron connections. This determination is carried out by means of a backpropagation algorithm.
\subsubsection{Propagation algorithm}
The weights are represented in the matrices  $ {\displaystyle \operatorname {W} }$ and ${\displaystyle \operatorname {B} }$, then propagated to the next layer such that:

$
{\displaystyle W={\begin{pmatrix}w_{11}&\cdots &w_{1n}\\\vdots &\ddots &\vdots \\w_{m1}&\cdots &w_{mn}\end{pmatrix}}{\text{ and }}B={\begin{pmatrix}b_{1}\\\vdots \\b_{m}\end{pmatrix}}}\\\\
{\displaystyle y=\sigma (Wx+B)}
$
\subsubsection{Learning}
\paragraph{Error computation}
Knowing the expected value ${\textstyle e_{i}}$ at the output of a perceptron for given inputs, one can compute the discrepancy with the prediction using an objective function ${\displaystyle \operatorname {C} }$, most often the mean squared error ( ${\displaystyle \operatorname {MSE} }$), such that:

$ {\displaystyle \operatorname {MSE} (e_{i},y_{i})={\frac {1}{n}}\sum _{i=0}^{n}\left(y_{i}-e_{i}\right)^{2}}$ ;

This function is not linear, and its derivative is larger when the prediction is far from the expected value, allowing for faster learning. In contrast, the mean absolute error ( $ {\displaystyle \operatorname {MAE} }$) has a constant derivative, and hence a learning rate that does not vary:

$ {\displaystyle \operatorname {MAE} (e_{i},y_{i})={\frac {1}{n}}\sum _{i=0}^{n}\left|y_{i}-e_{i}\right|} $ ;

By minimizing these objective functions, the predictions become more accurate.
\paragraph{Gradient computation}
\qquad\par During the learning phase, after computing the neural network's errors, they must be corrected in order to improve its performance. To minimize these errors, and hence the objective function, the gradient algorithm is most often used. The gradient ${\displaystyle \nabla }$ is computed in order to know how the objective function varies with respect to the parameters ${\displaystyle \theta }$. It is then used to modify these parameters in proportion to their impact on the accuracy of the prediction, with the goal of reaching, after several iterations, the global minimum of the objective function.

The parameters ${\displaystyle \theta }$ are updated at a time ${\displaystyle t}$ as follows:
$ {\displaystyle \theta _{t+1}=\theta _{t}-\alpha \nabla C,}$
with $ {\textstyle \alpha }$ a scalar, the learning rate, and ${\textstyle \nabla C}$ the gradient of the objective function. The gradient algorithm thus makes it possible to find the parameters  ${\displaystyle \theta }$ of the network such that the sum of the errors made by the predictions on training data ${\displaystyle X}$ is as small as possible, i.e. such that:
${\displaystyle C_{X}(\theta )=\min _{\theta }C_{X}(\theta ).}$

The gradient is computed from the partial derivative of the objective function with respect to each of the parameters. When there are several parameters to optimize, it is expressed as a vector, sometimes denoted ${\textstyle {\vec {\nabla }}}$, then added to the parameter vector ${\textstyle \theta }$, after being multiplied by the learning rate. The gradient points in the direction of the maximum of the objective function, and its opposite therefore points toward the minimum. Its expression is thus:

$ {\displaystyle \nabla C_{X}(\theta )={\begin{pmatrix}{\dfrac {\partial C}{\partial \theta _{1}}}&{\dfrac {\partial C}{\partial \theta _{2}}}&{\dfrac {\partial C}{\partial \theta _{3}}}&\cdots \end{pmatrix}}^{T}}
$

Let ${\textstyle \nabla _{i}}$ be the gradient on a perceptron of layer ${\textstyle k}$; the set of gradients of this layer can then be stored and manipulated in a Jacobian matrix ${\textstyle J_{k}}$, i.e. a matrix containing the partial derivatives of the vector-valued objective function over the whole layer, with:

$ {\displaystyle J_{k}={\begin{pmatrix}\nabla _{1}\\\nabla _{2}\\\nabla _{3}\\\vdots \\\nabla _{m}\end{pmatrix}}={\begin{pmatrix}{\dfrac {\partial C}{\partial \theta _{1,1}}}&\cdots &{\dfrac {\partial C}{\partial \theta _{1,n}}}\\\vdots &\ddots &\vdots \\{\dfrac {\partial C}{\partial \theta _{m,1}}}&\cdots &{\dfrac {\partial C}{\partial \theta _{m,n}}}\end{pmatrix}}}
$\\
${\displaystyle \nabla C={\frac {\partial C}{\partial \theta _{ij}}}}$ ;

Using the chain rule for composite functions, the variation of the objective function with respect to one of the weights is:
$ {\displaystyle \nabla C={\frac {\partial C}{\partial w}}={\frac {\partial o}{\partial w}}{\frac {\partial y}{\partial o}}{\frac {\partial C}{\partial y}}} $
where ${\displaystyle \partial y/\partial o}$ is the partial derivative of the activation function, and ${\displaystyle \partial C/\partial y}$ is the partial derivative of the objective function with respect to the final prediction ${\displaystyle y} $. Expanding, and using the sum rule for differentiation $ {\displaystyle {\frac {d}{dx}}\sum _{i}x_{i}=\sum _{i}{\frac {d}{dx}}x_{i}} $:

${\displaystyle {\frac {\partial C}{\partial y_{i}}}={\frac {\partial }{\partial y_{i}}}\left({\frac {1}{n}}\sum _{i=0}^{n}(y_{i}-e_{i})^{2}\right)={\frac{2}{n}}(y_{i}-e_{i})} ;$
$ {\displaystyle {\frac {\partial y}{\partial o}}=y(1-y)} $, if the sigmoid function is used as the activation, or ${\displaystyle {\frac {\partial y}{\partial o}}=1-y^{2}} $ for the hyperbolic tangent;
${\displaystyle {\frac {\partial o}{\partial w}}=y_{i-1}} $ ;
Learning stops when the parameters converge to certain values, and the derivative of the objective function equals 0.

\subsection{Functional expression of a neural network}

	\qquad\par A feedforward multilayer neural network with $l$ hidden layers, having respectively $K_1,\cdots,K_l\in\N$ neurons in the first, second, \ldots, $l$-th hidden layer, and using the activation function $\sigma$, is a function defined from $\R^d$ to $\R$ of the form:
	\begin{eqnarray}
		f(x)=\ds\sum_{i=1}^{K_l}c^{(l)}_i.f^{(l)}_i(x)+c^{(l)}_0
	\end{eqnarray} for $c^{(l)}_0\cdots,c^{(l)}_{K_{l}}\in\R$, and where $f^{(l)}_i$ is defined recursively by
	\begin{eqnarray}
		f^{(r)}_i(x)=\ds\sigma\left(\sum_{j=1}^{K_{r-1}}c^{(r-1)}_{i,j}.f^{(r-1)}_j(x)+c^{(r-1)}_{i,0}\right)
	\end{eqnarray} for $c^{(r-1)}_{i,0}\cdots,c^{(r-1)}_{i,K_{r-1}}\in\R$ and $2\leq r\leq l$. For $c^{(0)}_{i,0}\cdots,c^{(0)}_{i,d}\in\R$
	\begin{eqnarray}
		f^{(1)}_i(x)=\sigma\left(\sum_{j=1}^{d}c^{(0)}_{i,j}.x^{(j)}+c^{(0)}_{i,0}\right)
	\end{eqnarray}

	\chapter{Non-Parametric Estimation of a $(p,C)-smooth$ Regression Function by Neural Networks}
	
\section{Estimation of $(p,C)$-smooth functions by feedforward multilayer neural networks}
The goal of this section is to present the result concerning the approximation of a $(p,C)$-smooth function by multilayer neural networks with two hidden layers.
\subsection{Statement of the Theorem }
\begin{Def}
	\qquad\par Let $N$ be a natural number.
	\par An increasing, $L$-Lipschitz function $\sigma:\R:\longrightarrow [0,1]$ is said to be $N$-admissible if it satisfies:
	\begin{enumerate}
		\item[(i)] the function $\sigma$ is at least $N+1$ times continuously differentiable with
		bounded derivatives.
		\item[(ii)] there exists a point $t_\sigma\in\R$ at which all the derivatives of $\sigma$ up to order $N$ are nonzero.
		\item[(iii)] if $y> 0$, $|\sigma(y)-1|\leq \frac{1}{y}$, and if $y<0$, $|\sigma(y)|\leq\frac{1}{|y|}$
	\end{enumerate}
	\label{def1}
\end{Def}

\begin{Theo}
	\qquad\par	Let $a\geq 1$ be a real number, $C$ a strictly positive constant, $s\in ]0,1]$, $p$ and $q$ integers such that $p=q+s$. Let $m:\R^d\longrightarrow \R $ be a $(p,C)$-smooth function satisfying:
	\begin{eqnarray}
		\ds\max_{j_1,\cdots,j_d\in\{0,1,\cdots,q\},\, j_1+\cdots+j_d\leq q}\left\|\dfra{\partial^{j_1+\cdots+j_d}m}{\partial^{j_1}x^{(1)}\cdots\partial^{j_d}x^{(d)}}\right\|_{\infty,[-2a,2a]^d}\leq c_{12}\label{d14}
	\end{eqnarray}

	\qquad\par Let $\nu$ be an arbitrary probability measure on $\R^d$, $N\in\mathbb{N}$ an integer chosen such that $N\geq q$, and $\sigma:\R\longrightarrow:[0,1]$ an $N$-admissible function. Let $\eta\in ]0,1[$ and $M\in\mathbb{N}$ be sufficiently large (independent of the dimension, of $a$, and of $\eta$, but with $a\leq M$),\par
	then there exists
	a neural network of the type:\par
	\begin{eqnarray}
		t(x) = \ds \sum_{i=1}^{\binom{d+N}{d}.(N+1).(M+1)^d} \mu_i.\sigma\left(  \ds \sum_{l=1}^{4d}\lambda_{i,l}.\sigma\left(\ds \sum_{v=1}^{d} \theta_{i,l,v}.x^{(v)}+\theta_{i,l,0} \right)+\lambda_{i,0}\right)
		\label{d15}
	\end{eqnarray}

	\qquad\par satisfying:\par
	$|t(x)-m(x)|< c_{13}a^{N+q+3}.M^{-p}$ for all $x\in [-a,a]^d$, except possibly on a set of $\nu$-measure less than or equal to $\eta$. The coefficients of $t(x)$ can be bounded by\\
	$|\mu_i|\leq c_{14}a^{q}M^{N.p}$,\\
	$|\lambda_{i,l}|\leq M^{d+p.(N+2)}$,\\
	$|\theta_{i,l,v}|\leq 6.d.\fra{1}{\eta}.M^{d+p.(2N+3)+1}$
	for all $i\in\left\{1,\cdots,\binom{d+N}{d}.(N+1).(M+1)^d\right\}$, $l\in \left\{0,\cdots,4d\right\}$ and $v\in\left\{0,\cdots,d\right\}$
	\label{t1}
\end{Theo}

\textbf{Comment on the proof of the Theorem:}
\qquad\par The general idea of this proof rests on two fundamental properties of our neural networks, which we establish in several lemmas.
On the one hand, neural networks whose weights are chosen appropriately can behave roughly like multivariate polynomials. On the other hand, it is possible for neural networks to vanish almost entirely outside a polytope. The constructive proof then works as follows: the region under consideration, where the function $m$ is to be estimated, is divided into a grid of equal-sized cubes. For each of these cubes, a small neural network is constructed that behaves roughly like the Taylor polynomial of $m$ about the center of that cube and vanishes outside it. The sum of all these networks forms a larger neural network, which leads to a good approximation over the whole region under consideration. Unfortunately, there are certain transition zones on the boundaries of these cubes where the required properties cannot be guaranteed. Finally, a shifting argument applied to the entire grid of cubes leads to the conclusion that this exceptional set can be kept small. Despite this easily understood idea, the technical details require a number of laborious lemmas, which we now state and prove. For our first auxiliary result, we need to introduce the following notation:

\begin{Not}
	\qquad\par Let $N\in \mathbb{N}^* $ and $d \in \mathbb{N}^*$. For
	\begin{equation*}
		\begin{split}
			\alpha = \left( \alpha^{(0)}, \dots{}, \alpha^{(d)}\right) \in \R^{d+1}
		\end{split}
	\end{equation*}
	set
	\begin{equation*}
		\begin{split}
			f_{\alpha}(x)= \left( \alpha^{(0)}+\ds \sum_{k=1}^{d}\alpha^{(k)}.x^{(k)}\right)^{N} \hspace{1cm} ( x=(x^{(1)},\cdots,x^{(d)})\in \R^{d} )
		\end{split}
	\end{equation*}
	Clearly, we have
	\begin{equation}
		\begin{split}
			f_{\alpha}(x)= \ds  \sum_{r_0,\cdots,r_d\in\N\mid r_0+\cdots+r_d=N} \binom{N}{r_0,\dots{},r_d}.\prod_{k=0}^{d} \left(\alpha^{(k)}\right)^{r_k}.\prod_{k=0}^{d} \left(x^{(k)}\right)^{r_k}
		\end{split}
		\label{d21}
	\end{equation}
	Let $\got{P}_N$ be the linear vector space of all monomials of the form
	\begin{equation}
		\begin{split}
			\prod_{k=0}^{d} \left(x^{(k)}\right)^{r_k}
		\end{split}
		\label{d22}
	\end{equation}
	for some $r_1,\dots{}, r_d \in \mathbb{N}$, $r_1+ \dots{}+ r_d \leq N$. Thus, $\got{P}_N$ is a linear vector space of functions of dimension
	\begin{equation*}
		\begin{split}
			dim \got{P}_N = \left|\left\{ (r_0, \dots{},r_d)\in \mathbb{N}^{d+1} : r_0+ \dots{}+r_d =N\right\}\right| = \binom{d+N}{d}
		\end{split}
	\end{equation*}
	and we have $f_\alpha\in\got{P}_N$ for all $\alpha\in\R^{d+1}$.

\end{Not}
\subsection{A few useful lemmas}
\begin{Lem}.
	\\
	Set $K=\dim\got{P}_N$.\par  For almost all $\alpha_1,\dots{},\alpha_K\in\R^{d+1}$ (with respect to Lebesgue measure on $\R^{(d+1).K}$), $f_{\alpha_1},\dots{},f_{\alpha_K}$ form a basis of the linear vector space $\got{P}_N$.
	\label{l1}
\end{Lem}

\begin{Pre}.\\
	It suffices to show that $f_{\alpha_1},\dots{},f_{\alpha_K}$ are linearly independent.\par  To do so, let
	$\beta_1, \dots{}, \beta_K \in \R$ be such that
	\begin{equation}
		\begin{split}
			\ds \sum_{k=1}^{K} \beta_k.f_{\alpha_k} =0
		\end{split}
		\label{d23}
	\end{equation}
	The monomials \ref{d22} are linearly independent. Thus, equation \ref{d23} implies
	\begin{equation}
		\begin{split}
			\ds \sum_{k=1}^{K} \beta_k.\prod_{j=0}^{d} \left(\alpha_k^{(j)}\right)^{r_j}=0 \textbf{ for all } r=(r_0,\dots{},r_d) \in R
		\end{split}
		\label{d24}
	\end{equation}
	where
	\begin{equation*}
		\begin{split}
			R=\{(r_0,\dots{}, r_d) \in \mathbb{N}^{d+1} : r_0+\dots{}+r_d=N\}
		\end{split}
	\end{equation*}
	It suffices to show that the matrix
	\begin{equation*}
		\begin{split}
			A= \left( \prod_{j=0}^{d} \left(\alpha_k^{(j)}\right)^{r_j} \right)_{r\in R, k\in \{1,\dots{},K\}}
		\end{split}
	\end{equation*}
	is regular (invertible), which is to say that
	\begin{equation*}
		\begin{split}
			A^{T}= \left( \prod_{j=0}^{d} \left(\alpha_k^{(j)}\right)^{r_j} \right)_{ k\in \{1,\dots{},K\}, r\in R}
		\end{split}
	\end{equation*}
	is regular. To prove this, it suffices to show that for arbitrary
	$\gamma_r \in \R$ $(r\in R)$, we have
	\begin{equation}
		\begin{split}
			\ds \sum_{r\in R}^{}.\gamma_r\prod_{j=0}^{d} \left(\alpha_k^{(j)}\right)^{r_j}=0 \hspace{1cm} \textbf{for }  k=1,\dots{},K
		\end{split}
		\label{d25}
	\end{equation}
	implies
	\begin{equation}
		\begin{split}
			\gamma_r=0 \hspace{1cm} \textbf{ for all } r\in R
		\end{split}
		\label{d26}
	\end{equation}
	So, let $\gamma_r \in \R$ $(r\in R)$ be arbitrary and suppose that \ref{d25} holds. Then the polynomial\par
	$p(x)=\ds \sum_{r\in R}^{}.\gamma_r\prod_{k=1}^{d} \left(x^{(k)}\right)^{r_k}$\par
	is contained in $\got{P}_N$ and satisfies
	\begin{equation}
		\begin{split}
			p(\alpha_k) = 0 \hspace{1cm} \textbf{for } k=1,\dots{},K
		\end{split}
		\label{d27}
	\end{equation}
	Proposition 4 of Sauer (2006) implies that condition \ref{d27} has $p=0$ as its only solution in $\got{P}_N$, for Lebesgue-almost all $\alpha_1,\dots{},\alpha_K \in \R^{d+1}$, which in turn implies \ref{d26}. \par
	This completes the proof.
\end{Pre}

\begin{Lem}.
	\\
	Let $\sigma : \R \rightarrow [0, 1]$ satisfy properties $(i)$ and $(ii)$ of Definition \ref{def1}.\par
	Then for every $R > 0$, there exist coefficients $\gamma_1, \dots{}, \gamma_{N+1} \in \R$ and $\beta_1,\dots{}, \beta_{N+1}$ satisfying:
	\begin{equation}
		\begin{split}
			|\gamma_k| \leq c_{15}.R^{N} \hspace{1cm} and \hspace{1cm} |\beta_{k}| \leq \fra{N}{R}
		\end{split}
		\label{d28}
	\end{equation}
	for all $1 \leq k \leq N+1$, such that for all $ x\in [-a,a]$
	\begin{equation*}
		\begin{split}
			\left|\ds \sum_{k=1}^{N+1} \gamma_k.\sigma(\beta_{k}.x+t_{\sigma})-x^{N}\right|\leq c_{16}.\fra{a^{N+1}}{R}
		\end{split}
	\end{equation*}
	, where $c_{15}$ and $c_{16}$ depend on $N$ but not on $a$ and $R$.	\\
	\label{l2}
\end{Lem}
\begin{Pre}.
	\\
	\par Since, by Definition \ref{def1}, there exists a point $t_{\sigma} \in \R$ such that none of the derivatives up to order $N$ vanishes at $t_{\sigma}$, the single-layer neural network described in the assertion of this lemma can be written explicitly as follows
	\begin{eqnarray}
		\ds \sum_{k=1}^{N+1} (-1)^{N+k-1}. \fra{R^{N}}{\sigma^{(N)}(t_{\sigma})}. \binom{N}{k-1}.\sigma\left(\fra{k-1}{R}.x+t_{\sigma}\right)\label{d29}\\
		= \ds \sum_{k=1}^{N+1} (-1)^{N+k}.\fra{R^{N}}{\sigma^{(N)}(t_{\sigma})}.\binom{N}{k}.\sigma\left(\fra{k}{R}.x+t_{\sigma}\right)\nonumber \\
		= (-1)^{N}.\fra{R^{N}}{\sigma^{(N)}(t_{\sigma})}. \ds \sum_{k=0}^{N} (-1)^{k}.\binom{N}{k}.\sigma\left(\fra{k}{R}.x+t_{\sigma}\right)
		\label{d30}
	\end{eqnarray}
	Since Definition \ref{def1} implies that $\sigma$ is $N + 1$ times continuously differentiable, it can be expanded in a Taylor series with Lagrange remainder about $t_{\sigma}$ at order $N$, and we can conclude (using $0^{0} = 1$)
	\begin{eqnarray*}
		\ds \sum_{k=0}^{N} (-1)^{k}.\binom{N}{k}.\sigma\left(\fra{k}{R}.x+t_{\sigma}\right) \\
		= 	\ds \sum_{k=0}^{N} (-1)^{k}.\binom{N}{k}.\left(\ds \sum_{j=0}^{N} \fra{\sigma^{(j)}(t_{\sigma}).(xk)^{j}}{R^{j}.j!}+\fra{\sigma^{(N+1)}(\xi_k).(xk)^{N+1}}{R^{N+1}.(N+1)!}\right) \\
		=\ds \sum_{j=0}^{N} \fra{\sigma^{(j)}(t_{\sigma}).x^{j}}{R^{j}.j!}.\ds \sum_{k=0}^{N} (-1)^{k}.k^{j}.\binom{N}{k} \\
		+ \fra{x^{N+1}}{R^{N+1}.(N+1)!}.\ds \sum_{k=0}^{N} (-1)^{k}.k^{N+1}.\sigma^{(N+1)}(\xi_k).\binom{N}{k}
	\end{eqnarray*}

	where $\xi_k \in [t_{\sigma}-\fra{k}{R}.|x|, t_{\sigma}+\fra{k}{R}.|x| ]$
	for all $0\leq k \leq N$. Next, we observe that
	\begin{equation*}
		\begin{split}
			\ds \sum_{k=0}^{N} (-1)^{k}.k^{j}.\binom{N}{k} = N!.(-1)^{N}.S_j^{(N)}
		\end{split}
	\end{equation*}
	, where $S_j^{(N)}$ is the Stirling number of the second kind, which counts the number of ways to partition a set of $j$ elements into $N$ nonempty subsets, and which equals zero for $0 \leq j < N$ and equals one for $j = N $ (cf., e.g., the recurrence relation on page 825 of Abramowitz and Stegun (1972), which in fact holds for all combinations of $j,N \in \mathbb{N}$ and yields the values mentioned in connection with the binomial theorem).
	This simplifies the sum above to
	\begin{equation*}
		\fra{\sigma^{(N)}(t_{\sigma}).x^{N}}{R^{N}}.(-1)^{N}+
		\fra{x^{N+1}}{R^{N+1}.(N+1)!}.\ds \sum_{k=0}^{N} (-1)^{k}.k^{N+1}.\sigma^{(N+1)}(\xi_k).\binom{N}{k}
	\end{equation*}
	Substituting this result into the representation \ref{d30}, we obtain
	$$\begin{array}{rl}
		(-1)^{N}.\fra{R^{N}}{\sigma^{(N)}(t_{\sigma})}.\left( \fra{\sigma^{(N)}(t_{\sigma}).x^{N}}{R^{N}}.(-1)^{N}+\right.\\
		&\left.\fra{x^{N+1}}{R^{N+1}.(N+1)!}.\ds \sum_{k=0}^{N} (-1)^{k}.k^{N+1}.\sigma^{(N+1)}(\xi_k).\binom{N}{k} \right)\\
		&= x^{N}+\fra{(-1)^{N}.x^{N+1}}{R.\sigma^{(N)}(t_{\sigma}).(N+1)!}.\ds \sum_{k=0}^{N} (-1)^{k}.k^{N+1}.\sigma^{(N+1)}(\xi_k).\binom{N}{k}
	\end{array}$$
	This proves the assertion of the lemma, since the derivative of order $N + 1$ is bounded
	on $\R$ (cf. Definition \ref{def1}) and the weights chosen in \ref{d29} satisfy the stated bounds.

\end{Pre}

\begin{Lem}.
	\\
	Let $ p\in \got{P}_N$ for $N\in \mathbb{N}$, and let $m_1, \dots{}, m_{\binom{d+N}{d}}$ denote all the monomials of $ \got{P}_N$. \\
	We define $ r_i$  $\in \R  ( i=0, \dots{},\binom{d+N}{d} )$ by:
	\begin{equation}
		\begin{split}
			p(x)= \ds \sum_{i=1}^{\binom{d+N}{d}} r_i.m_i(x)    \qquad ( x\in \R^{d})
		\end{split}
		\label{31}
	\end{equation}
	and set $\bar{r}(p)= \ds\max_{i=1, \dots{},\binom{d+N}{d}}|r_i|$. Let $\sigma \rightarrow [0,1]$ be $N$-admissible according to
	Definition \ref{def1}.\par  Then for all $R, a > 0 $, there exists a neural network of the type
	\begin{equation*}
		\begin{split}
			s(x)= \ds \sum_{j=1}^{\binom{d+N}{d}}d_j \ds \sum_{i=1}^{N+1}b_k.\sigma\left( \ds \sum_{v=1}^{d}a_{j,k,v}.x^{(v)}+ a_{j,k,0} \right)
		\end{split}
	\end{equation*}
	such that
	\begin{equation*}
		\begin{split}
			|s(x)-p(x)|\leq c_{17}.\bar{r}(p).\fra{a^{N+1}}{R}
		\end{split}
	\end{equation*}
	for all $ x \in [-a,a]^{d}$, and the coefficients of this neural network satisfy
	\begin{equation*}
		\begin{split}
			|d_j|
			&	\leq  c_{18}.\bar{r}(p) , \\
			& |b_k| \leq c_{15}.R^{N} ,\\
			& |a_{j,k,v}| \leq \fra{N.max\{1,a\}}{R.(d+1)}+ |t_{\sigma}|
		\end{split}
	\end{equation*}
	for $j \in \{1,\dots{}, \binom{d+N}{d}\}$, $k \in \{1, \dots{}, N+1\}$, and $v \in \{0, \dots{}, d\}$, where $c_{18}$ and $c_{15} $ depend
	on $N$  and $d$ but not on $a$, $R$ and $p$.
	\label{l3}
\end{Lem}

\begin{Pre}

	\qquad\par The proof follows from Lemma \ref{l1}. We can reconstruct all the $m_i$ by a sum of the form
	\begin{equation}
		\begin{split}
			m_i(x)= \ds \sum_{j=1}^{\binom{d+N}{d}}\bar{d}_{i,j}.\left(\ds \sum_{v=1}^{d} \alpha_j^{(v)}.x^{(v)}+\alpha_j^{(0)}\right)^{N}
		\end{split}\label{d32}
	\end{equation}
	where we can choose $\alpha_j^{(v)} \in [-\fra{1}{d+1},\fra{1}{d+1} ]$	and $\alpha_j^{(0)} \in [-\fra{a}{d+1},\fra{a}{d+1} ]$ for $j\in \left\{1,\dots{}, \binom{d+N}{d} \right\}$ and $v \in \{1, \dots{}, d\}$, since these alternatives form a set of positive Lebesgue measure.
	Then $\ds \sum_{v=1}^{d} \alpha_j^{(v)}.x^{(v)}+\alpha_j^{(0)}  \in [-a, a] $ for all  $j\in \left\{1,\dots{}, \binom{d+N}{d} \right\}$. Having fixed such an assignment for all these internal coefficients, we can bound the maximum absolute value of the coefficients $\bar{d}_{i,j}$ by a constant
	\begin{equation}
		\begin{split}
			\ds\max_{i,j\in\{1,\cdots,\binom{d+N}{d}\}}\bar{d}_{i,j}= c_{19}
		\end{split}\label{d33}
	\end{equation}
	If we replace the sub-function $g(z) = z^{N}$ in \ref{d32}
	by its neural network approximation from Lemma \ref{l2}, we obtain,
	setting:\par  $A=\left|m_i(x)- \ds \sum_{j=1}^{\binom{d+N}{d}}\bar{d}_{i,j}. \left(\ds \sum_{k=1}^{N+1}\gamma_k.\sigma\left(\beta_{k}\left(\ds \sum_{v=1}^{d} \alpha_j^{(v)}.x^{(v)}+\alpha_j^{(0)}\right)+t_{\sigma}\right)\right)\right|$
	$$\begin{array}{rl}
		A
		& \leq \ds \sum_{j=1}^{\binom{d+N}{d}}|\bar{d}_{i,j}|
		\times \left| \left(\ds \sum_{v=1}^{d} \alpha_j^{(v)}.x^{(v)}+\alpha_j^{(0)}\right)^{N}\right.\\
		&\left.-\left(\ds \sum_{k=1}^{N+1}\gamma_k.\sigma\left(\ds \sum_{v=1}^{d} \beta_{k}.\alpha_j^{(v)}.x^{(v)}+\beta_{k}.\alpha_j^{(0)}+t_{\sigma}\right)\right)\right|\\
		& \leq \binom{d+N}{d}.c_{19}.c_{16}.\fra{a^{N+1}}{R}\textbf{  by Lemma \ref{l2}}
	\end{array}$$
	Using representation \ref{31}, we conclude by
	setting:\par
	$B=\left|p(x)- \ds \sum_{i=1}^{\binom{d+N}{d}}r_i \ds \sum_{j=1}^{\binom{d+N}{d}}\bar{d}_{i,j}.\left(\ds \sum_{k=1}^{N+1}\gamma_k.\sigma \left(\ds \sum_{v=1}^{d} \beta_{k}.\alpha_j^{(v)}.x^{(v)}+\beta_{k}.\alpha_j^{(0)}+t_{\sigma}\right)\right)\right|$
	$$\begin{array}{rl}
		B
		& \leq\ds \sum_{i=1}^{\binom{d+N}{d}}|r_i|.\left|m_i(x)-\ds \sum_{j=1}^{\binom{d+N}{d}}\bar{d}_{i,j}.
		\left(\ds \sum_{k=1}^{N+1}\gamma_k.\sigma\left(\ds \sum_{v=1}^{d} \beta_{k}.\alpha_j^{(v)}.x^{(v)}+\beta_{k}.\alpha_j^{(0)}+t_{\sigma}\right)\right|\right.\\
		& \leq\binom{d+N}{d}.\bar{r}(p).\binom{d+N}{d}.c_{19}.c_{16}.\fra{a^{N+1}}{R}
	\end{array}$$
	Thus, $d_j=\ds \sum_{i=1}^{\binom{d+N}{d}}\bar{d}_{i,j}.r_i$, $b_k=\gamma_k$,$a_{j,k,v}= \beta_k.\alpha_j^{(v)}$ and $a_{j,k,0}= \beta_k.\alpha_j^{(0)}+t_{\sigma}$ satisfy the assertion of the lemma, since they are bounded as required, because of \ref{d33},\text{    }\ref{d28}, and the choice of the consecutive coefficients following \ref{d32}.
\end{Pre}

\begin{Rem}
	\qquad\par We note that we can rewrite $s(x)$ in Lemma \ref{l3} as follows:
	\begin{equation*}
		\begin{split}
			s(x)= \ds \sum_{l=1}^{\binom{d+N}{d}.(N+1)}\wt{b}_l.\sigma\left(\ds \sum_{v=1}^{d}\wt{a}_{l,v}.x^{(v)}+\wt{a}_{l,0}\right),
		\end{split}
	\end{equation*}
	if we define $\wt{b}_{(j-1).(N+1)+k}=d_j.b_k$ and $\wt{a}_{(j-1).(N+1)+k,v}= a_{j,k,v}$ for $j= 1, \dots{}, \binom{d+N}{d}$ \\ and $k=1, \dots{}, N+1$.\\
	This allows us to bound these coefficients by
	\begin{equation*}
		\begin{split}
			|\wt{b}_l|
			& \leq c_{20}.\bar{r}(p).R^{N} \\
			|\wt{a}_{l,v}|
			&\leq  \fra{N.max\{1,a\}}{R.(d+1)} + |t_{\sigma}|= c_{21}+ \fra{max\{1,a\}}{R.} + |t_{\sigma}|
		\end{split}
	\end{equation*}
	for all $l= 1, \dots{}, \binom{d+N}{d}.(N+1)$ and $v= 0, \dots{}, d$
	\label{re1}
\end{Rem}

\begin{Lem}
	\qquad\par Let $K\subseteq \R^{d}$ be a polytope bounded by hyperplanes $u_j.x + w_j \leq 0 \qquad (j =
	1, \dots{}, H)$ , where $u_1,\dots{}, u_H \in \R^{d}$ and $w_1,\dots{},w_H \in \R$. For $\delta > 0 $ set
	\begin{equation*}
		\begin{split}
			K_{\delta}^{0} := \left\{ x\in \R^{d}: u_j.x+w_j \leq -\delta \hspace{0.5cm} \textbf{for all } j\in \{1, \dots {},H\}\right\}
		\end{split}
	\end{equation*}
	and
	\begin{equation*}
		\begin{split}
			K_{\delta}^{c} := \left\{ x\in \R^{d}: u_j.x+w_j \geq \delta \hspace{0.5cm} \textbf{for all } j\in \{1, \dots {},H\}\right\}
		\end{split}
	\end{equation*}
	Let $\sigma : \R \rightarrow [0, 1]$ be a sigmoidal function satisfying
	\begin{equation}
		\begin{split}
			|\sigma(y)-1| \leq \fra{1}{y}  \textbf{ if y>0} \hspace{0.5cm} and \hspace{0.5cm} |\sigma(y)| \leq \fra{1}{|y|} \hspace{0.5cm} if \hspace{0.5cm} y<0
		\end{split}\label{d34}
	\end{equation}
	Let $ \varepsilon,\delta \in ]0;1]$ be arbitrary. Then there exists a neural network of the form
	\begin{equation*}
		\begin{split}
			f(x)= \ds \sum_{j=1}^{H}\sigma\left(\ds \sum_{k=1}^{d}a_{j,k}.x^{(k)}+a_{j,0}\right)
		\end{split}
	\end{equation*}
	satisfying
	\begin{equation}
		\begin{split}
			|f(x)| \leq H \hspace{0.5cm} for  \hspace{0.5cm} x\in \R^{d}\\
			|f(x)| \leq H.\varepsilon \hspace{0.5cm} for \hspace{0.5cm}x\in 	K_{\delta}^{0} ,\\
			f(x) \geq 1-\varepsilon \hspace{0.5cm} for\hspace{0.5cm} x\in K_{\delta}^{c}
		\end{split}
	\end{equation}
	The above weights can be chosen such that
	\begin{equation*}
		\begin{split}
			|a_{j,k}| \leq \fra{1}{\varepsilon.\delta}.max\{\|u_1\|_{\infty}, |w_1|, \dots{},\|u_H\|_{\infty}, |w_H|\}
		\end{split}
	\end{equation*}
	for $j=1, \dots{}, H$ and $k=0, \dots{}, d$ \\
	\label{l4}
\end{Lem}

\begin{Pre}
	\qquad\par We set
	\begin{equation*}
		\begin{split}
			a_{j,k} = \fra{1}{\varepsilon.\delta}.u_j^{(k)} \hspace{0.5cm} \textbf{ and  }	a_{j,0} = \fra{1}{\varepsilon.\delta}.w_j \hspace{0.5cm}\textbf{ for all}  \hspace{0.5cm} j = 1, \dots{}, H; k = 1, \dots{},d
		\end{split}
	\end{equation*}
	Let $ x \in K_{\delta}^{0}$
	\begin{equation*}
		\ds \sum_{k=1}^{d} a_{j,k}.x^{(k)}+a_{j,0} =\dfrac{1}{\varepsilon\delta}\sum_{k=1}^{d}u_j^{(k)}x^{(k)}+a_{j,0}\\
		=\dfrac{1}{\varepsilon\delta}\left(\sum_{k=1}^{d}u_j^{(k)}x^{(k)}+w_{j,0}\right)\\
		\leq - \fra{1}{\varepsilon}
	\end{equation*}
	$ \hspace{0.5cm} \textbf{for all}  \hspace{0.5cm} j=1,\dots{}, H$
	which implies
	\begin{equation*}
		\begin{split}
			\left|	\ds \sum_{j=1}^{H}\sigma\left(\ds \sum_{k=1}^{d} a_{j,k}.x^{(k)}+a_{j,0}\right)\right| \leq 	\ds \sum_{j=1}^{H}\left|\sigma\left(\ds \sum_{k=1}^{d} a_{j,k}.x^{(k)}+a_{j,0}\right)\right| \leq H.\varepsilon
		\end{split}
	\end{equation*}
	because of \ref{d34}. Let $x \in K_{\delta}^{c} $; we know that there exists $j^{*} \in \{1, \dots{},H\} $ satisfying
	\begin{equation*}
		\begin{split}
			\ds \sum_{k=1}^{d}a_{j^{*},k}.x^{(k)}+a_{j^{*},0} \geq \fra{1}{\varepsilon}
		\end{split}
	\end{equation*}
	This leads to
	\begin{equation*}
		\begin{split}
			\ds \sum_{j=1}^{H}\sigma\left(\ds \sum_{k=1}^{d} a_{j,k}.x^{(k)}+a_{j,0}\right) \geq \sigma\left(\ds \sum_{k=1}^{d}a_{j^{*},k}.x^{(k)}+a_{j^{*},0}\right) \geq 1-\varepsilon
		\end{split}
	\end{equation*}
	because of \ref{d34} and $\sigma(y) \geq 0$ for all $y \in \R$. \par Moreover, \par $\|\sigma\|_{\infty} \leq 1$ implies $|f(x)| \leq H$, and the stated bound on the coefficients follows immediately from their definition above.\\

\end{Pre}

\begin{Lem}

	\qquad\par	Let K $\subseteq\R^{d}$ be a polytope bounded by the hyperplanes $v_{j}.x + w_j \leq 0$ $(j =1,\dots{},H)$, \\
	where $v_1, \dots{}, v_H \in \R^{d}$ and $w_1, \dots{}, w_H \in \R$, and let $a\geq1$ be a real number. Let $M\in \mathbb{N}$ be sufficiently large (independent of the size of $a$, but with $a \leq M$). For $\delta > 0$, define $K_{\delta}^{0}$ and $K_{\delta}^{c}$ as in Lemma \ref{l4}. Let $p : \R^{d} \rightarrow \R$ be a polynomial in $\got{P}_N$ with $\bar{r}(p)$ defined as in Lemma \ref{l3}, and let $\sigma : \R \rightarrow [0, 1]$ be $N$-admissible according to Definition \ref{def1}. Then a function

	\begin{equation*}
		\begin{split}
			t(x) = \ds \sum_{j=1}^{\binom{d+N}{d}.(N+1)} \mu_j.\sigma\left(  \ds \sum_{l=1}^{2d+H}\lambda_{j,l}.\sigma\left(\ds \sum_{v=1}^{d} \theta_{l,v}.x^{(v)}+\theta_{l,0} \right)+\lambda_{j,0}\right)
		\end{split}
	\end{equation*}
	exists, such that
	\begin{equation*}
		\begin{split}
			|t(x)-p(x)|
			& \leq c_{22}.\bar{r}(p).a^{N+3}.M^{-p} \hspace{1cm} \textbf{for all} \hspace{1cm} x \in  K_{\delta}^{0} \cap [-a,a]^{d} \\
			|t(x)|
			& \leq c_{23}.\bar{r}(p).M^{-d-2p} \hspace{1cm} \textbf{for all}  \hspace{1.5cm} x \in K_{\delta}^{c} \cap [-a,a]^{d}  \\
			|t(x)|
			&\leq c_{24}.\bar{r}(p).M^{N.p} \hspace{1cm} \textbf{for all}  \hspace{2cm} x \in \R^{d}
		\end{split}
	\end{equation*}
	. Here, the coefficients can be chosen such that
	\begin{equation*}
		\begin{split}
			|\mu_j|
			& \leq  c_{20}.\bar{r}(p).M^{N.p} \\
			|\lambda_{j,l}|
			& \leq M^{d+p.(N+2)} \\
			|\theta_{l,v} |
			& \leq max \left\{|t_{\sigma}|, \fra{M^{d+p.(2N+3)}}{\delta}.max\{\|u_1\|_{\infty}, |w_1|, \dots{},\|u_H\|_{\infty}, |w_H|\} \right\}
		\end{split}
	\end{equation*}
	for all $j \in \left\{1,\dots{}, \binom{d+N}{d}.(N+1)\right\},  l\in \{0,\dots{},2d+N\}$ and $v\in \{0,\dots{},d\}$ \\
	\label{l5}
\end{Lem}

\begin{Pre}

	\qquad\par  $t_{\sigma}$, $c_{21}$ and $c_{15}$ are defined as in Remark \ref{re1} and
	Lemma \ref{l2}, and are defined as follows:\par
	$R = M^{p}$, $\wt{R}= M^{p.(N+1)}$, $B = M^{d+p(N+2)}$, $\varepsilon = M^{-d-p.(2N+3)}$.\par  For every sufficiently large $M \in \mathbb{N}$, we have:
	\begin{equation*}
		\begin{split}
			(c_{21}.\fra{a}{M^{p}}+|t_{\sigma}|).(2.c_{15}.M^{p.(N+1)}+1) \leq M^{d+p(N+2)}. \left(\fra{3}{4}-M^{-d-p.(2N+3)} \right)
		\end{split}
	\end{equation*}
	since $a \leq M$.\par
	Consequently, $R, \wt{R}, B$, and $\varepsilon$ satisfy
	\begin{equation}
		\begin{split}
			(c_{21}.\fra{a}{R}+|t_{\sigma}|).(2.c_{15}.\wt{R}+1) \leq B.\left(\fra{3}{4-\varepsilon}\right)
		\end{split}\label{d36}
	\end{equation}
	Let
	\begin{equation*}
		\begin{split}
			s(x)= \ds \sum_{j=1}^{\binom{d+N}{d}.(N+1)}\wt{b}_j.\sigma\left(\ds \sum_{l=1}^{d}\wt{a}_{j,l}.x^{(l)}+\wt{a}_{j,0}\right),
		\end{split}
	\end{equation*}
	be chosen as the approximation in Remark \ref{re1} using the $R$ above. As a first step, we replace the
	terms $x^{(l)}$ by their approximation from Lemma \ref{l2} using $N = 1$ and $\wt{R}$ therein, and insert an additional term of the type $f(x)$ from Lemma \ref{l4} multiplied by $-B$. Setting $C= \ds \sum_{l=1}^{d}\wt{a}_{j,l}. \ds \sum_{k=1}^{2}.\gamma_k.\sigma(\beta_{k}.x^{(l)}+t_{\sigma})$, this leads to
	\begin{equation}
		\begin{split}
			t(x)= \ds \sum_{j=1}^{\binom{d+N}{d}.(N+1)}\wt{b}_j.\sigma\left(C -B.\ds \sum_{l=1}^{H}\sigma\left( \ds \sum_{k=1}^{d}a_{l,k}.x^{(k)}+a_{l,0}\right)+\wt{a}_{j,0}\right),
		\end{split}\label{d37}
	\end{equation}
	Since the properties of $\sigma$ imply Lipschitz continuity with some Lipschitz constant $ L > 0$, Lemma \ref{l2}, Lemma \ref{l4} regarding the $\varepsilon$ above, and Remark \ref{re1} imply, for all $x \in K_{\delta}^{0}\cap [-a, a]^{d}$,
	\begin{equation*}
		\begin{split}
			|t(x)-p(x)|
			& \leq \left| t(x)- \ds \sum_{j=1}^{\binom{d+N}{d}.(N+1)}\wt{b}_j.\sigma \left( C + \wt{a}_{j,0} \right) \right| \\
			& + \left| \ds \sum_{j=1}^{\binom{d+N}{d}.(N+1)}\wt{b}_j.\sigma \left( C+ \wt{a}_{j,0} \right) -s(x)\right| \\
			& + |s(x)-p(x)| \\
			& \leq \ds \sum_{j=1}^{\binom{d+N}{d}.(N+1)} |\wt{b}_j|.L.B.\left|\ds \sum_{l=1}^{H} \sigma \left( \ds \sum_{k=1}^{d} a_{l,k}.x^{(k)}+a_{l,0} \right)\right| \\
			& + \ds \sum_{j=1}^{\binom{d+N}{d}.(N+1)} |\wt{b}_j|.L.\ds \sum_{l=1}^{d} |\wt{a}_{j,l}|.\left| \ds \sum_{k=1}^{2}\gamma_k.\sigma(\beta_{k}.x^{(l)}+t_{\sigma})-x^{(l)} \right| \\
			& + |s(x)-p(x)|  \textbf{ since $\sigma$ is $L$-Lipschitz}\\
			& \leq \binom{d+N}{d}(N+1).c_{20}.\bar{r}(p).R^{N}.L.B.H.\varepsilon \\
			& + \binom{d+N}{d}(N+1).c_{20}.\bar{r}(p).R^{N}.L.d\left(c_{21}.\fra{a}{R}+|t_{\sigma}|\right).c_{16}.\fra{a^{2}}{\wt{R}} \\
			& + c_{17}.\bar{r}(p).\fra{a^{N+1}}{R} \textbf{ \qquad since  \qquad $|\wt{b}_j|\leq c_{20}.\bar{r}(p).R^{N}$ by Lemmas \ref{l4} and \ref{l2}} \\
			& \leq c_{25}.\bar{r}(p).\left(R^{N}.B.\varepsilon+\left(\fra{a}{R}+|t_{\sigma}|\right).R^{N}.\fra{a^{2}}{\wt{R}}.\fra{a^{N+1}}{R}\right) \\
			& \leq c_{22}.\bar{r}(p).a^{N+3}.M^{-p}
		\end{split}
	\end{equation*}
	For all $x \in K_{\delta}^{c}\cap[-a; a]^{d}$ we know, for the same reason and by monotonicity of $\sigma$, that
	\begin{equation*}
		\begin{split}
			|t(x)|
			& \leq  \ds \sum_{j=1}^{\binom{d+N}{d}.(N+1)}|\wt{b}_j|.\sigma\left( \ds \sum_{l=1}^{d}\wt{a}_{j,l}. \ds \sum_{k=1}^{2}.\gamma_k.\sigma(\beta_{k}.x^{(l)}+t_{\sigma}) -B.\ds \sum_{l=1}^{H}\sigma\left( \ds \sum_{k=1}^{d}a_{l,k}.x^{(k)}+a_{l,0}\right)+\wt{a}_{j,0}\right) \\
			& \leq \ds \sum_{j=1}^{\binom{d+N}{d}.(N+1)}|\wt{b}_j|.\sigma\left(\left(c_{21}.\fra{a}{R}+|t_{\sigma}|\right).2.c_{15}.\wt{R}.1-B.(1-\varepsilon)+c_{21}+\fra{a}{R}+|t_{\sigma}|\right) \\
			& \leq  \ds \sum_{j=1}^{\binom{d+N}{d}.(N+1)}|\wt{b}_j|.\sigma\left(-\fra{B}{4}\right) \\
			&  \leq \binom{d+N}{d}.(N+1).c_{20}.\bar{r}(p).R^{N}.\fra{4}{B} \\
			& \leq c_{23}.\bar{r}(p).\fra{R^{N}}{B} \leq c_{23}.\bar{r}(p).M^{-d-2p},
		\end{split}
	\end{equation*}
	where \ref{d36} and property $(iii)$ of Definition \ref{def1} were used in the third and fourth inequalities, respectively.\par
	Moreover, the property $\|\sigma\|_{\infty} \leq 1$ implies
	\begin{equation*}
		\begin{split}
			|t(x)|
			& \leq \ds \sum_{j=1}^{\binom{d+N}{d}.(N+1)}|\wt{b}_j|.1 \leq \binom{d+N}{d}.(N+1).c_{20}.\bar{r}(p).R^{N} \\
			& \leq c_{24}.\bar{r}(p).R^{N} \leq c_{24}.\bar{r}(p).M^{N.p}
		\end{split}
	\end{equation*}
	for all $ x \in \R^{d}$.\\
	Next, we observe that we can condense the representation of $t(x)$ in \ref{d37} into
	\begin{equation*}
		\begin{split}
			t(x)=
			&  \ds \sum_{j=1}^{\binom{d+N}{d}.(N+1)}\mu_j.\sigma\left( \ds \sum_{l=1}^{2d}\lambda_{j,l}.\sigma\left(\ds \sum_{v=1}^{d}\theta_{l,v}.x^{(v)}+\theta_{l,0}\right) +\ds \sum_{l=2d+1}^{2d+H}\lambda_{j,l}.\sigma\left(\ds \sum_{v=1}^{d}\theta_{l,v}.x^{(v)}+\theta_{l,0}\right)+\lambda_{j,0} \right) \\
			& = \ds \sum_{j=1}^{\binom{d+N}{d}.(N+1)}\mu_j.\sigma\left(\ds \sum_{l=1}^{2d+H}\lambda_{j,l}.\sigma\left(\ds \sum_{v=1}^{d}\theta_{l,v}.x^{(v)}+\theta_{l,0}\right)+\lambda_{j,0}\right)
		\end{split}
	\end{equation*}
	if we choose
	\begin{equation*}
		\begin{split}
			\mu_j =\wt{b}_j
		\end{split}
	\end{equation*}
	$$\lambda_{j,l} =
	\left\{
	\begin{array}{r@{~}c@{~}l}
		\wt{a}_{j,0} \hspace{5.6cm} if \hspace{1cm} l=0\\
		\wt{a}_{j,[\fra{l}{2}]}.\gamma_{2-l+2.[\fra{l}{2}]}	 \hspace{2cm} if \hspace{1cm} l \in \{1,\dots{},2d\} \\
		-B \hspace{2cm} if \hspace{1cm} l \in \{2d+1,\dots{},2d+H\}
	\end{array}
	\right.$$

	$$\theta_{l,v} =
	\left\{
	\begin{array}{r@{~}c@{~}l}
		t_{\sigma} \hspace{6.5cm} if \hspace{1cm} l \in \{1,\dots{},2d\} ,v=0\\
		\beta_{2-l+2.E\left(\fra{l}{2}\right)}.1_\{[\fra{l}{2}]=v\}	 \hspace{2cm} if \hspace{1cm} l \in \{1,\dots{},2d\}, v \in \{1,\dots{},d\} \\
		a_{l-2d,v}  \hspace{5cm} if \hspace{1cm} l \in \{2d+1,\dots{},2d+H\}
	\end{array}\right.$$
	where $E$ denotes the integer-part function and $[\fra{l}{2}]$ the smallest integer greater than or equal to $\fra{l}{2}$\par
	For all sufficiently large $M$, this leads to

	\begin{equation*}
		\begin{split}
			|\mu_j|
			& \leq c_{20}.\bar{r}(p).R^{N}= c_{20}.\bar{r}(p).M^{N.p} \\
			|\lambda_{j,l}|
			& \leq max\left\{c_{21}.\fra{a}{R}+|t\sigma|,\left(c_{21}.\fra{a}{R}+|t\sigma|\right).c_{15}.\wt{R},B\right\} = M^{d+p.(N+2)} \\
			|\theta_{l,v}|
			& \leq max \left\{|t_{\sigma}|, \fra{1}{\wt{R}}, \fra{1}{\varepsilon.\delta}.max \{\|u_1\|_{\infty}, |w_1|, \dots{},\|u_H\|_{\infty}, |w_H|\} \right\} \\
			& = max\left\{|t_{\sigma}|,\fra{M^{d+p.(2N+3)}}{\delta}.max\{\|u_1\|_{\infty}, |w_1|, \dots{},\|u_H\|_{\infty}, |w_H|\} \right\}
		\end{split}
	\end{equation*} which completes the proof

\end{Pre}

\begin{Lem}
	\qquad\par Let $ p = q +s$ for $q \in \mathbb{N}$ and $s \in ]0, 1]$, $C > 0$, $f : \R^{d} \rightarrow \R$ a $(p,C)$-smooth function, $x_0 \in \R^{d}$, and let $p_q$ be the Taylor polynomial of degree $q$ about $x_0$, such that
	\begin{equation*}
		\begin{split}
			p_q(x)= \ds \sum_{j_1,\dots{},j_d \in \{1, \dots{},q\}} \fra{1}{j_1!\dots{}j_d!}.\fra{\partial^{j_1+\dots{}+j_d}f}{\partial^{j_1}x^{(1)}\dots{}\partial^{j_d}x^{(d)}}.(x_0).\left(x^{(1)}-x_0^{(1)}\right)^{j_1}\dots{}\left(x^{(d)}-x_0^{(d)}\right)^{j_d}
		\end{split}
	\end{equation*}
	Then for all $x \in \R^{d}$
	\begin{equation*}
		\begin{split}
			|f(x)-p_q(x) | \leq c_{26}.C.\|x-x_0\|^{p}
		\end{split}
	\end{equation*}
	for some constant $c_{26}> 0$ depending only on $q$ and $d$. \\
	\label{l6}
\end{Lem}

\textbf{Proof.} See Lemma 1 of Kohler (2014).\\

\subsection{Proof of Theorem \ref{t1}}
We subdivide $[-a-\fra{2a}{M},a]^{d}$ into $(M + 1)^{d}$ cubes of side length
$\fra{2a}{M}$ and, for clarity, we number these cubes $C_i$ where
$i \in \{1, \dots{},M+1\}^{d}$, such that the index $i = (i_1, \dots{},i_d)$ corresponds to the cube
\begin{equation*}
	\begin{split}
		\left[-a+(i_1-2).\fra{2a}{M},-a+(i_1-1).\fra{2a}{M}\right]\times \dots{} \dots{} \times 	\left[-a+(i_d-2).\fra{2a}{M},-a+(i_d-1).\fra{2a}{M}\right]
	\end{split}
\end{equation*}
Furthermore, we denote the corners of these cubes by $x_i$ for $i \in \{1, \dots{},M+1\}^{d}$ in the same way, so that for each $C_i$ the point $x_i$ denotes the ``lower-left'' corner of that cube, and the extra indices result from the right-hand boundary of the entire grid. Consequently, each cube
$C_i$ can be written as a polytope defined by
\begin{equation}
	\begin{split}
		-x^{(j)}+x_i^{(j)} \leq 0  \textbf{ and } x^{(j)}-x_i^{(j)}-\fra{2a}{M} =x^{(j)}-x_{i+1}^{(j)} \leq 0  \textbf{ ( j=1,\dots{}, d)}
	\end{split}\label{d38}
\end{equation}
where $i + 1$ means that each component of $i$ is increased by $1$.
Let $p_i$ be the Taylor polynomial of $m$ of order $q$ about the center of $C_i$. For each $i \in \{1, \dots{},M+1\}^{d}$, we treat $C_i$ as $K$ in Lemma \ref{l5}. This gives $H = 2d$, and we
choose $N \in \mathbb{N}$ with $N \geq q$ and $\delta = a.\fra{\eta}{2.d.M}$. Lemma \ref{l5} says that, for sufficiently
large $M$, neural networks $t_i(x)$ of the type
\begin{equation*}
	\begin{split}
		t_i(x) =  \ds \sum_{j=1}^{\binom{d+N}{d}.(N+1)}(\mu_j)_i.\sigma\left( \ds \sum_{l=1}^{4d}(\lambda_{j,l})_i.\sigma\left(\ds \sum_{v=1}^{d}(\theta_{l,v})_i.x^{(v)}+(\theta_{l,0})_i+(\lambda_{j,0})_i \right)  \right)
	\end{split}
\end{equation*}
exist, with bounded coefficients such that
\begin{equation*}
	\begin{split}
		|t_i(x)-p_i(x)|
		& \leq c_{22}.\bar{r}(p_i).a^{N+3}.M^{-p} \hspace{1cm} for  \hspace{1cm} x \in  (C_i)_{\delta}^{0} \cap [-a,a]^{d} \\
		|t_i(x)|
		& \leq c_{23}.\bar{r}(p_i).M^{-d-2p} \hspace{1cm} for   \hspace{1.5cm} x \in (C_i)_{\delta}^{c} \cap [-a,a]^{d}  \\
		|t_i(x)|
		&\leq c_{24}.\bar{r}(p_i).M^{N.p} \hspace{1cm} for  \hspace{2cm} x \in \R^{d}
	\end{split}
\end{equation*}
for the corresponding cube of index $i \in \{1, \dots{},M+1\}^{d}$. Assumption \ref{d14} of the \textbf{Theorem} and a transformation of the Taylor polynomial
\begin{equation*}
	\begin{split}
		p_i(x)= \ds \sum_{j_1,\dots{},j_d \in \{1, \dots{},q\}} \fra{1}{j_1!\dots{}j_d!}.\fra{\partial^{j_1+\dots{}+j_d}m}{\partial^{j_1}x^{(1)}\dots{}\partial^{j_d}x^{(d)}}.(x_i).\left(x^{(1)}-x_i^{(1)}\right)^{j_1}\dots{}\left(x^{(d)}-x_i^{(d)}\right)^{j_d}
	\end{split}
\end{equation*}
(cf. Lemma \ref{l6}) into a representation in terms of monomials allows us to bound all the values $\bar{r}(p_i)$ by
\begin{equation}
	\begin{split}
		\ds\max_{\left\{1,\cdots,M\right\}^d} \bar{r}(p_i) \leq c_{27}.a^{q}
	\end{split}\label{d39}
\end{equation}
for a constant $c_{27}> 0 $ that depends on $q$ but not on $a.$ Set
\begin{equation*}
	\begin{split}
		t(x)= \ds \sum_{i \in \{1, \dots{},M+1\}^{d}}^{} t_i(x)
	\end{split}
\end{equation*}
Then, we obtain (from the inequalities above and Lemma \ref{l6}), for $x \in  (C_i)_{\delta}^{0} \cap [-a,a]^{d}$,
\begin{equation}
	\begin{split}
		|t(x)-m(x)|
		&  \leq |t_i(x)-p_i(x)|+ |p_i(x)-m(x)+ \left|	t(x)= \ds \sum t_j(x)\right| \\
		& \leq c_{22}.\bar{r}(p_i).a^{N+3}.M^{-p}+c_{26}.C.d^{\fra{p}{2}}.(\fra{a}{M})^{p}
		+\left((M+1)^d-1\right).c_{23}.\bar{r}(p_i).M^{-d-2p}	\\
		& \leq c_{13}.a^{N+q+3}.M^{-p}\label{d40}
	\end{split}
\end{equation}
Arguing in the same way for all $i\in\left\{1, \dots{},M+1\right\}^{d}$, we can conclude that this bound holds for all $x \in [-a ; a]^{d}$ that are not contained in
\begin{equation}
	\begin{split}
		\bigcup_{j=1,\dots{},d } \bigcup_{i \in  \{1,\dots{},M+2\}^{d}} \left\{ x\in \R^{d} : |x^{(j)}-x_i^{(j)}|\ \leq \delta \right\}
	\end{split}\label{d41}
\end{equation}
By shifting the entire grid of cubes slightly along the $j$-th component (i.e. by changing all the $x_i^{(j)}$ by the same additional amount, which is less than $\fra{2a}{M}$) for fixed $j\in {1, \dots{},d}$, we can construct
\begin{equation*}
	\begin{split}
		\lceil\fra{\fra{2a}{M}}{2.\delta}\rceil = \lceil\fra{2a}{M}.\fra{2.d.M}{2.a.\eta}\rceil = \lceil\fra{2.d}{\eta}\rceil \geq \fra{d}{\eta}
	\end{split}
\end{equation*} (where, for every real $x$, $\lceil x\rceil$ denotes the smallest integer greater than $x$)
different versions of $t$, which still satisfy \ref{d39} for all $x \in [-a ; a]^{d}$, up to corresponding disjoint versions of
\begin{equation*}
	\begin{split}
		\bigcup_{i \in  \{1,\dots{},M+2\}^{d}} \left\{ x\in \R^{d} : |x^{(j)}-x_i^{(j)}|\ \leq \delta \right\}
	\end{split}
\end{equation*}
in \ref{d41}; and because the sum of the $\nu$-measures of these sets is less than or equal to one, at least one of them must have measure less than or equal to $\fra{\eta}{d}$. Consequently, we can shift the $x_i$ so that \ref{d41} has $\nu$-measure less than or equal to $\eta$. This establishes the first assertion of the theorem. \\
Moreover, we can bound the coefficients of $t(x)$ if we use the bounds provided by Lemma \ref{l5} and observe that, because of \ref{d38}, in this case
\begin{equation*}
	\begin{split}
		u_j \in \{-e_{v}, e_v : v \in \{1,\dots{},d\}\}
	\end{split}
\end{equation*}
(where $e_v$ denotes the $v$-th unit vector) and
\begin{equation*}
	\begin{split}
		w_j\in \{ x_i^{(v)}, -x_{i+1}^{(v)}: v \in \{1,\dots{},d\}\}
	\end{split}
\end{equation*}
hold for each $C_i$ and $ j = 1,\dots{},2d$. A straightforward computation shows that the weights satisfy the stated bounds, which completes the proof.
\section{Estimation of generalized hierarchical interaction models}
Motivated by generalized hierarchical interaction models, we define so-called spaces of hierarchical neural networks with parameters $K$, $M^*$ , $d^*$ , $d$ and level $l$ as follows. The parameter $M ^*$ is introduced for technical reasons
and arises from the composition of several small networks in the subsequent proof of our approximation result. It controls the accuracy of the approximation, and
its ideal value will depend on certain properties of the function being estimated. For $M^*\in\N$, $d\in\N$, $d^* \in \left\{1,\cdots, d\right\}$ and $\alpha > 0$, we denote by $\mathcal{F}_{M^*,d^*,d,\alpha}^{(\textbf{neural network})}$ the set of all functions $f : \R ^d\longrightarrow\R$ satisfying:
\begin{equation*}
	\begin{split}
		f(x) = \ds \sum_{i=1}^{M^*} \mu_i.\sigma\left(  \ds \sum_{j=1}^{4d^*}\lambda_{i,j}.\sigma\left(\ds \sum_{v=1}^{d} \theta_{i,j,v}.x^{(v)}+\theta_{i,j,0} \right)+\lambda_{i,0}\right)+\mu_0
	\end{split}
\end{equation*}	$(x\in\R^d)$ for $\mu_i, \lambda_{i,j}, \theta_{i,j,v}\in\R$ where $|\mu_i|\leq \alpha$, $|\lambda_{i,j}|\leq \alpha$, $|\theta_{i,j,v}|\leq \alpha$ for all $i\in \left\{0,\cdots,M^*\right\}$, $j\in \left\{0,\cdots,4d^*\right\}$,$v\in \left\{0,\cdots,d\right\}$. In the first and second hidden layers, we use $4.d^*.M^*$ and $M^*$ neurons, respectively.  However, the neural network has only
\begin{eqnarray}
	W(\mathcal{F}_{M^*,d^*,d,\alpha}^{(\textbf{neural network})})=M^*+1+M^*.(4d^*+1)+M^*.4d.(d+1)
	\label{i5}
\end{eqnarray}
weights, because the first and second hidden layers of the neural network are not fully connected. Instead, each neuron of the second hidden layer is connected
to $4d^*$ neurons in the first hidden layer, and this is done in such a way that each neuron of the first hidden layer is connected to exactly one neuron of the second hidden layer. The example network below gives a good idea of this sparse connectivity.

\begin{figure}[h]
	\begin{center}
		\includegraphics[scale=0.5 ]{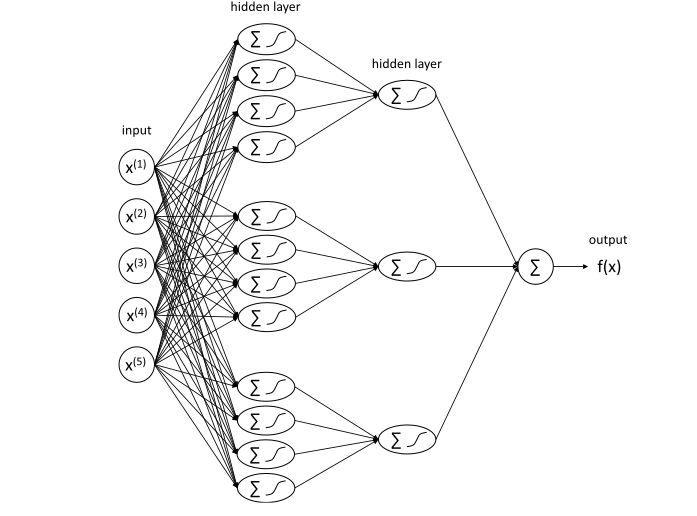}
		\caption{A not fully connected neural network $f:\R^5\longrightarrow\R$ from $\mathcal{F}_{3,1,5,\alpha}^{(\textbf{neural network})}$ with structure $f(x)=\ds\sum_{i=1}^{3}\mu_{i}\sigma\left(\sum_{j=1}^{4}\lambda_{i,j}.\sigma\left(\sum_{v=1}^{5}\theta_{i,j,v}.x^{(v)}\right)\right)$ }
		\label{reseaunonc}
	\end{center}
\end{figure}

Let us define our space of hierarchical neural networks by:\par $\mathcal{H}^{(0)}=\mathcal{F}_{M^*,d^*,d,\alpha}^{(\textbf{neural network})}$,\par
\begin{figure}[h]
	\begin{center}
		\includegraphics[scale=0.8 ]{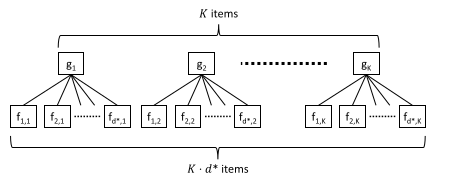}
		\caption{Illustration of the components of a function of $\got{H}^{(l)}$}
		\label{illust}
	\end{center}

\end{figure}

 For $l > 0,$ we define recursively:
\begin{eqnarray}
	\mathcal{H}^{(l)}=\left\{h:\R^d\longrightarrow\R: h(x)=\sum_{k=1}^{K}g_k\left(f_{1,k(x),\cdots,f_{d^*,k}(x)}\right)\mid g_k\in\mathcal{H}^{(0)} \text{ and } f_{j,k} \in\mathcal{H}^{(l-1)} \right\}
	\label{i6}
\end{eqnarray}
The class $\mathcal{H}^{(0)}$ is a set of neural networks with two hidden layers and a number of weights given by \ref{i5}. From this, one can conclude (again recursively) that for $l > 0$ the class $\mathcal{H}^{(l)}$ is a set of neural networks with $2.l+2$ hidden layers. Furthermore, $N(\mathcal{H}^{(l)})$ denotes the number of two-layer bounded neural networks from $\mathcal{F}_{M^*,d^*,d,\alpha}^{(\textbf{neural network})}$ that define the functions of $\mathcal{H}^{(l)}$ . Then the recursion
\begin{eqnarray*}
	N(\mathcal{H}^{(0)})=1,\\ N(\mathcal{H}^{(l)})=K+K.d^*N(\mathcal{H}^{(l-1)}) ,\textbf{   } (l\in\N)
\end{eqnarray*} holds. This can easily be traced in Figure \ref{illust}. The functions $g_1,\cdots,g_K$ above correspond to $K$ networks from $\mathcal{F}_{M^*,d^*,d,\alpha}^{(\textbf{neural network})}$, and the $K.d^*$ interior functions $f _{1,1},\cdots, f_{d^*,K}$ come from $\mathcal{H}^{(l-1)}$ by definition, which leads to
$K.d^*N(\mathcal{H}^{(l-1)})$ additional networks. \par

This recursive argument yields the solution
\begin{eqnarray}
	N(\mathcal{H}^{(l)})=\ds\sum_{t=1}^{l}d^{*t-1}K^t+(d^*.K)^l
\end{eqnarray}\par
Consequently, a function of $\mathcal{H}^{(l)}$ has at most \begin{eqnarray}
	N(\mathcal{H}^{(l)}).W(\mathcal{F}_{M^*,d^*,d,\alpha}^{(\textbf{neural network})})
\end{eqnarray} variable weights. Although this number of weights is exponential in the number of layers $l$, it can be controlled, since a typical example of the technical systems that motivated Definition \ref{def27} has only a moderately finite $l$. As explained after Definition \ref{def27}, all the typical assumptions on the regression function found in the literature likewise correspond to a small $l$.
\qquad\par We define $\tilde{m}_n$ as the least-squares estimate
\begin{eqnarray}
	\tilde{m}_n=\ds\arg\min_{h\in\mathcal{H}^{(l)} }\frac{1}{n}\sum_{i=1}^{n}|Y_i-h(X_i)|^2
	\label{i9}
\end{eqnarray}

For our result, we need to truncate this estimate. We define the truncation operator $T_\beta$ with $\beta >0$ by:
$T_\beta u= \begin{cases}
	u \textbf{ if } |u|\leq \beta\\
	\beta.sign(u) \textbf{ otherwise}
\end{cases}$
\subsection{Approximation of smooth generalized hierarchical interaction models by feedforward multilayer neural networks.}
In this part, we use Theorem \ref{t1} to
derive the following result concerning the approximation of $(p,C)$-smooth generalized hierarchical interaction models by feedforward multilayer neural networks.
\begin{Theo}
	\qquad\par Let $X$ be a random vector taking values in $\R^{d}$, and let $m :\R^{d}\rightarrow \R$  be a function satisfying a $(p,C)$-smooth generalized hierarchical interaction model of order $d^{*}$ and finite level $l$, with $p = q + s$, where $q \in \mathbb{N}$ and $0<s\leq 1$. Let $N \in \mathbb{N}$ be such that $N \geq q$. Suppose that, in Definition \ref{def27} (2.), all the partial derivatives of order less than
	or equal to $q$ of the functions $g_k$, $f_{j,k} $ are bounded, i.e. suppose that each of these functions $f$ satisfies

	\begin{eqnarray}
		\ds\max_{j_1,\cdots,j_d\in\{0,1,\cdots,q\},\, j_1+\cdots+j_d\leq q}\left\|\dfra{\partial^{j_1+\cdots+j_d}f}{\partial^{j_1}x^{(1)}\cdots\partial^{j_d}x^{(d)}}\right\|_{\infty,[-2a,2a]^d}\leq c_{28}
		\label{d16}
	\end{eqnarray}
	and that all the functions $g_k$ are Lipschitz with Lipschitz constant $L > 0$ (which follows from \ref{d16} if $q >0$). Let $M_n \in \mathbb{N}$, $0<\eta_n\leq 1$ and $a_n$ be terms of an increasing sequence such that, for $n$ sufficiently large, $1 \leq a_n \leq M_n $ and $a^{N+q+3}_n \leq M^{p}_n$. Let $\got{H}^{(l)}$ be defined as in \ref{i6} with $K, d, d^{*}$ as in the definition of $m$, $M^{*} = \binom{d^{*}+N}{d^{*}}.(N+1). (M_n+1)^{d^{*}}$ , $\alpha = \log(n).\dfrac{M^{d^{*}}_n+p(2N+3)+1}{\eta_n}$, and using an $N$-admissible function $\sigma : \R \rightarrow [0,1]$ according to Definition \ref{def1} . Then, for every $c >0$ and every $n$ greater than $a$, there exists $n_0(c) \in \mathbb{N}$ and $t \in \got{H}^{(l)}$ such that, outside a set of $\mathbb{P}_X$-measure less than or
	equal to $c.\eta_n$, we have:
	\begin{equation*}
		\begin{split}
			|t(x)-m(x)|
			&  \leq c_{29}.a^{N+q+3}_n.M^{-p}_n
		\end{split}
	\end{equation*}
	for all $x \in [-a_n, a_n]^{d} $, with $c_{29}$ independent of the other factors on the right-hand side (which vary with $n$), but depending on fixed values (such as $c, d, d^{*})$. \\
	Moreover, this $t$ can be chosen such that
	\begin{equation*}
		\begin{split}
			|t(x)|
			& \leq c_{30}.a^{q}_n.M^{d^{*}+N.p}_n
		\end{split}
	\end{equation*}
	for all $x \in \R^{d}$.
	\label{t2}
\end{Theo}
\begin{Pre}
	\qquad\par We prove the result by induction.
	For a function $m(x) = f(a_1^{T}x,\dots{},a_{d^{*}}^{T}x)$, satisfying a generalized hierarchical interaction model of order $d^{*}$ and level $ l = 0$, let $s : \R^{d}\longrightarrow \R^{d^*}$
	be characterized by $s(x) = (a_1^{T}x,\dots{},a_{d^{*}}^{T}x)^{T}$, and let $\bar{a}_{max}$ denote $\max_{k=1,\dots{},d^{*}} \|a_k\|_{\infty}$.
	Applying Theorem \ref{t1} (which is possible thanks to the hypotheses of that theorem) for the probability measure $\mathbb{P}_{s(X)}$, the function $f :\R^{d^{*}} \rightarrow \R$ in $m$ can be approximated by a two-layer neural network $\widehat{f}$ for all $x \in [-d.\bar{a}_{max} .a_n, d.\bar{a}_{max} .a_n]^{d^{*}}$, except on a set
	$\wt{D}_0$ of $\mathbb{P}_{s(X)}$-measure less than or equal to $c.\eta_n > 0$, with an error of
	\begin{equation*}
		\begin{split}
			|\widehat{f}(x)-f(x)| \leq c_{13}.(d.\bar{a}_{max}.a_n)^{N+q+3}.M_n^{-p} \leq c_{29}.a_n^{N+q+3}.M_n^{-p}
		\end{split}
	\end{equation*}
	If we substitute $s(x)$ into this approximation and condense the internal coefficients by summation, this leads (using the notation of Theorem \ref{t1} ) to the approximation $t(x) = \widehat{f}(s(x)) $ of the form
	\begin{equation*}
		\begin{split}
			t(x)
			& = \ds  \sum_{i=1}^{\binom{d^{*}+N}{d^{*}}.(N+1).(M_n+1)^{d^{*}}} \mu_{i}.\sigma \left( \ds  \sum_{l=1}^{4d^{*}} \lambda_{i;l}.\sigma\left( \ds  \sum_{k=1}^{d^{*}} \theta_{i,l,k}.a_k^{T}.x+\theta_{i,l,0} \right)+\lambda_{i,0}\right)  \\
			& =  \ds  \sum_{i=1}^{\binom{d^{*}+N}{d^{*}}.(N+1).(M_n+1)^{d^{*}}} \mu_{i}.\sigma \left( \ds  \sum_{l=1}^{4d^{*}} \lambda_{i;l}.\sigma\left( \ds \sum_{v=1}^{d} \ds  \sum_{k=1}^{d^{*}} a_k^{(v)}. \theta_{i,l,k}.x^{(v)}+\theta_{i,l,0} \right)+\lambda_{i,0}\right)  \\
			& =: \ds  \sum_{i=1}^{\binom{d^{*}+N}{d^{*}}.(N+1).(M_n+1)^{d^{*}}} \mu_{i}.\sigma \left( \ds  \sum_{l=1}^{4d^{*}} \lambda_{i;l}.\sigma\left( \ds \sum_{v=1}^{d} \wt{\theta}_{i,l,k}.x^{(v)}+\theta_{i,l,0} \right)+\lambda_{i,0}\right)
		\end{split}
	\end{equation*}
	where
	\begin{equation*}
		\begin{split}
			|\mu_{i}|
			& \leq c_{14}.(d.\bar{a}_{max}.a_n)^{q}.M_n^{N.p} \leq \alpha \\
			|\lambda_{i,l}|
			& \leq M_n^{d^{*}+p.(N+2)}  \leq \alpha\\
			|\wt{\theta}_{i,l,v}|
			& \leq d^{*}.\bar{a}_{max}.6.d^{*}.\fra{1}{\eta_n}.M_n^{d^{*}+p(2N+3)+1} \leq \alpha
		\end{split}
	\end{equation*}
	hold for $n$ sufficiently large, so that $t \in \got{H}^{(0)}$ holds. Since $\mathbb{P}_{s(x)}\left\{\wt{D}_0\right\} = \mathbb{P}_X\left\{s^{-1}\left(\wt{D}_0\right)\right\}$ and $s\left([-a_n,a_n]^{d}\right)\subseteq [-d. \bar{a}_{max} .a_n, d.\bar{a}_{max} .a_n]^{d^{*}}$,
	\begin{equation*}
		\begin{split}
			|t(x)-m(x) |\leq c_{29}.a_n^{N+q+3}.M_n^{-p}
		\end{split}
	\end{equation*}
	for all $x \in [-a_n, a_n]^{d}$ outside the set $D_0 = s^{-1}\left(\wt{D}_0\right)$ of $\mathbb{P}_X$-measure less than or equal to
	$c.\eta_n$, which proves the first part of the assertion for $l = 0$. Moreover,
	since $\|\sigma\|_\infty\leq 1$ under our hypotheses, we know that
	\begin{equation*}
		\begin{split}
			|t(x) |
			& \leq \binom{d^{*}+N}{d^{*}}.(N+1).(M_n+1)^{d^{*}}.\max |\mu_{i}| \\
			& \leq c_{31}.a_n^{q}.M_n^{d^{*}+N.p}
		\end{split}
	\end{equation*}
	for all $x \in \R^{d}$.
	When $l > 0$, we consider the following bound on the difference between the function $m(x) = \ds \sum_{k=1}^{K} g_k(f_{1,k}(x), \dots{},f_{d^{*},k}(x))$ and an estimate with the structure \\ $\widehat{m}(x) =\ds \sum_{k=1}^{K} \widehat{g}_k(\widehat{f}_{1,k}(x), \dots{},\widehat{f}_{d^{*},k}(x))$
	at a point $ x \in [-a_n, a_n]^{d}$ : for all $x \in \R^{d}$.
	\begin{equation*}
		\begin{split}
			|m(x)-\widehat{m}(x)|
			& \leq \left| \ds \sum_{k=1}^{K} g_k(f_{1,k}(x), \dots{},f_{d^{*},k}(x))-\ds \sum_{k=1}^{K} g_k(\widehat{f}_{1,k}(x), \dots{},\widehat{f}_{d^{*},k}(x))\right| \\
			& + \left|\ds \sum_{k=1}^{K} g_k(\widehat{f}_{1,k}(x), \dots{},\widehat{f}_{d^{*},k}(x))-\ds \sum_{k=1}^{K} \widehat{g}_k(\widehat{f}_{1,k}(x), \dots{},\widehat{f}_{d^{*},k}(x))\right| \\
			& \leq \ds \sum_{k=1}^{K}L. \ds \sum_{j=1}^{d^{*}}|f_{j,k}(x)-\widehat{f}_{j,k}(x)| \\
			& + \ds \sum_{k=1}^{K}\left|g_k\left(\widehat{f}_{1,k}(x), \dots{},\widehat{f}_{d^{*},k}(x)\right)-\widehat{g}\left(\widehat{f}_{1,k}(x), \dots{},\widehat{f}_{d^{*},k}(x)\right)\right|
		\end{split}
	\end{equation*}	 for all $x \in \R^{d}$.

	All the $f_{j,k}$ satisfy a $(p,C)$-smooth generalized hierarchical interaction model of order $d^{*}$ and level $l -1$ and meet the requirements of this theorem. Thus, we can choose the approximations $\widehat{f}_{j,k} \in \got{H}^{(l-1)}$ according to the induction hypothesis, with $\eta_n$ replaced by
	$\fra{\eta_n}{2.d^{*}.K}$. Then each of the terms $|f_{j,k}(x)-\widehat{f}_{j,k}(x)|$ can be bounded by $c_{32} .a_n^{N+q+3}. M_n^{-p}$ for all sufficiently large $n$ and $x\in [-a_n,a-n]^{d}$, outside a set $ D_{j,k}$ of $\mathbb{P}_X$ of size less than or equal to $\fra{c}{2.d^{*}.K}.\eta_n$.
	Moreover, let $\widehat{f}_k : \R^{d} \rightarrow \R^{d^*}$ be characterized by $ \widehat{f}_k(x)=\ds\left(\widehat{f}_{1,k}(x),\dots{},\widehat{f}_{d^{*}, k}(x)\right)^{T}$, and define $\widehat{f}_{k,max} =\ds \max_{j= 1, \dots{},d^{*}}$ $\|f_{j,k}\|_{\infty}$ for all $k = 1, \dots{}, K$. Since $c_{32}.a_n^{N+q+3}.M_n^{-p} \leq c_{32}$
	for all sufficiently large $n$, because of the hypotheses of Theorem \ref{t2}, $\widehat{f}_k(x)$ falls into
	\begin{equation*}
		\begin{split}
			\widehat{F}_k = [-\bar{f}_{k,max}-c_{32},\bar{f}_{k,max}-c_{32} ]^{d^{*}}
		\end{split}
	\end{equation*}
	for all $x \in [-a_n, a_n]^{d} $ outside the union of the sets $D_{j,k}(j=1,\dots{},d^{*}, k=1\dots{},K)$, and $n$ sufficiently large. Applying Theorem \ref{t1} (if the condition $\widehat{f}_{k,max}+c_{32} \geq 1$
	is not satisfied, adjust $c_{32}$ accordingly) with $\eta = \fra{c.\eta_n}{2.K}$, it is possible to choose a neural network $\widehat{g}_k$ for each $g_k$ in the second sum with a maximal approximation error of
	\begin{equation*}
		\begin{split}
			c_{13}.(\widehat{f}_{k,max}+c_{32})^{N+a+3}.M_n^{-p} \leq c_{23}.M_n^{-p}
		\end{split}
	\end{equation*}
	on $\widehat{F}_k$, outside a set $\wt{D}_k$ satisfying $\mathbb{P}_{\widehat{f}_k(X)}(\wt{D}_k)\leq\fra{\eta_n}{2.K}$. For $n$ sufficiently large, the weights of $\widehat{g}_k$
	satisfy
	\begin{equation*}
		\begin{split}
			|\mu_{i}|
			& \leq c_{14}.(\bar{f}_{k,max}+c_{32})^{q}.M_n^{N.p} \leq \alpha \\
			|\lambda_{i,l}|
			& \leq M_n^{d^{*}+p.(N+2)}  \leq \alpha\\
			|\wt{\theta}_{i,l,v}|
			& \leq 6.d.\fra{1}{\eta_n}.M_n^{d^{*}+p(2N+3)+1} \leq \alpha
		\end{split}
	\end{equation*}
	which implies that $\widehat{g}_k\in\got{F}_{M^*,d^*,d^*,\alpha}^{\text{ } neural\text{ }network}$.

	Since $\mathbb{P}_{\widehat{f}_k(X)}(\wt{D}_k) = \mathbb{P}_X\left(\widehat{f}_k^{-1}\left(\wt{D}_k\right)\right)$,

	$\widehat{g}_k\left(\widehat{f}_k(x)\right)$ approximates $g_k\left(\widehat{f}_k(x)\right)$ with the maximal error above for all

	\begin{equation*}
		\begin{split}
			x\in [-a_n,a_n]^{d}\backslash \bigcup_{j=1,\dots{}, d^{*}} D_{j,k}
		\end{split}
	\end{equation*}

	outside a set $D_k =\widehat{f}_k^{-1}\left(\wt{D}_k\right)$ of $\mathbb{P}_X$-measure less than or equal to $\fra{c.\eta_n}{2.K}$. Choosing
	\begin{eqnarray*}
		t(x) = \widehat{m}(x)=\ds\sum_{k=1}^{K}\widehat{g}_k\left(\widehat{f}_{1,k}(x),\dots{},\widehat{f}_{d^{*},k}(x)\right)
	\end{eqnarray*} as described, we can conclude from $\widehat{g}_k \in\got{F}_{ M^*,d^*,d^*, \alpha}^{\textbf{ }neural\textbf{ } network} $ and $\widehat{f}_{j, k}\in \got{H}^{(l-1)}$ for all $j = 1, \dots{}, d^{*}$ and $k = 1, \dots{},K $ that $t \in H^{(l)} $ and that, for $ n$ sufficiently large,
	\begin{equation*}
		\begin{split}
			|t(x)-m(x) |\leq  K.L.d^{*}.c_{32}.a_n^{N+q+3}.M_n^{-p}.K.c_{33}.M_n^{-p} \leq c_{29}.a_n^{N+q+3}.M_n^{-p}
		\end{split}
	\end{equation*}
	for all $x \in [-a_n ; a_n]^{d}$ outside the union of all the exceptional sets so far. The $\mathbb{P}_X$-measure of this union satisfies
	\begin{equation*}
		\begin{split}
			\mathbb{P}_X\left(\bigcup_{j=1,\dots{},d^{*} , k=1,\dots{},K}D_{j,k} \cup \bigcup_{k=1,\dots{},K} D_k\right)
			& \leq \ds \sum_{j=1,\dots{},d^{*} , k=1,\dots{},K} \mathbb{P}_X(D_{j,k})+ \ds \sum_{k=1, \dots{},K}\mathbb{P}_X(D_k) \\
			& \leq \ds \sum_{j=1,\dots{},d^{*} , k=1,\dots{},K} \fra{c.\eta_n}{2.d^{*}.K}+\ds\sum_{k=1, \dots{},K} \fra{c.\eta_n}{2.K}\\
			& = c.\eta_n
		\end{split}
	\end{equation*}
	which proves the first assertion of the theorem when $l > 0$. The second assertion can be shown analogously to the case $l = 0$, via
	\begin{equation*}
		\begin{split}
			|t(x)|
			&\leq K.\binom{d^{*}+N}{d^{*}}.(N+1).(M_n+1)^{d^{*}}. max c_{14}..(\bar{f}_{k,max+32})^{q}.M_n^{N.p}\\
			& \leq c_{34}.a_n^{q}.M_n^{d^{*}+N.p}
		\end{split}
	\end{equation*}
	for all $x \in \R^{d}$, which is an even stronger bound than the one announced.
\end{Pre}
\subsection{Statement of the main result}
\begin{Theo}
	\qquad\par Let $(X,Y),(X_1,Y_1),\cdots,(X_n,Y_n)$ be independent and identically distributed random variables taking values in $\R^d\times\R$ such that $supp(X)$ is
	bounded and
	\begin{eqnarray}
		E\left(c_1Y^2\right)< \infty
		\label{d10}
	\end{eqnarray}
	for some constant $c_1> 0$. Let $m$ be the corresponding regression function, satisfying a $(p,C)$-smooth generalized hierarchical interaction model of order $d^*$
	and finite level $l$, with $p = q + s$ for some $q\in\N$ and $0<s\leq 1$. Let $N\in\N$ with $N\geq q$. Furthermore, suppose that, in Definition \ref{def27} (2.), all the partial derivatives of order
	less than or equal to $q$ of the functions $g_k$ , $f_{j,k}$ are bounded, i.e. suppose that
	each of these functions $f$ satisfies
	\begin{eqnarray}
		\ds\max_{j_1,\cdots,j_d\in\{0,1,\cdots,q\},\, j_1+\cdots+j_d\leq q}\left\|\dfra{\partial^{j_1+\cdots+j_d}f}{\partial^{j_1}x^{(1)}\cdots\partial^{j_d}x^{(d)}}\right\|_{\infty,[-2a,2a]^d}\leq c_{2}
		\label{d11}
	\end{eqnarray}

	and that all the functions $g_k$ are Lipschitz with Lipschitz constant $L > 0$
	(which follows from \ref{d11} if $q > 0)$.
	Let  $H^{(l)}$ be defined as in \ref{i6} with $K, d, d^*$ as in the definition of $m$, $M ^* =\lceil c_{56} .n^{\frac{d^*}{2p+d^*}}\rceil$ , $\alpha=n^{c_{57}}$ for sufficiently large constants $c_{56}$ , $c_{57} > 0$, and using an $N$-admissible function $\sigma : \R\longrightarrow [0,1]$ according to Definition \ref{def1}.
	Let $\tilde{m}_n$ be the least-squares estimate defined by \ref{i9}, and define $m_n=T_{c_3}.log(n)\tilde{m}_n$ .
	Then we have:
	\begin{eqnarray}
		E\left\{\int|m_n(x)-m(x)|^2P_X(dx)\right\}\leq c_4.log(n)^3.n^{-\frac{2p}{2p+d^*}}
	\end{eqnarray}
	for $n$ sufficiently large.
	\label{t3}
\end{Theo}
\subsection{A few useful lemmas}
\begin{Lem}
	\qquad\par Let $\beta_n=c_5.log(n)$ for some constant $c_5 > 0$. Suppose the
	distribution of $(X,Y)$ satisfies
	\begin{eqnarray}
		E\left(\exp(c_6|Y|^2)\right)<\infty
	\end{eqnarray}
	for some constant $c_6 > 0$, and that the regression function $m$ is bounded in absolute value. Let $\tilde{m}_n$ be the least-squares estimate
	\begin{eqnarray*}
		\tilde{m}_n=\ds\arg\min_{f\in\got{F}_n}\fra{1}{n}\sum_{i=1}^{n}|Y_i-f(X_i)|^2
	\end{eqnarray*}
	over some function space $\got{F}_n$, and define $m_n=T_{\beta_n}\tilde{m}_n$ using the truncation operator defined before Theorem 1. Then $m_n$ satisfies
	\begin{eqnarray*}
		\ds E\left(\int|m_n(x)-m(x)|^2\mu(dx)\right)&\leq \dfrac{c_7.log(n)^2.\left(log(\got{N}(\fra{1}{n.\beta_n},\got{F}_n,\|.\|_{\infty,supp(X)}))+1\right)}{n}\\\\
		& +2.\ds\inf_{f\in\got{F}_n}\int |f(x)-m(x)|^2P_X(dx)
	\end{eqnarray*}
	for $n > 1$ and some constant $c_7> 0$, which does not depend on $n$, $\beta_n$, or the parameters of the estimate.
	\label{l7}
\end{Lem}
\begin{Pre}
	This lemma follows directly from the proof of Theorem 1 of \textbf{Bagirov, Clausen and Kohler (2009)}.
	A complete version of the proof of Lemma \ref{l7} can be found in Supplement A (Bauer and Kohler (2019)).
\end{Pre}
From Lemma \ref{l7}, we see that we need to bound the covering number
\begin{eqnarray*}
	\got{N}\left(\fra{1}{n.\beta_n},\got{H}^{(l)},\|.\|_{\infty,supp(X)}\right)
\end{eqnarray*}
and the approximation error
\begin{eqnarray}
	\ds\inf_{f\in\got{H}^{(l)}}\int|f(x)-m(x)|^2P_X(dx)
\end{eqnarray}
for our class of hierarchical neural networks $\got{H}^{(l)}$. Since we assume that our
sigmoid is Lipschitz continuous, a bound on the covering number can be established.
The following lemma summarizes the result.
\begin{Lem}
	\qquad\par Let $\varepsilon_n\geq\fra{1}{n^{c_8}}$ and let $\got{H}^{(l)}$ be defined as in \ref{i6} with $\max{a_n,\alpha,M^*}\leq n^{c_9}$
	for large $n$ and some constants $c_8,c_9>0 $. Then
	\begin{eqnarray*}
		\log\left(\got{N}\left(\varepsilon_n,\got{H}^{(l)}, \|.\|_{\infty,[-a_n,a_n]^d}\right)\right)\leq c_{10}.\log(n).M^*
	\end{eqnarray*}
	for $n$ sufficiently large and some constant $c_{10} > 0$ independent of $n$.
	\label{l8}
\end{Lem}
\begin{Pre}
	\qquad\par Lemma \ref{l8} follows directly from the proof of Theorem 1 of Bagirov, Clausen and Kohler (2009). A complete version of the proof can be found in Supplement A (Bauer and Kohler (2019)).
\end{Pre}
\subsection{Proof of the main result}
\begin{Pre}
	\qquad\par Let $a_n=\log(n)^{\frac{3}{2(N+q+3)}}$.
	For $n$ sufficiently large, we obtain
	the relation $supp(X)\subset [-a_n,a_n]^d$, which implies
	\begin{eqnarray*}
		\got{N}\left(\delta,\got{G},\|.\|_{\infty,supp(X)}\right)\leq \got{N}\left(\delta,\got{G},\|.\|_{\infty,[-a_n,a_n]^d}\right)
	\end{eqnarray*}
	Then, applying
	Lemma \ref{l7} leads to
	\begin{eqnarray*}
		E\left(|m_n(x)-m(x)|^2P_X(dx)\right)\\
		&\leq  \dfrac{c_7.\log(n)^2.\left(\log(\got{N}(\fra{1}{n.c_3.\log(n)},\got{H}^{(l)},\|.\|_{\infty,[-a_n,a_n]^d}))+1\right)}{n} \\
		&+ 2.\ds\inf_{h\in\got{H}^{(l)}}\int|h(x)-m(x)|^2P_X(dx)
	\end{eqnarray*}
	Since $\dfrac{1}{n.c_3.\log(n)}\geq\fra{1}{n^{c_8}}$ and $\max{a_n,\alpha,M^*}\leq n^{c_9}$ for some
	constants $c_8$, $c_9>0$, Lemma \ref{l8} allows us to bound the first term by
	\begin{eqnarray*}
		c_7.\log(n)^2.\dfra{c_{10}.\log(n).M^*}{n}\leq
		c_{35}.\log(n)^3.n^{-\fra{2p}{2p+d^*}}
	\end{eqnarray*}
	for $n$ sufficiently large.
	As for the second term, we wish to use Theorem \ref{t1}. We therefore set $M_n=E\left(n^{\fra{1}{2p+d^*}}\right)$ and $\eta_n=\log(n)^{\fra{3.(N+3)}{N+q+3}}.n^{-\fra{2(N+1).p+2d^*}{2p+d^*}}$.
	The resulting values for $M^*$ and $\alpha$ appearing there (which are defined in terms of $M_n$ and $\eta_n$) match the specifications $M^*=E\left(c_{56}.n^{\fra{d^*}{2p+d^*}}\right)$ and $\alpha=n^{c_{57}}$ in Theorem \ref{t3} for sufficiently large constants $c_{56},c_{57}>0$. Even though the specification $\alpha=n^{c_{57}}$ in Theorem \ref{t3} gives a larger value than in Theorem \ref{t1}, the corresponding version of $\got{H}^{(l)}$ all the more contains
	the approximation from Theorem \ref{t1}. If we choose $h^*\in\got{H}^{(l)}$ such that it satisfies the approximation properties of Theorem \ref{t1} using $a_n$ and
	$M_n$, and denote the exceptional set of measure $\eta_n$ by $D_n$, we can bound $\ds\inf_{h\in\got{H}^{(l)}}\int|h(x)-m(x)|^2P_X(dx)$ by
	\begin{eqnarray*}
		\int|h^*(x)-m(x)|^2.1_{D^C_n}P_X(dx)\\
		&+\int |h^*(x)-m(x)|^2.1_{D^C_n}P_X(dx)\\
		&\leq \left(c_{29}.a_n^{(N+q+3)}.M^{-p}_n\right)^2+\left(2.C_{30}.a^q_n.M^{d^*+N.p}\right)^2.\eta_n\\
		&\leq c_{36}.\log(n)^3.n^{-\fra{2p}{2p+d^*}}\\
		&+ c_{37}.\log(n)^{\fra{3q}{N+q+3}}.n^{\fra{2d^*+2N.p}{2p+d^*}}.n^{-\fra{2.(N+1).p+2d^*}{2p+d^*}}\\
		&\leq c_{11}.\log(n)^3.n^{-\fra{2p}{2p+d^*}}
	\end{eqnarray*}
	where we assumed that $m(x)\leq c_{30}.a^q_n.M^{d^*+N.p}_n$ on $supp(X)$ in the second integral, which is true for $n$ sufficiently large because of the hypotheses of the theorem.
	This proves the theorem.
\end{Pre}

\begin{Rem}
	\qquad\par
	\begin{enumerate}
		\item  For $p\geq1$ and $C\geq 1$, the class of $(p,C)$-smooth generalized hierarchical interaction models of order $d^*$ satisfying the hypotheses of Theorem \ref{t3} contains all $(p,C)$-smooth functions that depend on at most $d^*$ of their input components. Indeed, in the definition of generalized
		hierarchical interaction models, all the functions appearing in Definition \ref{def27} can be chosen to be projections. Consequently, the rate of convergence in Theorem \ref{t3} is optimal up to
		a logarithmic factor, according to Stone (1982).
		\item Some parameters of the estimate $m_n$ considered in Theorem \ref{t3}
		(such as $l$, $K$ or $d^*$ ) may be unknown in practice. They must then be chosen in a data-dependent way.
		\item Condition \ref{d10} of Theorem \ref{t3} rules out heavy tails and ensures that the distribution of $Y$ is sufficiently concentrated to allow good estimates. It is satisfied by many common distributions, such as the normal distribution.
	\end{enumerate}
\end{Rem}

\begin{coro}
	\qquad\par
	Let $(X,Y),(X_1,Y_1),\cdots,(X_n,Y_n)$  be independent and identically distributed random variables taking values in $\R^d\times\R$ such that $supp(X)$ is
	bounded and $
	E\left(c_1.Y^2\right)<\infty$ for some constant $c_1 > 0$. Let $m$ be the corresponding regression function, satisfying a $(2, C)$-smooth generalized hierarchical interaction model of order 2 and finite level 0. Furthermore, suppose that, in Definition \ref{def27} (2.), all the partial derivatives of order less than or equal to 1 of the functions $g_k , f_{j,k}$ are bounded. Let $\mathcal{H}^{(0)}=\mathcal{F}_{M^*,2,d,\alpha}^{(\textbf{neural network})}$ be defined as before, with $M^*=\lceil c_{56}.n^{\fra{1}{3}}\rceil$, $\alpha = n^{c_{57}}$, and using $\sigma(x)=\fra{1}{1+e^{-x}}$ $(x\in\R)$. Let $\tilde{m}_n$ be the least-squares estimate defined by \ref{i9}, and define $m_n=T_{c_3}.log(n)\tilde{m}_n$ .
	Then we have:
	\begin{eqnarray*}
		E\left\{\int|m_n(x)-m(x)|^2P_X(dx)\right\}\leq c_4.log(n)^3.n^{-\frac{2}{3}}
	\end{eqnarray*}
	for $n$ sufficiently large.
	We thus obtain a minimax rate of convergence independent of the dimension $d$ of the space $\R^d$. We conclude that, by imposing a smoothness condition and an appropriate restriction on the structure of the regression function, least-squares estimates based on feedforward multilayer neural networks are shown to be able to circumvent the curse of dimensionality in non-parametric regression.

\end{coro}

	\chapter{Numerical Simulations}
	\section{Objective and methodology}
The previous chapters established, in purely theoretical terms, that neural-network estimators which exploit a $(p,C)$-smooth generalized hierarchical interaction structure of order $d^*$ achieve a rate of convergence $n^{-\frac{2p}{2p+d^*}}$, independent of the ambient dimension $d$ (Theorem \ref{t3} and its Corollary). The purpose of this chapter is to check numerically, on simulated data, that this phenomenon genuinely occurs in practice, and to illustrate concretely why deep learning makes it possible to circumvent the curse of dimensionality when the regression function has a low-order structure $d^*$.

Two experiments are carried out. The first revisits and completes, with an actual numerical fit, the illustrative example of Chapter 2 (Figures \ref{f1}--\ref{f3}). The second, more substantial one, directly pits an ``unstructured'' neural network (which ignores the additive structure of $m$) against an ``additive'' neural network (which exploits it), for several dimensions $d$ and sample sizes $n$, and empirically measures the $L_2$ risk
\begin{eqnarray*}
	E\left\{\int|m_n(x)-m(x)|^2\mu(dx)\right\}
\end{eqnarray*}
defined in Chapter 2 as the criterion for the quality of an estimate.

All experiments were carried out in Python (\texttt{numpy}, \texttt{scikit-learn}, \texttt{matplotlib}); the complete source code is provided as a digital appendix to this thesis.

\section{The piecewise-polynomial example revisited}
We revisit the simulated example of Chapter 2 (piecewise-polynomial regression function $m$ on $[-1,1]$, $n = 200$ points, $X$ standard normal restricted to $[-1,1]$, heteroscedastic noise $\sigma(X) = 0.2-0.1\cos(2\pi X)$). In addition to the linear-regression estimate already presented (Figure \ref{f3}), we fit a feedforward neural network with two hidden layers (20 then 10 neurons, hyperbolic-tangent activation), trained by least squares.

\begin{figure}[h]
	\begin{center}
		\includegraphics[width=\textwidth]{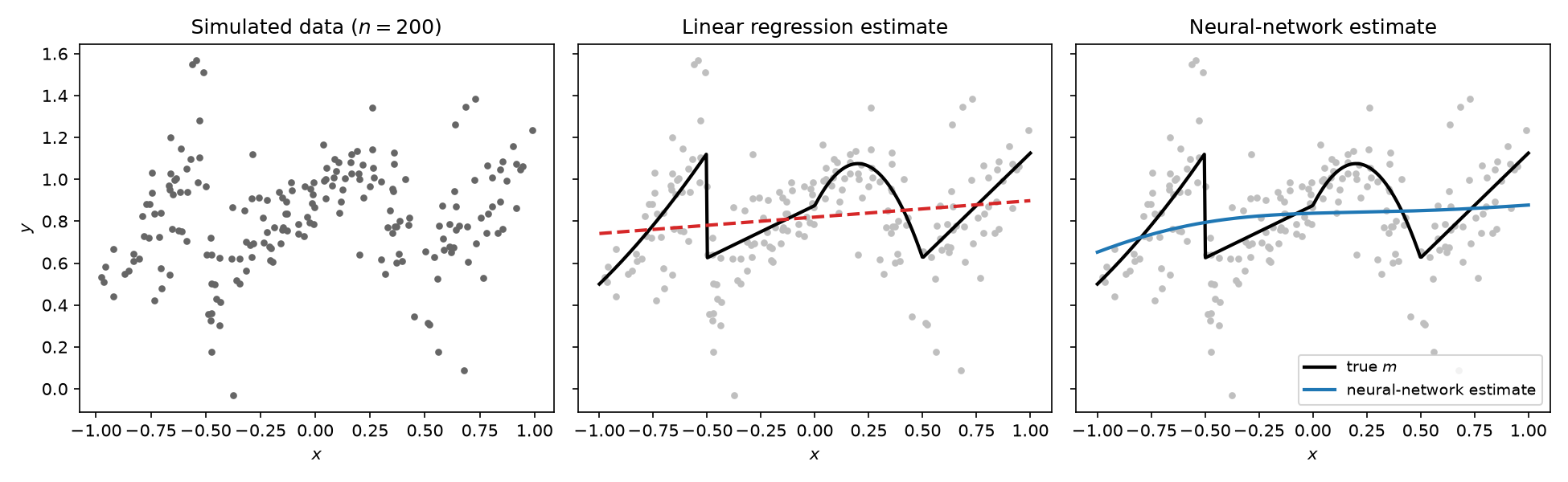}
		\caption{Fit of the piecewise-polynomial regression function of Chapter 2 (Figures \ref{f1}--\ref{f3}): linear regression (center) versus neural network (right).}
		\label{fig:sim-piecewise}
	\end{center}
\end{figure}

As Figure \ref{fig:sim-piecewise} shows, the linear estimate fails to reproduce the local variation of $m$, exactly as announced in Chapter 2: it merely passes roughly through the average of the data. The neural network, on the other hand, correctly captures the overall trend (the bump around $x=0.2$ and the dip around $x=0.5$). One will note, however, that it smooths out the discontinuity present at $x=-0.5$ (the function $m$ has a jump there, which violates the $(p,C)$-regularity assumption of Theorems \ref{t1} and \ref{t3}): a smooth activation function $\sigma$ necessarily produces a continuous output, and so cannot exactly reproduce a genuine discontinuity. This purely qualitative example illustrates the flexibility of the neural network in the face of a non-linear function, but does not quantitatively test the rate of convergence of Chapter 4: that is the purpose of the following section.

\section{The curse of dimensionality put to the test}
\subsection{Protocol}
We consider the additive regression function
\begin{eqnarray*}
	m(x) = \sum_{i=1}^{d}\varphi\left(x^{(i)}\right), \qquad \varphi(t) = \sin(\pi t)
\end{eqnarray*}
with $X$ uniform on $[-1,1]^d$ and $Y = m(X)+\varepsilon$, $\varepsilon\sim\mathcal{N}(0,\sigma^2)$, $\sigma = 0.3$. This function satisfies, whatever the dimension $d$, a $(p,C)$-smooth generalized hierarchical interaction model of order $d^{*}=1$ and level $1$ (this is precisely Stone's additive model, presented as a special case in Chapter 2): indeed $\varphi\in \mathcal{C}^{\infty}$, so $m$ is $(p,C)$-smooth for every $p$.

Two estimators are compared:
\begin{dinglist}{93}
	\item \textbf{Unstructured network}: a single feedforward neural network $m_n(x)$ with two hidden layers, taking the full vector $x\in\R^{d}$ as input, with no knowledge whatsoever of the additive structure of $m$ (this is the general case discussed in Chapter 2, Section 2.2, before structural hypotheses are introduced).
	\item \textbf{Additive network}: an estimator $m_n(x) = \sum_{i=1}^{d} f_i\!\left(x^{(i)}\right)$, where each $f_i$ is a small univariate neural network, fitted using a backfitting algorithm: at each iteration, $f_i$ is fitted on the residual $Y - \sum_{j\neq i} f_j(X^{(j)})$, for $i=1,\dots,d$. This estimator directly exploits the order-$d^{*}=1$ structure of $m$, exactly as the estimator $\tilde{m}_n$ defined by \ref{i9} does, more generally, on the hierarchical class $\got{H}^{(l)}$.
\end{dinglist}
For each pair $(d,n)$ with $d\in\{1,2,5,10\}$ and $n\in\{100,200,400,800\}$, the experiment is repeated 4 times (independent training data), and the $L_2$ risk is estimated by a Monte Carlo average over $3{,}000$ test points drawn from the same distribution as $X$, using the exact value of $m$ (rather than a noisy version), in keeping with the definition of the $L_2$ risk given in Chapter 2.

\subsection{Results}
\begin{figure}[h]
	\begin{center}
		\includegraphics[width=\textwidth]{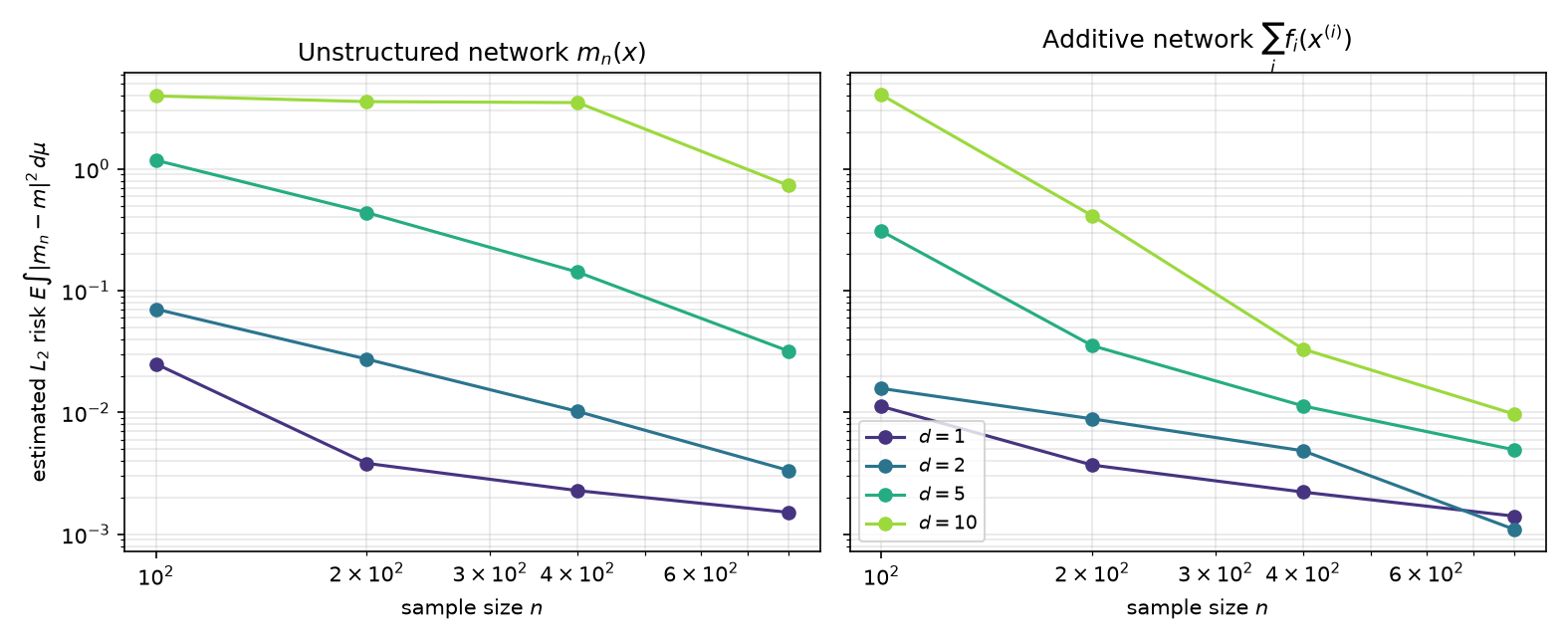}
		\caption{Estimated $L_2$ risk as a function of sample size $n$ (log-log scale), for the unstructured network (left) and the additive network (right), for $d\in\{1,2,5,10\}$.}
		\label{fig:sim-curse}
	\end{center}
\end{figure}

Table \ref{tab:sim-errors} and Figure \ref{fig:sim-curse} show the estimated $L_2$ risk, averaged over the replications, for each estimator.

\begin{center}
	\begin{tabular}{|c|c|c|c|}
		\hline
		$d$ & $n$ & unstructured network & additive network \\
		\hline
		\multirow{4}{*}{1}
		& 100 & 0.0251 & 0.0112 \\
		& 200 & 0.0038 & 0.0037 \\
		& 400 & 0.0023 & 0.0022 \\
		& 800 & 0.0015 & 0.0014 \\
		\hline
		\multirow{4}{*}{2}
		& 100 & 0.0706 & 0.0157 \\
		& 200 & 0.0274 & 0.0089 \\
		& 400 & 0.0102 & 0.0048 \\
		& 800 & 0.0033 & 0.0011 \\
		\hline
		\multirow{4}{*}{5}
		& 100 & 1.1791 & 0.3083 \\
		& 200 & 0.4379 & 0.0354 \\
		& 400 & 0.1422 & 0.0113 \\
		& 800 & 0.0319 & 0.0049 \\
		\hline
		\multirow{4}{*}{10}
		& 100 & 3.9766 & 4.0579 \\
		& 200 & 3.5727 & 0.4127 \\
		& 400 & 3.5078 & 0.0332 \\
		& 800 & 0.7307 & 0.0097 \\
		\hline
	\end{tabular}
	\captionof{table}{Estimated $L_2$ risk $E\int|m_n-m|^2 d\mu$ (average over 4 replications) as a function of dimension $d$ and sample size $n$.}
	\label{tab:sim-errors}
\end{center}

\subsection{Discussion}
The results in Table \ref{tab:sim-errors} clearly confirm the phenomenon predicted by the theory.
\begin{dinglist}{93}
	\item \textbf{In dimension $d=1$}, the two estimators are essentially equivalent (error ratio close to 1): by definition, there is then no curse of dimensionality to overcome, and knowing the additive structure provides no decisive advantage.
	\item \textbf{Starting at $d=2$}, a gap appears in favor of the additive network (factor $\approx 3$ at $n=800$), which widens rapidly with dimension: at $n=800$, the improvement factor brought by the additive structure is about $6.5$ for $d=5$, and reaches about $75$ for $d=10$.
	\item \textbf{The case $d=10$ is the most telling.} The unstructured network's error stagnates around $3.5$--$4.0$ between $n=100$ and $n=400$: with only a few hundred observations in a ten-dimensional space, it simply fails to learn the function $m$ any better than a near-constant estimate -- this is the curse of dimensionality in its starkest form, as discussed in Chapter 2 (Section 2.2.2) and illustrated by Table \ref{tabdinf}. The additive network, by contrast, exploits the fact that $m$ really depends on only one coordinate at a time (order $d^{*}=1$): its error decreases steadily, by a factor greater than $400$ between $n=100$ and $n=800$, at a rate comparable to that observed in dimension $1$, $2$, or $5$.
\end{dinglist}

This experiment thus very concretely illustrates the conclusion of Chapter 4: it is not the dimension $d$ of the ambient space that governs the statistical difficulty of the problem, but the order $d^{*}$ of the interaction structure of the regression function -- provided the estimator is built so as to exploit that structure, as the class of hierarchical networks $\got{H}^{(l)}$ of Theorem \ref{t3} does.

Finally, a methodological limitation of this study should be noted: unlike the estimator $\tilde{m}_n$ defined by \ref{i9}, which minimizes the empirical risk over the whole space $\got{H}^{(l)}$, the additive network used here is fitted by backfitting, an optimization heuristic that does not guarantee reaching the global minimum of the empirical risk. The empirical rates of convergence obtained should therefore be interpreted only as a qualitative -- if strikingly clear -- illustration of the theoretical phenomenon, and not as a precise estimate of the constants or of the exponent $-\frac{2p}{2p+d^{*}}$ in Theorem \ref{t3}.

	\chapter*{Conclusion and Perspectives}

In this thesis, we first presented the result concerning the approximation of a $(p,C)-$smooth function by multilayer neural networks with two hidden layers; this then allowed us to derive the result concerning the approximation of $(p,C)-$smooth generalized hierarchical interaction models by feedforward multilayer neural networks, and finally we presented the main result of this work, which can be summarized as follows:
\qquad\par Let $(X,Y),(X_1,Y_1),\cdots,(X_n,Y_n)$ be independent and identically distributed random variables taking values in $\R^d\times\R$ such that $supp(X)$ is
bounded and
$E\left(c_1Y^2\right)< \infty$
for some constant $c_1> 0$, and let $m$ be the corresponding regression function, satisfying a $(p,C)-$smooth generalized hierarchical interaction model of order $d^*$, using $\sigma : \R\longrightarrow [0,1]$ an $N$-admissible function,
and let $\tilde{m}_n$ be the least-squares estimate defined by \ref{i9}, and define $m_n=T_{c_3}.log(n)\tilde{m}_n$.
Then we have:
\begin{eqnarray*}
	E\left\{\int|m_n(x)-m(x)|^2P_X(dx)\right\}\leq c_4.log(n)^3.n^{-\frac{2p}{2p+d^*}}
\end{eqnarray*} for every $1\leq d^*\leq d$
and for $n$ sufficiently large. In particular, for $p=d^*=2$ this inequality becomes \begin{eqnarray*}
	E\left\{\int|m_n(x)-m(x)|^2P_X(dx)\right\}\leq c_4.log(n)^3.n^{-\frac{2}{3}}
\end{eqnarray*} We thus obtain an optimal minimax rate of convergence that is independent of the dimension $d$. It thus turns out to be an alternative for circumventing the well-known curse of dimensionality in the case of $(p,C)$-smooth generalized hierarchical interaction models.
\qquad\par The numerical simulations of Chapter 5 confirm this theoretical phenomenon: they show, on simulated additive regression functions, that an estimator exploiting the low-order structure of the regression function achieves an accuracy essentially independent of the ambient dimension $d$, whereas an unstructured neural network suffers markedly from the curse of dimensionality as $d$ increases.
\qquad\par However, the results obtained in this work are valid only for non-parametric regression under $(p,C)$-smooth generalized hierarchical interaction models, unlike classical non-parametric methods such as the kernel method, which does not specify a particular form for the link function $f$. It would be of interest to study neural-network estimation of non-parametric regression functions under more general conditions.
\qquad\par Many practitioners prefer non-smooth activation functions such as $\sigma_1:z\mapsto \max\left\{0,z\right\}$ instead of the sigmoid activation function, for reasons of computational speed. \textbf{Bauer and Kohler} (2019) also tested this activation function in their simulations. The results they obtained highlight the superiority of the sigmoid activation function. It would be worthwhile to carry out simulations comparing the performance obtained with the various commonly used activation functions.

	\bibliography{re}
	\bibliographystyle{plain}
	\nocite{*}

\end{document}